\documentclass[12pt,reqno]{amsart}

\usepackage[T1]{fontenc}
\usepackage[utf8]{inputenc}
\usepackage{lmodern}
\usepackage[protrusion=true,expansion=false]{microtype}
\usepackage[a4paper,margin=3cm]{geometry}
\usepackage{amsmath,amssymb,mathtools}
\usepackage[colorlinks=true,linkcolor=blue,citecolor=blue,urlcolor=blue]{hyperref}
\usepackage{soul}
\usepackage{etoolbox}

\makeatletter
\patchcmd{\@tocline}{\hfil}{\enspace\dotfill}{}{}
\patchcmd{\l@subsection}{1pc}{3pc}{}{}
\makeatother

\allowdisplaybreaks
\numberwithin{equation}{section}

\newtheorem{theorem}{Theorem}[section]
\newtheorem{proposition}[theorem]{Proposition}
\newtheorem{lemma}[theorem]{Lemma}
\newtheorem{corollary}[theorem]{Corollary}
\theoremstyle{remark}
\newtheorem{remark}[theorem]{Remark}

\newcommand{\R}{\mathbb R}
\newcommand{\C}{\mathbb C}
\newcommand{\Sph}{\mathbb S}
\newcommand{\cL}{\mathcal L}
\newcommand{\cU}{\mathbf U}
\newcommand{\cD}{\mathcal D}
\newcommand{\supp}{\operatorname{supp}}
\newcommand{\dd}{\,\mathrm d}
\newcommand{\ee}{\mathrm e}
\newcommand{\ii}{\mathrm i}
\newcommand{\norm}[1]{\left\lVert#1\right\rVert}
\newcommand{\abs}[1]{\left\lvert#1\right\rvert}
\newcommand{\ip}[2]{\left\langle#1,#2\right\rangle}

\newcommand{\Id}{\operatorname{Id}}

\title[Sharp $L^p$ estimates for the wave equation $N_{3,2}$]
{Sharp $L^p$ estimates for the wave equation \\ on the free two-step group $N_{3,2}$}

\author{Yunxiang Wang}
\address{
Yunxiang Wang
\endgraf
Department of Mathematics, Sun Yat-sen University, Guangzhou 510275, China}
\email{wangyx677@mail.sysu.edu.cn}

\author{Zhipeng Yang}
\address{
Zhipeng Yang
\endgraf
Department of Mathematics, Yunnan Normal University, Kunming 650500, China
\endgraf
Yunnan Key Laboratory of Modern Analytical Mathematics and Applications, Kunming 650500, China}
\email{yangzhipeng326@163.com}

\author{Hong-Wei Zhang}
\address{
Hong-Wei Zhang
\endgraf
Institute for Advanced Study in Mathematics, Harbin Institute of Technology, Harbin 150001, China}
\email{zhanghw@hit.edu.cn}


\begin{document}

\begin{abstract}
We show that the wave and spectral multiplier thresholds, which differ by $1/2$ on Euclidean spaces and M\'etivier groups, coincide on the free two-step Lie group $N_{3,2}$.
This gives a negative answer to the question raised by Martini and M\"uller as to whether a spectral multiplier threshold of $d/2$ forces a wave threshold of $(d-1)/2$ in topological dimension $d$. More precisely, let $\cL$ be the standard sub-Laplacian on $N_{3,2}$ of topological dimension $d=6$. We prove that, for $1\le p\le\infty$ and $\alpha\in\R$, the wave propagator $(\Id+t^2\cL)^{-\alpha/2}\ee^{\ii t\sqrt{\cL}}$ is $L^p$-bounded for some $t\neq0$ if and only if $\alpha\ge d\abs{1/p-1/2}$, with strict inequality required for $p=1$ and $p=\infty$. Under these conditions, the bounds are uniform in $t\in\R$. The necessary conditions follow from an asymptotic expansion of the wave kernel localized to the lowest Landau level. To prove sufficiency at the critical exponent, we develop cancellation among Landau levels to obtain an improved $L^1$ decay estimate for the wave kernel. Combining this estimate with an atomic argument, we establish the critical $H^1\to L^1$ bound.
\end{abstract}

\maketitle
\tableofcontents

\section{Introduction}
Fixed-time $L^p$ estimates for wave propagators measure the loss of spatial derivatives under wave propagation. For the Euclidean Laplacian on $\R^d$, Miyachi \cite{Miyachi1980} and Peral \cite{Peral1980} proved that, for $1<p<\infty$, the propagator
\begin{align*}
(\Id-t^2\Delta)^{-\frac\alpha2}\ee^{\ii t\sqrt{-\Delta}}
\end{align*}
is bounded on $L^p(\R^d)$, uniformly in $t\in\R$, if and only if
\begin{align*}
\alpha\ge(d-1)\abs{\frac1p-\frac12}.
\end{align*}
For positive second-order elliptic differential operators on compact manifolds, estimates uniform on bounded time intervals have the same loss. The upper estimate follows from the Seeger--Sogge--Stein theorem for Fourier integral operators \cite{SeegerSoggeStein1991}. The sharp loss reflects the $d-1$ nonvanishing principal curvatures of the cosphere of the principal symbol, which yields, in small time, a frequency Hessian of rank $d-1$ at stationary points of the half-wave phase.

Analogous wave estimates hold for sub-Laplacians on several classes of two-step stratified Lie groups. However, the loss of derivatives in wave propagation associated with nonelliptic operators in general sub-Riemannian settings is not yet fully understood. Let us first review the relevant known results. Let $G$ be a two-step stratified Lie group, so that its Lie algebra decomposes as $\mathfrak g=\mathfrak v\oplus\mathfrak z$, with
\begin{align*}
[\mathfrak v,\mathfrak v]=\mathfrak z,\qquad [\mathfrak g,\mathfrak z]=\{0\}.
\end{align*}
We denote by
\begin{align*}
d=\dim\mathfrak v+\dim\mathfrak z
\qquad\textnormal{and}\qquad
Q=\dim\mathfrak v+2\dim\mathfrak z
\end{align*}
the topological and homogeneous dimensions of $G$.
Let $\cL$ be the positive sub-Laplacian determined by an orthonormal basis of $\mathfrak v$.
The regularity question concerns $L^p$ estimates for the wave propagator
\begin{align*}
W_t^\alpha:=(\Id+t^2\cL)^{-\frac\alpha2}\ee^{\ii t\sqrt{\cL}}.
\end{align*}

We first recall two nondegeneracy conditions on stratified groups. For $\eta\in\mathfrak z^*$, let $J_\eta$ be the skew-symmetric map defined by
\begin{align*}
\ip{J_\eta x}{x'}=\eta([x,x']),
\qquad x,x'\in\mathfrak v.
\end{align*}
A stratified group satisfies the Moore--Wolf condition if $J_\eta$ is nonsingular for some $\eta\neq0$, and the Métivier condition if this holds for every $\eta\neq0$, see \cite{MooreWolf1973,Metivier1980}. The group is said to be of \(H\)-type if, for a suitable inner product on the center, one has 
\begin{align*}
J_\eta^2
=
-\abs\eta^2I_{\mathfrak v},
\end{align*} 
where $I_{\mathfrak v}$ is the identity map on $\mathfrak v$. A Heisenberg group is a $H$-type group with $\dim\mathfrak z=1$.

On the Heisenberg group, Nachman \cite{Nachman1982} described the support and singularities of the wave kernel. The $L^p$-boundedness of $W_t^\alpha$ was established by M\"uller and Stein \cite{MullerStein1999} for $\alpha>(d-1)\abs{1/p-1/2}$. In \cite{MullerSeeger2015}, M\"uller and Seeger obtained sharp estimates on $H$-type groups. Their results include boundedness at the endpoint $\alpha=(d-1)\abs{1/p-1/2}$ for $1<p<\infty$, as well as a local Hardy space estimate for $p=1$. This boundedness for $\alpha>(d-1)\abs{1/p-1/2}$ was recently extended to all M\'etivier groups by Martini and M\"uller \cite{MartiniMullerFIO}. Moreover, the authors of \cite{MartiniMullerNicolussi2023} show that $(d-1)\abs{1/p-1/2}$ is a lower bound for every bracket-generating sub-Laplacian. This shows that the regularity threshold above is sharp, although endpoint boundedness remains open in general. To the best of our knowledge, it remains unknown whether $\alpha>(d-1)\abs{1/p-1/2}$ is sufficient for the $L^p$-boundedness of $W_t^\alpha$ under the Moore--Wolf condition alone.

In this paper, we study the propagator $W_t^\alpha$ on the free two-step group $N_{3,2}$. For every $\eta\neq0$, the form $\eta([\cdot,\cdot])$ degenerates in exactly one horizontal direction, so this group lies outside the Moore--Wolf class.  We refer to Section~\ref{Sec2} for further details on the group structure and the corresponding analysis.

A special feature of $N_{3,2}$ is that, at a fixed nonzero horizontal position, the leading term of the kernel reflects the dependence of the longitudinal velocity on the frequency scale, see Proposition~\ref{Prop3.3}, and particularly Remark~\ref{Rem3.5} below. For this reason, we show that the regularity threshold for the $L^p$-boundedness of $W_t^\alpha$ on $N_{3,2}$ is $d\abs{1/p-1/2}$, rather than the value $(d-1)\abs{1/p-1/2}$ appearing in the results above. This changes expectations for analogous wave estimates on general two-step groups.

\begin{theorem}\label{Thm1.1}
Let $G=N_{3,2}$ be the free two-step group of topological dimension $d=6$. Let $1\leq p\leq\infty$, $\alpha\in\R$ and
\begin{align*}
\alpha_p:=6\abs{\frac1p-\frac12}.
\end{align*}
Then $W_t^\alpha$ is bounded on $L^p(G)$ for some $t\neq0$ if and only if $\alpha\geq\alpha_p$, with strict inequality required when $p=1$ or $p=\infty$. Under these conditions, the bound is uniform in $t\in\R$.
\end{theorem}

From Theorem~\ref{Thm1.1}, we also derive the following fixed-time estimate for the wave equation. 
\begin{corollary}\label{cor: main}
Let $1\leq p\leq\infty$, $\alpha\in\R$, and $\alpha_p=6\abs{1/p-1/2}$. Let $v(t,x)$ be the solution to the Cauchy problem
\begin{align*}
\begin{cases}
\partial_t^2 v(t,x)+\cL v(t,x)=0,\\
v(0,x)=v_0(x),\quad \partial_t v(0,x)=v_1(x),
\end{cases}
\end{align*}
with $v_0,v_1\in\mathcal S(G)$. Then the estimate
\begin{align*}
\norm{v(t,\cdot)}_{L^p(G)}
\leq C\left(\norm{(\Id+t^2\cL)^{\frac\alpha2}v_0}_{L^p(G)}
+\norm{t(\Id+t^2\cL)^{\frac{\alpha-1}2}v_1}_{L^p(G)}\right)
\end{align*}
holds for all such initial data at some $t\neq0$ if and only if $\alpha\geq\alpha_p$, with strict inequality required when $p=1$ or $p=\infty$. Moreover, under these conditions, the estimate holds uniformly in $t\in\R$.
\end{corollary}

\medskip
\paragraph{\bf Wave and multiplier thresholds}
Wave propagators are closely related to spectral multipliers, and the estimates established above yield a new relation between their boundedness thresholds that differs from the one previously conjectured. Define
\begin{align*}
T_{t,\Lambda}:=\ee^{\ii t\sqrt{\cL}}\chi\!\left(\frac{\abs t\sqrt{\cL}}\Lambda\right),
\qquad \chi\in C_c^\infty({\R_+^*}).
\end{align*}
We extend $\chi$ by zero at the origin, so that $T_{0,\Lambda}=0$. For a fixed compact set $K\Subset{\R_+^*}$, consider the estimates
\begin{align}\label{eq1.1}
\sup_{r>0}\norm{m(r\cL)}_{L^1(G)\to L^1(G)}\lesssim_{K,s}\norm{m}_{L^\infty_s(\R)},\qquad \supp m\subseteq K,
\end{align}
and
\begin{align}\label{eq1.2}
\sup_{t\neq0}\norm{T_{t,\Lambda}}_{L^1(G)\to L^1(G)}\lesssim_{\chi,s}\Lambda^s,\qquad\Lambda\ge1.
\end{align}
Here $L^\infty_s(\R)$ is the $L^\infty$-Sobolev space of order $s$, with the convention of \cite{MartiniMullerFIO}.
We deonte by
\begin{align*}
\varsigma_{\mathrm m}&:=\inf\{s\ge0:\text{\eqref{eq1.1} holds for every fixed}K\Subset\R_+^*\},
\end{align*}
and
\begin{align*}
\varsigma_{\mathrm w}&:=\inf\{s\ge0:\text{\eqref{eq1.2} holds for every }\chi\in C_c^\infty(\R_+^*)\},
\end{align*}
the multiplier and wave thresholds, respectively.

The Christ--Mauceri--Meda theorem \cite{Christ1991,MauceriMeda1990} gives $\varsigma_{\mathrm m}\le Q/2$ on stratified Lie groups. In the nonabelian two-step case, Martini and M\"uller \cite{MartiniMuller2016} sharpened this to
\begin{align*}
d/2\le\varsigma_{\mathrm m}<Q/2.
\end{align*}
In fact, the lower bound holds for stratified groups of arbitrary step  as well, see \cite{MartiniMullerNicolussi2023}.
The equality $\varsigma_{\mathrm m}=d/2$ is known for Euclidean spaces, Heisenberg, $H$-type, M\'etivier groups, and further classes of two-step groups \cite{Hormander1960,Hebisch1993,MullerStein1994,MartiniMullerFIO,MartiniMuller2014}. For the free two-step group $N_{3,2}$ considered in this paper, Martini and M\"uller \cite{MartiniMuller2013, MartiniMuller2016} proved that the multiplier threshold also satisfies $\varsigma_{\mathrm m}=d/2=3$.

On the other hand, the wave threshold $\varsigma_{\mathrm w}$ satisifies
\begin{align*}
\varsigma_{\mathrm m} - \frac12\le\varsigma_{\mathrm w}\le\varsigma_{\mathrm m}
\end{align*}
on general stratified Lie groups, see \cite{Muller1998, MartiniMullerFIO}. In Euclidean spaces and on $H$-type and M\'etivier groups, it is known that $\varsigma_{\mathrm w}=(d-1)/2$, see \cite{Peral1980,Miyachi1980,MullerStein1999,MullerSeeger2015,MartiniMullerFIO}. M\"uller and his collaborators also established the general lower bound $\varsigma_{\mathrm w}\ge(d-1)/2$, and suggested that, on stratified Lie groups of arbitrary step, equality $\varsigma_{\mathrm w}=(d-1)/2$ might hold whenever $\varsigma_{\mathrm m}=d/2$, see \cite{MartiniMullerFIO, MartiniMullerNicolussi2023}. However, Theorem~\ref{Thm1.1} shows that, on the free two-step group $N_{3,2}$, the wave and multiplier thresholds coincide:
\begin{align*}
\varsigma_{\mathrm w}=\varsigma_{\mathrm m}=\frac{d}{2}=3.
\end{align*}
This provides a counterexample to the above conjecture.

\medskip
\paragraph{\bf Strategy and organization}
We recall the group structure and the joint functional calculus in Section~\ref{Sec2}, then divide the proof of Theorem~\ref{Thm1.1} into two parts.

\medskip
\noindent\emph{Necessary conditions.}
We localize $T_{1,\Lambda}$ spectrally to restrict our analysis on the lowest Landau level.  The key observation is that, due to the degeneracy of $J_\eta$, the Gaussian factor in the kernel implies no decay along the radical of $J_\eta$, see Proposition~\ref{Prop3.3}. The kernel therefore contributes at a fixed horizontal position, and varying the frequency scale changes the longitudinal velocity, see Remark~\ref{Rem3.5}.

To obtain the lower $L^p$-bounds, we need to control the variation of the phase under group translations. The central displacement of order $\Lambda^{-1}$ obtained from the group law is compensated by the orthogonality in the longitudinal component. This allows us to obtain the necessary condition $\alpha\ge\alpha_p$.

For $p=1$ and $p=\infty$, the same argument does not exclude equality. The same asymptotic analysis gives, at $\alpha=3$, a lower bound for the $L^1$ mass of the localized kernel. Using again the orthogonality obtained from the group law, we show that this mass would tend to zero if the convolution kernel of $W_1^3$ were a finite measure. This contradiction implies the unboundedness of $W_1^3$ on $L^1(G)$ and $L^\infty(G)$.

\medskip 
\noindent\emph{Sufficient conditions.}
For $\alpha>\alpha_p$, the $L^p$-boundedness follows from a standard argument by combining the $L^1$-norm kernel estimate in \cite{MartiniMuller2013}, interpolation with the $L^2$-bound, and a dyadic decomposition. See Proposition~\ref{Prop2.3} and Theorem~\ref{thm: supercritical bd}. At the critical exponent $\alpha=\alpha_p$, however, this argument no longer gives a summable estimate over the dyadic frequencies.

To overcome this difficulty, we need careful analysis of the kernel at all Landau levels. Decomposing each dyadic wave frequency band $\Lambda$ according to the central frequency $H$. The key step is to establish the following decay estimate for the truncated kernel:
\begin{align*}
\norm{k_{\Lambda,H}}_{L^1(G)}
\lesssim
\min\left\{\frac H\Lambda,\frac{\Lambda^2}{H}\right\}^{-\beta}
\end{align*}
for some $\beta>0$ and $\Lambda\lesssim H\lesssim\Lambda^2$, see Proposition~\ref{prop:kernel H norm}. Subsections~\ref{sec: weighted} and~\ref{sec: decay} are devoted to establishing this improved estimate, which follows from a particularly delicate stationary phase analysis and allows us to sum over $H$ uniformly in $\Lambda$. As a consequence, we may prove an $H^1(G)\to L^1(G)$ estimate for $W_1^{3+\ii\gamma}$, and deduce the desired $L^p$-boundedness by interpolation.

\medskip
After establishing all the ingredients in Sections~\ref{sec: necessary} and \ref{sec: sufficient}, we conclude and give proofs of Theorem~\ref{Thm1.1} and Corollary~\ref{cor: main} in Section~\ref{sec: conclusion}.

\section{Preliminaries}\label{Sec2}
The proof uses the group structure in two ways: dilations remove the dependence on the magnitude of time, and the joint spectral calculus separates the oscillator from the free horizontal direction. We recall these facts in this section. We refer to \cite{FischerRuzhansky2016,Martini2011,MartiniMuller2013}. 

\medskip
The two-step group $G=N_{3,2}$ can be identified with $\R_x^3\times\R_u^3$, where the group law is given by
\begin{align*}
(x,u)\cdot(x',u')=\left(x+x',u+u'+\frac{x\times x'}2\right).
\end{align*}
We have the corresponding skew-symmetric map $J_\eta:\R^3\to\R^3$ defined by
\begin{align*}
J_\eta x=\eta\times x,\qquad\ker J_\eta=\R\eta\quad(\eta\neq0).
\end{align*}
Here $\times$ is the standard cross product on $\R^3$. Recall that the Lebesgue measure $\dd x\,\dd u$ is both left and right Haar measure. For every $g=(x,u)\in G$, the dilations
\begin{align*}
\delta_r(g)= \delta_r(x,u)=(rx,r^2u)
\end{align*}
have Jacobian $r^Q$, where $Q=3+2\times3=9$ is the homogeneous dimension. 

Let $e_1,e_2,e_3$ be the standard basis of $\R^3$, we denote the left-invariant vector fields generated by the horizontal layer by
\begin{align*}
X_j=\partial_{x_j}+\frac{x\times e_j}2\cdot\nabla_u,\qquad j=1,2,3,
\end{align*}
while the central vector fields by $U_j=\partial_{u_j}$. Thus
\begin{align*}
[X_i,X_j]=(e_i\times e_j)\cdot\nabla_u.
\end{align*}
We use through this paper the positive sub-Laplacian
\begin{align*}
\cL=-\sum_{j=1}^3X_j^2
\end{align*}
and the commuting central operators
\begin{align*}
\cU=(-\ii U_1,-\ii U_2,-\ii U_3)
\qquad\textnormal{and}\qquad
\abs{\cU}=\left(-\sum_{j=1}^3U_j^2\right)^{\frac12}.
\end{align*}
Note that $\cL$ is homogeneous, since
\begin{align*}
\cL(f\circ\delta_r)=r^2(\cL f)\circ\delta_r.
\end{align*}

For $r>0$ and $p\in[1,\infty]$, define
\begin{align*}
(\cD_r^{(p)}f)(g)=r^{\frac Qp}f({\delta_r (g)}),
\end{align*}
with the convention $r^{Q/\infty}=1$. Then $\cD_r^{(p)}$ is an $L^p(G)$-isometry and
\begin{align*}
(\cD_r^{(p)})^{-1}\cL\cD_r^{(p)}=r^2\cL.
\end{align*}
Consequently, for $t\neq0$,
\begin{equation}\label{eq2.1}
(\cD_{\abs t}^{(p)})^{-1}
\ee^{\ii\operatorname{sgn}(t)\sqrt{\cL}}
\chi\!\left(\frac{\sqrt{\cL}}\Lambda\right)
\cD_{\abs t}^{(p)}=
\ee^{\ii t\sqrt{\cL}}
\chi\!\left(\frac{\abs t\sqrt{\cL}}\Lambda\right).
\end{equation}

\medskip
The operators $\cL,-\ii U_1,-\ii U_2$ and $-\ii U_3$ are essentially self-adjoint and commute strongly, hence they admit a joint functional calculus \cite{Martini2011}. To be more precise, at a nonzero central frequency $\eta$, we split the horizontal space as $\eta^\perp\oplus\R\eta$. The first summand carries a two-dimensional Landau oscillator, while the second gives a free momentum. Accordingly, the joint spectral values of $\cL$ are
\begin{align*}
(2n+1)\abs\eta+\nu^2,\qquad n\in\{0,1,2,\ldots\},\quad \nu\in\R.
\end{align*}
Further, for $\eta\neq0$ and $\xi\in\R^3$, we set
\begin{align}\label{fml:proj}
\xi_{\parallel\eta}:=\xi\cdot\frac{\eta}{\abs\eta},\qquad \xi_{\perp\eta}:=\xi-\xi_{\parallel\eta}\frac{\eta}{\abs\eta}.
\end{align}

Let $L_n$ denote the $n$-th Laguerre polynomial of type zero, defined by the generating function
\begin{align}\label{def:Ln}
\sum_{n=0}^{\infty}s^n L_n(z)
&=\frac{1}{1-s}\exp\left(-\frac{zs}{1-s}\right),
\qquad |s|<1,
\end{align}
see \cite[Eq.~(18.12.13)]{DLMF}. We shall use its normalized version
\begin{align}\label{def:elln}
\ell_n^{(0)}(z):=2(-1)^n\ee^{-z}L_n(2z).
\end{align}
In particular,
\begin{align}\label{eq2.2}
\ell_0^{(0)}(z)=2\ee^{-z}.
\end{align}

The following joint kernel formula is proved in \cite{MartiniMuller2013}, see also \cite{FischerRicci2009} for the corresponding spherical transform. In \cite{MartiniMuller2013}, the Laguerre functions are normalized as $(-1)^n\ee^{-z}L_n(2z)$, and the integral has a factor $2(2\pi)^{-6}$. Here, their factor $2$ is included in $\ell_n^{(0)}$.
\begin{proposition}\label{Prop2.1}
Let $G_0:\R\times\R^3\to\C$ be a Schwartz function. The convolution kernel of $G_0(\cL,\cU)$ is
\begin{align*}
\begin{aligned}
K_{G_0(\cL,\cU)}(x,u)={}&(2\pi)^{-6}\int_{\R^3}\int_{\R^3}\sum_{n\ge0}G_0\big((2n+1)\abs\eta+\xi_{\parallel\eta}^2,\eta\big)\\
&\qquad\qquad\qquad\qquad{}\times\ell_n^{(0)}\!\left(\frac{\abs{\xi_{\perp\eta}}^2}{\abs\eta}\right)\ee^{\ii\xi\cdot x+\ii\eta\cdot u}\,\dd\xi\,\dd\eta,
\end{aligned}
\end{align*}
for all $(x,u)\in G$.
\end{proposition}

\medskip
We now establish the upper $L^p$ estimate for $T_{t,\Lambda}$, using the following $L^1$ kernel estimate from \cite{MartiniMuller2013}.

\begin{proposition}\label{Prop2.2}
Let $s>3$ and let $K\Subset\R_+^*$. If $F\in H^s(\R)$ and $\supp F\subset K$, then the convolution kernel $k_{F(\cL)}$ of $F(\cL)$ satisfies
\begin{align*}
\norm{k_{F(\cL)}}_{L^1(G)}
\lesssim_{K,s}\norm{F}_{H^s(\R)}.
\end{align*}
\end{proposition}

\begin{remark}
Proposition~\ref{Prop2.2} also gives \eqref{eq1.1} on $N_{3,2}$ for every $s>3$. Indeed, for $3<s'<s$ and multipliers supported in a fixed compact set $K\Subset\R_+$,
\begin{align*}
\norm{m}_{H^{s'}(\R)}\lesssim_{K,s,s'}\norm{m}_{L^\infty_s(\R)}.
\end{align*}
Applying Proposition~\ref{Prop2.2} at order $s'$, together with the homogeneity, proves the claim.
\end{remark}

Proposition~\ref{Prop2.2} converts the Sobolev regularity of a multiplier supported in a fixed spectral annulus into an operator norm bound. The following proposition gives an explicit upper bound for the growth of the $L^p$-norm of $T_{t,\Lambda}$ as $\Lambda$ increases, uniformly in $t$.

\begin{proposition}\label{Prop2.3}
Let $p\in[1,\infty]$ and $\alpha>\alpha_p$. Then, for every fixed compact set $\R_{+}^*$, 
\begin{align}\label{eq2.3}
\norm{T_{t,\Lambda}}_{L^p(G) \to L^p(G)}
&\lesssim_{\chi,p,\alpha}\Lambda^\alpha,
\qquad t\in\R,\quad \Lambda\ge1.
\end{align}
\end{proposition}

\begin{proof}
By \eqref{eq2.1}, we assume that $t=1$. For $\lambda>0$, set
\begin{align*}
H_\Lambda(\lambda)
&=\ee^{\ii\Lambda\sqrt\lambda}\chi(\sqrt\lambda),
\end{align*}
whose support lies in a fixed compact subset of $\R_{+}^*$. According to the standard Sobolev estimates, we have
\begin{align*}
\norm{H_\Lambda}_{H^s(\R)}
&\lesssim_{s,\chi}\Lambda^s,
\qquad s\ge0,\quad \Lambda\ge1.
\end{align*}
Since
\begin{align*}
T_{1,\Lambda}
&=H_\Lambda(\Lambda^{-2}\cL),
\end{align*}
Proposition~\ref{Prop2.2}, homogeneous dilation, and Young's inequality yield
\begin{align*}
\norm{T_{1,\Lambda}}_{L^1(G)\to L^1(G)}
+\norm{T_{1,\Lambda}}_{L^\infty(G)\to L^\infty(G)}
&\lesssim_{s,\chi}\Lambda^s,
\end{align*}
provided that $s>3$. The spectral theorem also gives
\begin{align*}
\norm{T_{1,\Lambda}}_{L^2(G)\to L^2(G)}
&\le\norm{\chi}_\infty.
\end{align*}
Interpolating this bound with the $L^1$ or $L^\infty$ bound, according to whether $p<2$ or $p>2$, we obtain
\begin{align*}
\norm{T_{1,\Lambda}}_{L^p(G)\to L^p(G)}
&\lesssim_{p,s,\chi}
\Lambda^{2s\abs{1/p-1/2}},
\qquad s>3.
\end{align*}
This proves \eqref{eq2.3} for $p\neq2$. The case where $p=2$ follows directly from the spectral theorem.
\end{proof}

\begin{remark}
By the spectral theorem, the estimate \eqref{eq2.3} also holds at the critical exponent $\alpha=\alpha_2=0$ when $p=2$. For $p\neq2$, the above proof crucially relies on Proposition~\ref{Prop2.2}, whose restriction $s>3$ yields only $\alpha>\alpha_p$. The general kernel estimate in Proposition~\ref{Prop2.2} in fact fails for $s\le3$. To see this at $s=3$, we set $F_\Lambda=\Lambda^{-3}H_\Lambda$. These multipliers have fixed compact spectral support and uniformly bounded $H^3$ norms. If Proposition~\ref{Prop2.2} held at $s=3$, the family of corresponding kernels would be relatively weakly compact in $L^1(G)$, by reflexivity of $H^3$. Therefore, by \cite[Theorem~4.30(b), p.~115]{Brezis2011}, for any $\varepsilon>0$, one can choose a compact set $B$, independent of $\Lambda$, such that 
\begin{align*}
\|k_{F_\Lambda(\mathcal L)}\|_{L^1(G)}
&\le |B|\|k_{F_\Lambda(\mathcal L)}\|_{L^\infty(G)} +\varepsilon,
\end{align*}
where
\begin{align*}
\|k_{F_\Lambda(\cL)}\|_{L^\infty(G)} &\lesssim_\chi \|F_\Lambda\|_{L^\infty(\R)} \lesssim_\chi \Lambda^{-3}.
\end{align*}
Consequently, $\|k_{F_\Lambda(\cL)}\|_1$ tends to $0$ as $\Lambda\to\infty$. This contradicts Proposition~\ref{Prop4.1} below, which gives, for $p=1$, 
\begin{align*}
\|k_{F_\Lambda(\cL)}\|_{L^1(G)} &=\Lambda^{-3}\norm{T_{1,\Lambda}}_{L^1(G)\to L^1(G)} \gtrsim_\chi 1.
\end{align*}
Thus the kernel estimate in Proposition~\ref{Prop2.2} fails at $s=3$ and hence for every $s<3$. We need a new argument to handle the wave kernel in the critical case.
\end{remark}

\section{Necessary conditions}\label{sec: necessary}
The proof of the necessary conditions in Theorem~\ref{Thm1.1} relies on an asymptotic expansion of the wave kernel. Let $\chi\in C_c^\infty(\R_+)$ be a cutoff function and write $T_\Lambda:=T_{1,\Lambda}$. We first isolate the lowest level to obtain a lower bound for the kernel obtained in Proposition~\ref{Prop2.1}. We compose $T_\Lambda$ with two auxiliary spectral cutoffs $\Pi_\Lambda$ and $P_\Lambda$, localizing $\sqrt{\cL}/\Lambda$ near $\tau_0$ and $|\cU|/\Lambda^2$ near $\rho_0$. We specify constants $\tau_0$ and $\rho_0$ later. These cutoffs have uniform operator bounds, see Lemma~\ref{Lem3.1}, and they are chosen so that only the lowest Landau level contributes to the kernel, see Lemma~\ref{Lem3.2}. We then evaluate by stationary phase in Proposition~\ref{Prop3.3}.

Choose $\tau_0>0$ with $\chi(\tau_0)\neq0$ and $\rho_0\in(\tau_0^2/3,\tau_0^2)$. There exist $0<\beta_1<\tau_0<\beta_2$ and $0<\gamma_1<\gamma_2$ such that
\begin{align}\label{eq3.1}
\frac{\beta_2^2}{3}<\gamma_1<\rho_0<\gamma_2 < \beta_1^2.
\end{align}
The lower bound $\beta_2^2/3<\gamma_1$ excludes the Landau levels $n\ge1$, see Lemma~\ref{Lem3.2}.

Choose nonnegative functions
\begin{align*}
\beta\in C_c^\infty((\beta_1,\beta_2)),\qquad
\psi\in C_c^\infty((\gamma_1,\gamma_2))
\end{align*}
such that $\beta(\tau_0)>0$ and $\psi(\rho_0)>0$, and define
\begin{align*}
q(\tau):=\overline{\chi(\tau)}\,\beta(\tau).
\end{align*}
Thus
\begin{align*}
\chi(\tau)\,q(\tau)=\abs{\chi(\tau)}^2\beta(\tau)\ge0.
\end{align*}
We define the corresponding auxiliary spectral localization operators
\begin{align*}
\Pi_\Lambda:=q\!\left(\frac{\sqrt{\cL}}\Lambda\right)\qquad\text{and}\qquad
P_\Lambda:=\psi\!\left(\frac{\abs{\cU}}{\Lambda^2}\right).
\end{align*}

We prove in the following lemma that these two operators are both uniformly bounded on $L^p(G)$.

\begin{lemma}\label{Lem3.1}
For every $p\in[1,\infty]$, the operators $P_\Lambda$ and $\Pi_\Lambda$ are both bounded on $L^p(G)$, uniformly for $\Lambda\ge1$.
\end{lemma}

\begin{proof}
Denote by $\Psi(\eta):=\psi(|\eta|)$. Since $\psi$ is supported away from zero, we know that $\Psi\in C_c^\infty(\R^3)$ and $\check\Psi\in L^1(\R^3)$. One the one hand, using Fourier inversion in the central variables, together with Young's inequality, we otbain
\begin{align*}
\norm{P_\Lambda}_{L^p(G)\to L^p(G)}
\le\int_{\R^3}\Lambda^6\abs{\check\Psi(\Lambda^2v)}\,\dd v
=\norm{\check\Psi}_{L^1(\R^3)},
\end{align*}
for all $1\le p\le\infty$.

On the other hand, we set $F(\lambda)=q(\sqrt\lambda)$ for $\lambda>0$ and extend $F$ by zero elsewhere. Then $\Pi_\Lambda=F(\Lambda^{-2}\cL)$ with $F\in C_c^\infty((0,\infty))$. Denote by $k=k_{F(\cL)}$ the convolution kernel of $F(\cL)$. Then, by homogeneity, the convolution kernel of $\Pi_\Lambda$ is given by $\Lambda^Q k(\delta_\Lambda g)$, where $Q$ is the homogeneous dimension of $G$.  Using Young's inequality once again, we obtain
\begin{align*}
\norm{\Pi_\Lambda}_{L^p(G)\to L^p(G)}
&\le\int_G\Lambda^Q\abs{k(\delta_\Lambda g)}\,\dd g
=\norm{k}_{L^1(G)},
\qquad 1\le p\le\infty.
\end{align*}
where $k$ belongs to $L^1(G)$ by Proposition~\ref{Prop2.2}. Note that both bounds above are independent of $\Lambda$.
\end{proof}

Therefore, the main object investigated in the rest of this section is the operator
\begin{align*}
S_\Lambda:=T_\Lambda \Pi_\Lambda P_\Lambda.
\end{align*}
This localization reduces the kernel formula to the lowest Landau level.

\subsection{Localized wave kernel}\label{Sec3}
This subsection aims to establish an asymptotic expansion of the wave kernel localized on the lowest Landau level. We first give its integral representation.

\begin{lemma}\label{Lem3.2}
Let $K_\Lambda$ be the convolution kernel of $S_\Lambda$. Then
\begin{align*}
\begin{aligned}
K_\Lambda(x,u)={}&(2\pi)^{-5}\Lambda^9\int_{\Sph^2}\int_0^\infty\int_{\R}r^3\ee^{-\frac{\Lambda^2r\abs{x_{\perp\omega}}^2}{4}}\ee^{\ii\Lambda(\sigma x\cdot\omega+\Lambda r u\cdot\omega+\sqrt{r+\sigma^2})}\\
&\qquad\qquad\qquad\qquad\quad{}\times\chi(\sqrt{r+\sigma^2})\,q(\sqrt{r+\sigma^2})\,\psi(r)\dd\sigma\dd r\dd\omega.
\end{aligned}
\end{align*}
Here $x_{\perp\omega}=x-(x\cdot\omega)\omega$ denotes the orthogonal projection of $x$ onto the plane $\omega^\perp$.
\end{lemma}

\begin{proof}
For each fixed $\Lambda$, the joint multiplier
\begin{align*}
(\lambda,\eta)\longmapsto
\ee^{\ii\sqrt\lambda}\chi\!\left(\frac{\sqrt\lambda}{\Lambda}\right)
q\!\left(\frac{\sqrt\lambda}{\Lambda}\right)
\psi\!\left(\frac{|\eta|}{\Lambda^2}\right),
\end{align*}
extended by zero for $\lambda\le0$, belongs to $C_c^\infty(\R\times\R^3)$, since both spectral cutoffs are supported away from zero. We deduce from Proposition~\ref{Prop2.1} that
\begin{align*}
\begin{aligned}
K_\Lambda(x,u)={}&(2\pi)^{-6}\int_{\R^3}\int_{\R^3}\sum_{n\ge0}\ell_n^{(0)}\!\left(\frac{\abs{\xi_{\perp\eta}}^2}{\abs\eta}\right)\ee^{\ii\xi\cdot x+\ii\eta\cdot u}\ee^{\ii \sqrt{(2n+1)\abs\eta+\xi_{\parallel\eta}^2}}\\
&\qquad\qquad{}\times\chi\!\left(\frac{\sqrt{(2n+1)\abs\eta+\xi_{\parallel\eta}^2}}\Lambda\right)q\!\left(\frac{\sqrt{(2n+1)\abs\eta+\xi_{\parallel\eta}^2}}\Lambda\right)\\
&\qquad\qquad{}\times\psi\!\left(\frac{|\eta|}{\Lambda^2}\right)\dd\xi\,\dd\eta.
\end{aligned}
\end{align*}

If the $n$-th summand in the integrand is nonzero, then
\begin{align*}
\tau:=\frac{\sqrt{(2n+1)\abs\eta+\xi_{\parallel\eta}^2}}{\Lambda}\in (\beta_1,\beta_2),\qquad r=\frac{\abs\eta}{\Lambda^2}\in (\gamma_1,\gamma_2).
\end{align*}
For $n\ge1$, in view of \eqref{eq3.1}, this would imply
\begin{align*}
\beta_2^2>\tau^2\ge(2n+1)r\ge3\gamma_1>\beta_2^2,
\end{align*}
a contradiction. Thus only $n=0$ remains, i.e.,
\begin{align*}
\begin{aligned}
K_\Lambda(x,u)={}&(2\pi)^{-6}\int_{\R^3}\int_{\R^3}2\,\ee^{-\frac{\abs{\xi_{\perp\eta}}^2}{\abs\eta}}\ee^{\ii\xi\cdot x+\ii\eta\cdot u+\ii \sqrt{\abs\eta+\xi_{\parallel\eta}^2}}\\
&\qquad\qquad\qquad\quad{}\times \chi\!\left(\frac{\sqrt{\abs\eta+\xi_{\parallel\eta}^2}}\Lambda\right)q\!\left(\frac{\sqrt{\abs\eta+\xi_{\parallel\eta}^2}}\Lambda\right)\psi\!\left(\frac{|\eta|}{\Lambda^2}\right)\dd\xi\,\dd\eta,
\end{aligned}
\end{align*}
according to \eqref{eq2.2}.

One the one hand, we write $\eta=\rho\omega$ in the polar coordinates, with $\rho>0$ and $\omega\in\Sph^2$. On the other hand, using the notations \eqref{fml:proj} and denoting for simplicity $\xi_{\parallel}=\xi_{\parallel\eta}$ and $\zeta=\xi_{\perp\eta}$, we decompose $\xi=\xi_{\parallel}\omega+\zeta$. According to the formula
\begin{align*}
\int_{\omega^\perp}2
\ee^{-\frac{\abs\zeta^2}\rho}
\ee^{\ii\zeta\cdot x_{\perp\omega}}\,\dd\zeta
=2\pi\rho\,\ee^{-\frac{\rho\abs{x_{\perp\omega}}^2}{4}},
\end{align*}
we obtain
\begin{align*}
\begin{aligned}
K_\Lambda(x,u)
={}&(2\pi)^{-5}\int_{\Sph^2}
\int_0^\infty\int_{\R}\rho^3
\ee^{-\frac{\rho\abs{x_{\perp\omega}}^2}{4}}
\ee^{\ii(\xi_{\parallel}x\cdot\omega+\rho u\cdot\omega
+\sqrt{\rho+\xi_{\parallel}^2})}\\
&\qquad\qquad\qquad\qquad\quad{}\times
\chi\!\left(\frac{\sqrt{\rho+\xi_{\parallel}^2}}{\Lambda}\right)
q\!\left(\frac{\sqrt{\rho+\xi_{\parallel}^2}}{\Lambda}\right)
\psi\!\left(\frac{\rho}{\Lambda^2}\right)
\dd \xi_{\parallel}\,\dd\rho\,\dd\omega.
\end{aligned}
\end{align*}
The stated formula follows by the changes of variables $\rho=\Lambda^2r$ and $\xi_{\parallel}=\Lambda\sigma$.
\end{proof}

We now determine the leading term of $K_\Lambda$ in a region where its amplitude is bounded below. Since the term involving $u$ in the phase of Lemma~\ref{Lem3.2} is $r(\Lambda u)\cdot\omega$, we write
\begin{align*}
x=R\theta,\qquad \Lambda u=Y\theta+Z,\qquad \theta\in\Sph^2,\quad Z\in\theta^\perp.
\end{align*}
The spectral point $(\rho_0,\sigma_0)$, with $\sigma_0:=\sqrt{\tau_0^2-\rho_0}$, determines the values
\begin{align*}
R_0:=\frac{\sigma_0}{\tau_0}\in(0,1),\qquad Y_0:=\frac{1}{2\tau_0}>0.
\end{align*}
Let $\mathcal N$ be a compact neighborhood of $(R_0,Y_0,0)$ in $(0,1)\times(0,\infty)\times\theta^\perp$. Taking $(R,Y,Z)\in\mathcal N$ such that $|R-R_0|$, $|Y-Y_0|$, and $|Z|$ have the same upper bound for every $\theta$.

\begin{proposition}\label{Prop3.3}
Let $\mathcal N$ be the compact neighborhood of $(R_0,Y_0,0)$ defined above.
Then, we have, as $\Lambda\to\infty$, 
\begin{align*}
K_\Lambda\!\left(R\theta,\Lambda^{-1}(Y\theta+Z)\right)
&=\Lambda^6\ee^{\ii\Lambda \frac{1-R^2}{4Y}}A(R,Y,Z)+O(\Lambda^5)
\end{align*}
uniformly for $\theta\in\Sph^2$ and $(R,Y,Z)\in\mathcal N$. Here
\begin{align*}
A(R,Y,Z)
&=\frac{1}{2\pi^3}\frac{\tau_*^2r_*^2}{R^2}\,\chi(\tau_*)q(\tau_*)\psi(r_*)\,\ee^{- \frac{r_*|Z|^2}{R^2}},
\end{align*}
where $\tau_*=(2Y)^{-1}$ and $r_*=(1-R^2)/(4Y^2)$. The neighborhood $\mathcal N$ may be chosen so that $A(R,Y,Z)\ge c_0>0$ throughout $\mathcal N$.
\end{proposition}

\begin{proof}
We first study the integral in $\omega$ for fixed $r$ and $\sigma$, that is, in polar coordinates,
\begin{align}
I_\Lambda(r,\sigma)
:=& \int_{\Sph^2}
\ee^{-\frac{\Lambda^2r |x_{\perp\omega}|^2}{4}}
\ee^{\ii\Lambda(\sigma x\cdot\omega+\Lambda r u\cdot\omega)}
\dd\omega \notag  \\
= &\int_{\Sph^2}
\ee^{-\frac{\Lambda^2rR^2}{4}(1-(\theta\cdot\omega)^2)}
\ee^{\ii\Lambda\left[(R\sigma+rY)\theta\cdot\omega+rZ\cdot\omega\right]}
\dd\omega. \label{eq:kernel inner}
\end{align}
Since the Gaussian in $I_\Lambda(r,\sigma)$ concentrates near $\omega=\pm\theta$, we can choose smooth cutoffs supported in small neighborhoods of $\theta$ and $-\theta$ on $\Sph^2$, say $\kappa^+(\omega)$ and $\kappa^-(\omega)$, each equal to one in a smaller neighborhood of the corresponding point. In the support of the remaining part, $1-(\theta\cdot\omega)^2$ is bounded from below, and $r$, $R$ are bounded away from zero. Therefore, we have $I_\Lambda(r,\sigma)=\mathrm{O}(\ee^{-c\Lambda^2 r})$ in this support, and the contribution from this part to $K_\Lambda$ is $O(\ee^{-c\Lambda^2})$, for some $c>0$ independent of $\Lambda$ and $\theta$.

\medskip
Let $K_\Lambda^\pm$ denote the integrals obtained by inserting the respective cutoffs $\kappa^\pm$ into the formula of $K_\Lambda$ in Lemma~\ref{Lem3.2}. We now turn to the contribution from $\omega$ near $\varepsilon\theta$, where $\varepsilon=\pm1$. In such case, we write
\begin{align*}
\omega=\varepsilon\theta\sqrt{1-|y|^2}+y,
\end{align*}
with $y\in\theta^\perp$. In these coordinates, we have
\begin{align*}
Z\cdot\omega=Z\cdot y, \quad
\theta\cdot\omega=\varepsilon\sqrt{1-|y|^2},
\quad\textnormal{and}\quad
\dd\omega=(1-|y|^2)^{-1/2}\dd y,
\end{align*}
since $Z\perp\theta$. Then, using \eqref{eq:kernel inner}, we can rewrite $K_\Lambda^\pm$ as
\begin{align*}
K_\Lambda^{\pm}\!\left(R\theta,\Lambda^{-1}(Y\theta+Z)\right)
={}&(2\pi)^{-5}\Lambda^9
\int_0^\infty\int_{\R} r^3 \ee^{\ii\Lambda \Phi_{\varepsilon}(r,\sigma)}
I_{\varepsilon,\Lambda}^{\perp}(r,\sigma)\\
&\qquad\qquad\qquad\quad{}\times
\chi(\sqrt{r+\sigma^2})\,q(\sqrt{r+\sigma^2})\,\psi(r)\dd\sigma\dd r,
\end{align*}
where the phase satisfies
\begin{align}\label{eq3.2}
\Phi_\varepsilon(r,\sigma)=\sqrt{r+\sigma^2}+\varepsilon(R\sigma+Yr),
\end{align}
and $I_{\varepsilon,\Lambda}^{\perp}(r,\sigma)$ denotes the integral over the plane $\theta^\perp$:
\begin{align*}
I_{\varepsilon,\Lambda}^{\perp}(r,\sigma) 
&:=
\int_{\theta^\perp}
\ee^{-\frac{\Lambda^2rR^2|y|^2}{4}}
\ee^{\ii\Lambda r Z\cdot y}
\ee^{-\ii\varepsilon\Lambda (R\sigma+Yr)(1-\sqrt{1-|y|^2})}
\frac{\kappa(y)}{\sqrt{1-|y|^2}}\dd y \\
&=
\Lambda^{-2} \int_{\theta^\perp}
\ee^{-\frac{rR^2|w|^2}{4}}\ee^{\ii r Z\cdot w}
\ee^{-\ii\varepsilon(R\sigma+Yr) \Lambda (1-\sqrt{1-|w|^2/\Lambda^2})}
\frac{\kappa(w/\Lambda)}{\sqrt{1-|w|^2/\Lambda^2}}\dd w,
\end{align*}

Note that
\begin{align}\label{eq:I perp decomp}
    \Lambda^{2} I_{\varepsilon,\Lambda}^{\perp}(r,\sigma) 
    = 
    \underbrace{\int_{\theta^\perp}
    \ee^{-\frac{rR^2|w|^2}{4}}\ee^{\ii r Z\cdot w} \dd w}_{=\,\frac{4\pi}{rR^2}\ee^{-r|Z|^2/R^2} }
    + 
    \underbrace{\vphantom{\int_{\theta^\perp}}E_{\varepsilon,\Lambda}(r,\sigma)}_{=\,\mathrm{O}(\Lambda^{-1})}.
\end{align}
The estimate of the remainder follows from the elementary decomposition 
\begin{align*}
\frac{\ee^{-\ii \varepsilon h_\Lambda(w)} \kappa(w/\Lambda)}{\sqrt{1-|w|^2/\Lambda^2}} - 1
=&
\left(\ee^{-\ii \varepsilon h_\Lambda(w)} - 1\right) \frac{\kappa(w/\Lambda)}{\sqrt{1-|w|^2/\Lambda^2}} \\
&+ \left(\frac{1}{\sqrt{1-|w|^2/\Lambda^2}} - 1\right)\kappa(w/\Lambda) 
+ \left(\kappa(w/\Lambda)-1\right),
\end{align*}
where $h_\Lambda(w):=(R\sigma+Yr) \Lambda (1-\sqrt{1-|w|^2/\Lambda^2})$, together with the facts that
\begin{align*}
\left|\ee^{-\ii\varepsilon h_\Lambda(w)}-1\right|
\le |R\sigma+Yr|\,\left|\Lambda\bigl(1-\sqrt{1-|w|^2/\Lambda^2}\bigr)\right|
\lesssim \frac{|w|^2}{\Lambda},
\end{align*}
since $r$ and $\sigma$ are both uniformly bounded in the current support, and that
\begin{align*}
\frac{1}{\sqrt{1-|w|^2/\Lambda^2}} - 1
\lesssim \frac{|w|^2}{\Lambda^2}.
\end{align*}

We deduce from the kernel expression and \eqref{eq:I perp decomp} that 
\begin{align*}
K_\Lambda^{\pm}\left(R\theta,\Lambda^{-1}(Y\theta+Z)\right)
={}&(2\pi)^{-5}\Lambda^7
\int_0^\infty\int_{\R}\ee^{\ii\Lambda \Phi_{\varepsilon}(r,\sigma)}
\left( a(r,\sigma) + e_{\varepsilon,\Lambda}(r,\sigma)\right) \dd\sigma\dd r,
\end{align*}
with
\begin{align*}
a(r,\sigma)=\frac{4\pi r^2}{R^2}
\chi(\sqrt{r+\sigma^2})\,q(\sqrt{r+\sigma^2})\,\psi(r)\,\ee^{-\frac{r|Z|^2}{R^2}},
\end{align*}
and 
\begin{align*}
e_{\varepsilon,\Lambda}(r,\sigma) = 
r^3\,\chi(\sqrt{r+\sigma^2})\,q(\sqrt{r+\sigma^2})\,\psi(r)\,E_{\varepsilon, \Lambda}(r,\sigma).
\end{align*}

On the one hand, in the support of $\kappa(w/\Lambda)$, the function $h_\Lambda(w)$ satisfies
\begin{align*}
|\partial_r h_\Lambda(w)|+|\partial_\sigma h_\Lambda(w)|
&\lesssim \frac{|w|^2}{\Lambda}, 
\end{align*}
that is, each derivative of $e^{-\ii\varepsilon h_\Lambda(w)}$ with respect to $r$ or $\sigma$ introduces at least one $\Lambda^{-1}$ factor, up to a polynomial in $w$. On the other hand, derivatives of $\ee^{-rR^2|w|^2/4}\ee^{\ii rZ\cdot w}$ introduce only polynomial factors in $w$. All these polynomial factors in $w$ can be controlled by the Gaussian decay in the intergral $\ee^{-c|w|^2}$. Using estimates above of $E_{\varepsilon,\Lambda}(r,\sigma)$, we obtain
\begin{align}\label{fml:remainder estimate}
\max_{\substack{j,k\ge 0,\,j+k\le M}}
\sup_{(r,\sigma)\in\mathbb R^2}
\left|\partial_r^j\partial_\sigma^k e_{\varepsilon,\Lambda}(r,\sigma)\right|
\lesssim_M \Lambda^{-1},
\end{align}
for every $M\in\mathbb N$. Note that this bound is uniform for both signs and $(R,Y,Z)\in\mathcal N$.

We now study the remaining integral in $(r,\sigma)$ by stationary phase. Let us set $\tau=\sqrt{r+\sigma^2}$, then we have $r=\tau^2-\sigma^2$ and $\dd r=2\tau\dd\tau$. The corresponding phase in this varaible is 
\begin{align}\label{eq: phase}
\Phi_\varepsilon(\tau^2-\sigma^2,\sigma)
&=\tau+\varepsilon\bigl(R\sigma+Y(\tau^2-\sigma^2)\bigr),
\end{align}
and the amplitude becomes
\begin{align*}
2\tau\bigl[a(\tau^2-\sigma^2,\sigma)+e_{\varepsilon,\Lambda}(\tau^2-\sigma^2,\sigma)\bigr],
\end{align*}
which is supported in a fixed compact set of $\{\tau>|\sigma|\}$.

In the case where $\varepsilon=1$, the derivative of $\Phi_+(\tau^2-\sigma^2,\sigma)$ with respect to $\tau$ is $1+2Y\tau\ge1$, in the corresponding support. Repeating integration by parts in $\tau$ then gives
\begin{align*}
K_\Lambda^+(R\theta,\Lambda^{-1}(Y\theta+Z))=\mathrm{O}(\Lambda^{-N}),
\end{align*}
for every $N\in\mathbb{N}$.

For $\varepsilon=-1$, the phase $\Phi_-(\tau^2-\sigma^2,\sigma)$ has a unique critical point
\begin{align*}
(\tau_*,\sigma_*)&=\left(\frac{1}{2Y},\frac{R}{2Y}\right),
\end{align*}
and its Hessian matrix is given by
\begin{align*}
\begin{pmatrix}
-2Y & 0 \\
0 & 2Y
\end{pmatrix}.
\end{align*}
Thus $(\tau_*,\sigma_*)$ is nondegenerate, and we deduce from the two dimensional stationary phase theorem, together with above remainder estimate \eqref{fml:remainder estimate}, that
\begin{align*}
K_\Lambda^-\!\left(R\theta,\Lambda^{-1}(Y\theta+Z)\right)
&=(2\pi)^{-5}\Lambda^7
\left[
\frac{C_*}{\Lambda}\,
\ee^{\ii \Lambda \Phi_{-}(\tau_*^2-\sigma_*^2,\sigma_*)}
2\tau_* a(\tau_*^2-\sigma_*^2,\sigma_*)
+O(\Lambda^{-2})
\right],
\end{align*}
where $\Phi_{-}(\tau_*^2-\sigma_*^2,\sigma_*)=(1-R^2)/(4Y)$, and the constant $C_*$ is explicitly given by
\begin{align*}
C_*=\frac{2\pi}{\sqrt{(2iY)(-2iY)}}=\frac{\pi}{Y}.
\end{align*}
See, for instance, \cite[Proposition~6, p.~344]{Stein1993} or \cite[Theorem~7.7.5, p.~220]{Hormander1983}.

Since $Y=(2\tau_*)^{-1}$ and $r_*=\tau_*^2-\sigma_*^2$, the coefficient of the leading term is therefore
\begin{align*}
(2\pi)^{-5}\frac{2\pi\tau_*}{Y}\,a(\tau_*^2-\sigma_*^2,\sigma_*)
&=\frac{1}{2\pi^3}\frac{\tau_*^2r_*^2}{R^2}\,
\chi(\tau_*)q(\tau_*)\psi(r_*)\,
\ee^{- \frac{r_*|Z|^2}{R^2}}
=A(R,Y,Z).
\end{align*}
We have obtained the estimate for the remainder term $K_\Lambda^-$. Combing it with the above estimate of $K_\Lambda^+$, as well as the exponentially small contribution away from $\pm\theta$, we prove the stated asymptotic expansion of $K_\Lambda$. 

Finally, note that $(\tau_*,r_*)=(\tau_0,\rho_0)$ at $(R,Y,Z)=(R_0,Y_0,0)$. By definition, we have $\chi(\tau_0)q(\tau_0)\psi(\rho_0)=|\chi(\tau_0)|^2\beta(\tau_0)\psi(\rho_0)>0$. It follows that $A(R_0,Y_0,0)>0$. The last statement in Proposition~\ref{Prop3.3} then follows by continuity.
\end{proof}

In the following, we use the above asymptotic expansion to establish the necessary conditions in Theorem~\ref{Thm1.1}.

\subsection{Lower norm estimates}
A direct consequence of the asymptotic expansion of $K_\Lambda$ is the following lower $L^1$ estimate for $K_\Lambda$.

\begin{corollary}\label{Cor3.4}
For all sufficiently large $\Lambda$,
\begin{align*}
\norm{K_\Lambda}_{L^1(G)}\gtrsim_\chi\Lambda^3.
\end{align*}
\end{corollary}

\begin{proof}
In the neighborhood $\mathcal{N}$ where $A\ge c_0$, Proposition~\ref{Prop3.3} gives $|K_\Lambda|\ge(c_0/2)\Lambda^6$ for all sufficiently large $\Lambda$. In the above introduced polar coordinates $x=R\theta$ and the orthogonal decomposition $\Lambda u=Y\theta+Z$, we have
\begin{align*}
\dd x\dd u=\Lambda^{-3}R^2\dd R\dd\theta\dd Y\dd Z.
\end{align*}
The corresponding region 
\begin{align}\label{def: omega}
\Omega_\Lambda
=\left\{\left(R\theta,\Lambda^{-1}(Y\theta+Z)\right):
\theta\in\mathbb S^2,\ (R,Y,Z)\in\mathcal N,\ Z\perp\theta\right\}
\subset\,G
\end{align}
has therefore Haar measure comparable to $\Lambda^{-3}$. It follows that
\begin{align*}
\norm{K_\Lambda}_{L^1(G)}
&\ge \int_{\Omega_\Lambda}|K_\Lambda(x,u)|\dd x\dd u
\ge \frac{c_0}{2}\Lambda^6|\Omega_\Lambda|
\gtrsim \Lambda^3,
\end{align*}
for all sufficiently large $\Lambda$.
\end{proof}

\begin{remark}\label{Rem3.5}
The phase analysis in Proposition~\ref{Prop3.3} and the kernel lower bound in Corollary~\ref{Cor3.4} help explain why, for $p\neq2$, the lowest Landau level on $N_{3,2}$ forces a loss of derivatives exceeding the threshold $(d-1)\abs{1/p-1/2}$ known for Euclidean spaces and M\'etivier groups.

For the Euclidean half-wave, the velocity remains unchanged along each frequency ray. On the lowest Landau level of $N_{3,2}$, however, changing the frequency scale can vary the velocity $Y=\Lambda u\cdot\theta$ along the longitudinal direction, by preserving the horizontal position $x=R\theta$. More precisely, if we rescale the stationary point map
\begin{align*}
(r_*,\sigma_*)\longmapsto (R_0,Y_0)
=\left(\frac{\sigma_*}{\sqrt{r_*+\sigma_*^2}},\frac{1}{2\sqrt{r_*+\sigma_*^2}}\right)
\end{align*}
by $(r_*, \sigma_*)\mapsto(s^2 r_*, s\sigma_*)$ for some $s>0$, we obtain a new stationary point with the same horizontal position $x=R_0\theta$, but with the longitudinal component $Y_0/s$. For $s$ sufficiently close to $1$, the rescaled stationary point remains in the region where the cutoffs are nonzero, and contributes to the leading term at $(R_0,Y_0/s)$.

On M\'etivier groups, including the Heisenberg group and $H$-type groups, rescaling the central frequency can also change the group velocity at the lowest Landau level. However, the amplitude at the corresponding stationary point is exponentially small. Indeed, on these groups, $J_\eta$ is invertible for every $\eta\neq0$, so the Gaussian factor at the lowest Landau level decays in every horizontal direction. On $N_{3,2}$, however, this factor depends only on the orthogonal projection of $x$ onto $\omega^\perp$. For $x=R\theta$, this projection vanishes when $\omega=\pm\theta$, so the Gaussian factor has no decays at both poles.

Proposition~\ref{Prop3.3} thus gives $\abs{K_\Lambda}\asymp\Lambda^6$ on a region of Haar measure $|\Omega_\Lambda|\asymp\Lambda^{-3}$. Hence the kernel localized to the lowest Landau level already satisfies $\norm{K_\Lambda}_1\gtrsim\Lambda^3$, as stated in Corollary~\ref{Cor3.4}. For comparison, the corresponding half-wave kernel on $\R^6$ has $L^1$ norm of order $\Lambda^{5/2}$, see for instance, \cite[Lemma~5.2(3)]{KatoMiyachiTomita2024}.
\end{remark}

Proposition~\ref{Prop3.3} gives an asymptotic formula for the kernel $K_\Lambda$ of the localized wave propagator $S_{\Lambda}$, from which Corollary~\ref{Cor3.4} yields a lower bound for its $L^1$ norm. To obtain lower $L^p$ norm bounds of $T_\Lambda$, we shall use the pointwise asymptotic formula and test $S_\Lambda$ on $L^p$-normalized bump functions at the natural group scale $\Lambda^{-1}$.

\begin{proposition}\label{Prop4.1}
Suppose that $p\in[1,\infty]$ and $\alpha_p=6|1/p-1/2|$. Then,
\begin{align*}
\norm{T_\Lambda}_{L^p(G)\to L^p(G)}
\gtrsim_{\chi,p}\Lambda^{\alpha_p},
\end{align*}
for all  sufficiently large $\Lambda$.
\end{proposition}

\begin{proof}
We first treat the case where $1\le p\le2$, then use duality for $2<p\le\infty$. Let $\mathcal N$ be the neighborhood described in Proposition~\ref{Prop3.3}, and choose a smaller compact neighborhood $\mathcal N'\Subset\operatorname{int}\mathcal N$ of $(R_0,Y_0,0)$. For $(R,Y,Z)\in\mathcal N'$, set
\begin{align*}
g:=\left(R\theta,\Lambda^{-1}(Y\theta+Z)\right),
\end{align*}
using the coordinates of Proposition~\ref{Prop3.3}. Moreover, denote by
\begin{align*}
    h
    :=\delta_{\Lambda^{-1}}(a,b)
    =\left(\frac a\Lambda,\frac b{\Lambda^2}\right),
    \qquad\forall (a,b)\in G.
\end{align*}

We shall use Proposition~\ref{Prop3.3} at the element
\begin{align*}
h^{-1}g
=\left(R\theta-\frac a\Lambda,\,
\frac1\Lambda\left(
Y\theta+Z-\frac R2a\times\theta-\frac b\Lambda
\right)\right).
\end{align*}
where the new horizontal component, after translation,  becomes $R'\theta'=R\theta-a/\Lambda$, with notations
\begin{align*}
R':=\left|R\theta-\frac a\Lambda\right|
\qquad\textnormal{and}\qquad
\theta':=\frac{R\theta-a/\Lambda}{R'}.
\end{align*}
Let $u'$ be the central component of $h^{-1}g$, we have
\begin{align*}
Y':=(\Lambda u')\cdot\theta'
=\left(Y\theta+Z-\frac b\Lambda\right)\cdot\theta',
\end{align*}
since $(a\times\theta)\cdot\theta'=0$. Denote by $Z'=\Lambda u'-Y'\theta'$. 
Then we have $Z'\cdot\theta'=0$, and $u'=\Lambda^{-1}(Y'\theta'+Z')$.
Hence, we obtain a similar decomposition with respect to the new horizontal direction $\theta'$.

Next, let $\varphi\in C_c^\infty(G)$ be a nonnegative test function normalized by $\norm{\varphi}_{L^p(G)}=1$. Suppose that its support is contained in a sufficiently small neighborhood of the identity, so that the leading terms of $K_\Lambda(h^{-1}g)$ do not cancel each other in the convolution integral. Say
\begin{align*}
    \operatorname{supp}\varphi\subset\{(a,b)\in G:|a|+|b|\le\varepsilon\},
\end{align*}
where $\varepsilon>0$ will be chosen later. 

Using the triangle inequality, we have
\begin{align}\label{estimate Rprime}
    |R'-R|\le \frac{|a|}{\Lambda}\lesssim \frac{\varepsilon}{\Lambda}.
\end{align}
It follows that $R'>0$ for all sufficiently large $\Lambda$, since $R$ is bounded away from zero on $\mathcal N'$. The identity $R(\theta'-\theta)=(R-R')\theta'-a/\Lambda$ then gives
\begin{align*}
|\theta'-\theta|\le\frac{2|a|}{\Lambda R}.
\end{align*}
According to the above estimate, together with the identity
\begin{align*}
Y'-Y
&= \left(Y\theta+Z-\frac b\Lambda\right)\cdot\theta' - (Y\theta+Z)\cdot\theta \\
&= (Y\theta+Z)\cdot(\theta'-\theta)-\frac{b\cdot\theta'}{\Lambda},
\end{align*}
we deduce that, for all $(a,b)\in\operatorname{supp}\varphi$,
\begin{align}\label{estimate Yprime}
|Y'-Y|&\lesssim |Y\theta+Z||\theta'-\theta|+\frac{|b|}{\Lambda}
\lesssim \frac{|a|}{\Lambda}+\frac{|b|}{\Lambda}
\lesssim \frac{\varepsilon}{\Lambda},
\end{align}
since $|Y\theta+Z|$ is bounded on the compact set $\mathcal N'$. Moreover, for the transverse component, we also have
\begin{align*}
|Z'-Z|
=\left|-\frac R2\,a\times\theta-\frac b\Lambda+(Y-Y')\theta'+Y(\theta-\theta')\right|
\lesssim \varepsilon.
\end{align*}
Since $\mathcal N'$ is compact and contained in the interior of $\mathcal N$, and the bounds defining $\mathcal N$ are independent of the horizontal component, the above estimates allow us to choose $\varepsilon$ small enough such that $(R',Y',Z')$ lies in the neighborhood $\mathcal N$ corresponding to $\theta'$. In particular, $A(R',Y',Z')\ge c_0$.

Denote by $\Phi_*(R,Y)=(1-R^2)/(4Y)$, where $R$ is bounded above and $Y$ is bounded away from zero on $\mathcal N$. We deduce from estimates \eqref{estimate Rprime} and \eqref{estimate Yprime} that
\begin{align*}
\Lambda|\Phi_*(R',Y')-\Phi_*(R,Y)|\lesssim \Lambda\bigl(|R'-R|+|Y'-Y|\bigr)\lesssim\varepsilon.
\end{align*}
Choose $\varepsilon$ so that the left-hand side is at most $\pi/3$. Then, applying Proposition~\ref{Prop3.3} at $h^{-1}g$, we obtain
\begin{align*}
\operatorname{Re}\!\left(\ee^{-\ii\Lambda\Phi_*(R,Y)}K_\Lambda(h^{-1}g)\right)
&\ge \frac{c_0}{2}\Lambda^6-C\Lambda^5
\ge \frac{c_0}{4}\Lambda^6,
\end{align*}
for every $(a,b)\in\operatorname{supp}\varphi$ and all sufficiently large $\Lambda$.

Now, define the function $f_\Lambda$ on $G$ by $f_\Lambda(g)=\Lambda^{Q/p}\varphi(\delta_\Lambda g)$, where $Q=9$ is the homogeneous dimension of the group $G$. Then, $f_\Lambda$ is nonnegative and satisfies $\norm{f_\Lambda}_{L^p(G)}=1$. Therefore,
\begin{align*}
|S_\Lambda f_\Lambda(g)|
&=\left|e^{-i\Lambda\Phi_*(R,Y)}S_\Lambda f_\Lambda(g)\right|\\
&\ge \operatorname{Re}\!\left(e^{-i\Lambda\Phi_*(R,Y)}S_\Lambda f_\Lambda(g)\right)\\
&=\int_G f_\Lambda(h)\,
\operatorname{Re}\!\left(e^{-i\Lambda\Phi_*(R,Y)}K_\Lambda(h^{-1}g)\right)\dd h.
\end{align*}
According to the change of variables $h=\delta_{\Lambda^{-1}}(a,b)$, we have $\dd h=\Lambda^{-Q}\dd a \dd b$ and
\begin{align*}
\int_G f_\Lambda(h)\dd h
=\Lambda^{Q/p-Q}\int_G\varphi(a,b)\dd a \dd b,
\end{align*}
where the last integral is a positive constant. We then obtain
\begin{align*}
|S_\Lambda f_\Lambda(g)|
\gtrsim \Lambda^{6-Q(1-1/p)}.
\end{align*}
Moreover, as in the proof of Corollary~\ref{Cor3.4}, the set of points $g$ corresponding to $\theta\in\Sph^2$ and $(R,Y,Z)\in\mathcal N'$ has Haar measure comparable to $\Lambda^{-3}$. Hence,
\begin{align*}
\norm{S_\Lambda}_{L^p(G)\to L^p(G)}
&\gtrsim \Lambda^{6-Q(1-1/p)-3/p}
=\Lambda^{6(1/p-1/2)},
\end{align*}
provided that $1\le p\le2$.

For $2<p<\infty$, since $\cL$ has real coefficients, we have
\begin{align*}
\norm{T_\Lambda}_{L^p(G)\to L^p(G)}
&=\norm{T_\Lambda^*}_{L^{p'}(G)\to L^{p'}(G)} \\
&=\norm{T_\Lambda}_{L^{p'}(G)\to L^{p'}(G)}
\gtrsim\Lambda^{6(1/p'-1/2)}
=\Lambda^{6(1/2-1/p)}.
\end{align*}
For $p=\infty$, the first equality follows from $L^1$--$L^\infty$ duality, since $T_\Lambda$ has an integrable convolution kernel. The proof is therefore complete.
\end{proof}

The lower bound in Proposition~\ref{Prop4.1} gives the following necessary condition for the $L^p(G)$-boundedness of $W_t^\alpha$.
\begin{corollary}\label{cor: necessary}
Let $1\le p\le\infty$ and $\alpha\in\R$. If $W_t^\alpha$ is bounded on $L^p(G)$ for some $t\neq0$, then $\alpha\ge\alpha_p$.
\end{corollary}

\begin{proof}
Suppose that $W_t^\alpha$ is bounded on $L^p(G)$ for some $t\neq0$. By \eqref{eq2.1} and complex conjugation, we assume again that $t=1$. Let $\chi\in C_c^\infty(\R_+^*)$ be a cutoff function, we denote by
\begin{align*}
T_\Lambda
&=\ee^{\ii\sqrt{\cL}}\chi\!\left(\frac{\sqrt{\cL}}{\Lambda}\right)
=W_1^\alpha(\Id+\cL)^{\alpha/2}\chi\!\left(\frac{\sqrt{\cL}}{\Lambda}\right),
\end{align*}
and claim that
\begin{align*}
\left\|(\Id+\cL)^{\alpha/2}\chi\!\left(\frac{\sqrt{\cL}}{\Lambda}\right)\right\|_{L^p(G)\to L^p(G)}
\lesssim\Lambda^\alpha.
\end{align*}
Together with Proposition~\ref{Prop4.1}, it follows that
\begin{align*}
\norm{W_1^\alpha}_{L^p(G)\to L^p(G)}
\gtrsim
\Lambda^{\alpha_p - \alpha},
\end{align*}
for all sufficiently large $\Lambda$. Since $W_1^\alpha$ is assumed to be bounded on $L^p(G)$, this implies that $\alpha \ge \alpha_p$.

To prove the claim, let $\lambda$ be the spectral variable of $\cL$, and set $\lambda=\Lambda^2\rho$. Then
\begin{align*}
(1+\lambda)^{\alpha/2}\chi\!\left(\frac{\sqrt{\lambda}}{\Lambda}\right)
=(1+\Lambda^2\rho)^{\alpha/2}\chi(\sqrt{\rho})
=\Lambda^\alpha(\Lambda^{-2}+\rho)^{\alpha/2}\chi(\sqrt{\rho}).
\end{align*}
Since $\rho \mapsto (\Lambda^{-2}+\rho)^{\alpha/2}\chi(\sqrt{\rho})$ is supported in a fixed compact subset of $\R_+^*$ and has uniformly bounded derivatives for $\Lambda\ge1$, we know from Proposition~\ref{Prop2.2} that the convolution kernel $k$ of $(\Lambda^{-2}\Id+\cL)^{\alpha/2}\chi(\sqrt{\cL})$ has bounded $L^1$ norm, uniformly in $\Lambda$. Applying the same multiplier to $\Lambda^{-2}\cL$, the operator then becomes
\begin{align*}
(\Lambda^{-2}\Id+\Lambda^{-2}\cL)^{\alpha/2}\chi\!\left(\frac{\sqrt{\cL}}{\Lambda}\right)
=\Lambda^{-\alpha}(\Id+\cL)^{\alpha/2}\chi\!\left(\frac{\sqrt{\cL}}{\Lambda}\right).
\end{align*}
By the homogeneity of $\cL$, its convolution kernel is $g\mapsto\Lambda^Q k(\delta_\Lambda g)$, and has $L^1$ norm uniformly bounded in $\Lambda$. The claim then follows from Young's inequality.
\end{proof}

\subsection{Endpoints}
For $p=1$ and $p=\infty$, the previous corollary gives the necessary condition $\alpha\ge3$, and the following proposition shows that this inequality must be strict.
\begin{theorem}\label{thm: critical unbounded}
For every $t\neq0$, the operator $W_t^3$ is unbounded on both $L^1(G)$ and $L^\infty(G)$.
\end{theorem}

\begin{proof}
By homogeneity, it suffices to consider the case where $t=1$. Using the cutoff functions defined in Section~\ref{Sec3}, we set
\begin{align*}
B_\Lambda=\chi\!\left(\frac{\sqrt{\cL}}{\Lambda}\right)\Pi_\Lambda P_\Lambda.
\end{align*}
Note that
\begin{align*}
B_\Lambda W_1^3
=B_\Lambda (I+\mathcal L)^{-3/2}e^{i\sqrt{\mathcal L}}
=(I+\mathcal L)^{-3/2}S_\Lambda.  
\end{align*}
By the same notations in Lemma~\ref{Lem3.2}, recall that the spectral value of $\cL$ is $\Lambda^2\tau^2$, where $\tau=\sqrt{r+\sigma^2}$. Then, the factor $(\Id+\cL)^{-3/2}$ multiplies the amplitude in Lemma~\ref{Lem3.2} by $\Lambda^{-3}m_\Lambda(\tau)$, with
\begin{align*}
m_\Lambda(\tau)=(\Lambda^{-2}+\tau^2)^{-3/2}.
\end{align*}
On the one hand, since $\chi(\tau)q(\tau)$ is supported in a fixed compact subset of $\R_{+}^{*}$, each derivative of $m_\Lambda$ is bounded in such support uniformly in $\Lambda\ge1$. On the other hand, $m_\Lambda$ is independent of the central frequency direction $\omega$. Thus, after angular integration over $\theta^\perp$ in the proof of Proposition~\ref{Prop3.3}, it multiplies both the amplitude $a$ and the remainder $e_{\varepsilon,\Lambda}$. In particular, $m_\Lambda e_{\varepsilon,\Lambda}$ satisfies a similar bound of order $\Lambda^{-1}$ as \eqref{fml:remainder estimate}. The stationary phase argument therefore gives
\begin{align*}
\widetilde K_\Lambda\!\left(R\theta,\Lambda^{-1}(Y\theta+Z)\right)
&=\Lambda^3\ee^{\ii\Lambda(1-R^2)/(4Y)}m_\Lambda(\tau_*)A(R,Y,Z)+O(\Lambda^2),
\end{align*}
where $\widetilde K_\Lambda=k_{B_\Lambda W_1^3}$ denotes the convolution kernel of $B_\Lambda W_1^3$, and $\tau_*=(2Y)^{-1}$. Note that $A\ge c_0>0$ and $m_\Lambda(\tau_*)$ is bounded below by a positive constant. Therefore, $|\widetilde K_\Lambda|\gtrsim\Lambda^3$ on $\Omega_\Lambda$, where $\Omega_\Lambda$ is defined in \eqref{def: omega}, and we know its measure $|\Omega_\Lambda|\asymp\Lambda^{-3}$. It follows that
\begin{align}\label{fml:K upperbound}
\int_{\Omega_\Lambda}|\widetilde K_\Lambda(g)|\,\dd g\gtrsim1.
\end{align}

We have essentially repeated the proofs of Proposition~\ref{Prop3.3} and Corollary~\ref{Cor3.4} for the operator $B_\Lambda W_1^3$. We shall use this $L^1$ estimate to prove by contradiction that $W_1^3$ is unbounded on $L^1(G)$.

Suppose now that $W_1^3$ is bounded on $L^1(G)$. Since it commutes with left translations, there is a finite complex measure $\mu$ on $G$ such that $W_1^3f=f*\mu$, for all $f\in L^1(G)$. See, for instance, \cite[Theorem~1]{Wendel1952}. 

Let $k$ be the convolution kernel of $B_1$. By Proposition~\ref{Prop2.2} and Lemma~\ref{Lem3.1}, we have $k\in L^1(G)$. By homogeneity, $B_\Lambda$ has kernel $k_\Lambda(g)=\Lambda^Q k(\delta_\Lambda g)$. Applying $B_\Lambda$ to $W_1^3f=f*\mu$ implies $\widetilde K_\Lambda=\mu*k_\Lambda$, and therefore
\begin{align*}
\int_{\Omega_\Lambda}|\widetilde K_\Lambda(g)| \dd g
&\le 
\int_G\left[\int_G
\mathbf 1_{\Omega_\Lambda}(g)\,|k_\Lambda(h^{-1}g)|\,dg
\right]d|\mu|(h) \\
&\le \int_G\int_G
\mathbf 1_{\Omega_\Lambda}\!\left(h\,\delta_{\Lambda^{-1}}(a,b)\right)
|k(a,b)| \dd a \dd b \dd|\mu|(h).
\end{align*}
Here, we have used the change of variables $g=h\,\delta_{\Lambda^{-1}}(a,b)$ as in Proposition~\ref{Prop4.1}.

Next, let us show that, for each fixed $h:=(x',u')$ and $(a,b)$ in $G$, the point
\begin{align*}
(x_\Lambda,u_\Lambda)
:=h\,\delta_{\Lambda^{-1}}(a,b)
=\left(x'+\frac a\Lambda,\,
u'+\frac{x'\times a}{2\Lambda}+\frac b{\Lambda^2}\right)
\end{align*}
lies outside $\Omega_\Lambda$ for sufficiently large $\Lambda$.
By the definition \eqref{def: omega} of $\Omega_\Lambda$, every element $(x,u)$ in $\Omega_\Lambda$ should satsify
\begin{align*}
x\neq0,\qquad |u|\le C\Lambda^{-1},\qquad
u\cdot\frac{x}{|x|}\ge c\Lambda^{-1},
\end{align*}
for some $C>0$ and $c>0$ independent of $\Lambda$. On the one hand, if $u'\neq0$, then $u_\Lambda\to u'$, so $|u_\Lambda|>C\Lambda^{-1}$ for sufficiently large $\Lambda$. On the other hand, if $u'=0$, the identity
\begin{align*}
(x'\times a)\cdot x_\Lambda
=(x'\times a)\cdot\left(x'+\frac a\Lambda\right)=0
\end{align*}
gives, whenever $x_\Lambda\neq0$,
\begin{align*}
u_\Lambda\cdot\frac{x_\Lambda}{|x_\Lambda|}
=\frac1{\Lambda^2}\,b\cdot\frac{x_\Lambda}{|x_\Lambda|}
\le\frac{|b|}{\Lambda^2}
<\frac c\Lambda,
\end{align*}
provided that $\Lambda$ is large enough. Note that $(x_\Lambda,u_\Lambda)$ with $x_\Lambda=0$ is already outside $\Omega_\Lambda$. Hence, in all cases, $(x_\Lambda,u_\Lambda)$ lies outside $\Omega_\Lambda$ for all sufficiently large $\Lambda$, that is, $\mathbf{1}_{\Omega_\Lambda}(x_\Lambda,u_\Lambda)\to0$ as $\Lambda\to\infty$. Since $|\mu|(G)<\infty$ and $k\in L^1(G)$, we deduce from the dominated convergence theorem that
\begin{align*}
\lim_{\Lambda\to\infty}\int_{\Omega_\Lambda}|\widetilde K_\Lambda(g)|\,\dd g=0,
\end{align*}
which contradicts the lower bound \eqref{fml:K upperbound}. Hence, the propagator $W_1^3$ is unbounded on $L^1(G)$.

Since $\cL$ has real coefficients, we have $\overline{W_1^3 f}=W_{-1}^3\,\overline f$. Therefore, the propagator $W_{-1}^3$ is also unbounded on $L^1(G)$. If $W_1^3$ were bounded on $L^\infty(G)$, then for any $f,v\in C_c^\infty(G)$,
\begin{align*}
\norm{W_{-1}^3 f}_{L^1(G)}
= \sup_{\|v\|_\infty\le1}
|\langle W_{-1}^3 f,v\rangle|
= \sup_{\|v\|_\infty\le1}
|\langle f, W_{1}^3 v\rangle|
\lesssim \|f\|_{L^1(G)},
\end{align*}
a contradiction. This completes the proof.
\end{proof}

\section{Sufficient conditions}\label{sec: sufficient}
We prove in this section the sufficient conditions for the $L^p(G)$-boundedness of $W_t^\alpha$. We first consider the case where $\alpha>\alpha_p=6\abs{1/p-1/2}$. On each dyadic frequency band, the smoothing factor in $W_t^\alpha$ gives in this case enough decay to sum the bounds from Proposition~\ref{Prop2.3}. We then turn to the critical case $\alpha=\alpha_p$ for $1<p<\infty$, where we shall need more precise estimates for the wave kernel.

\begin{theorem}\label{thm: supercritical bd}
Let $1\le p\le\infty$ and $\alpha>\alpha_p$. Then
\begin{align*}
\norm{W_t^\alpha}_{L^p(G)\to L^p(G)}<\infty.
\end{align*}
uniformly in $t\in\R^*$.
\end{theorem}

\begin{proof}
We assume again that $t=1$. Let $\vartheta_0\in C_c^\infty(\R_+)$ and  $\vartheta\in C_c^\infty(\R_+^*)$ be two cutoff functions such that
\begin{align*}
\vartheta_0(\lambda)+\sum_{j\ge1}\vartheta(2^{-j}\lambda)=1,
\qquad \lambda\ge0.
\end{align*}
We apply this partition of unity to the spectral variable of $\sqrt{\cL}$, then write
\begin{align*}
W_1^\alpha
=\vartheta_0(\sqrt{\cL})W_1^\alpha
+\sum_{j\ge1}\vartheta(2^{-j}\sqrt{\cL})W_1^\alpha.
\end{align*}

The low-frequency term has multiplier $\vartheta_0(\lambda)(1+\lambda^2)^{-\alpha/2}\ee^{\ii\lambda}$, which is compactly supported in $\R_+$. We deduce from \cite[Proposition~2.1(ii)]{MartiniMullerFIO} that its convolution kernel belongs to $L^1(G)$. Hence, Young's inequality implies
\begin{align*}
\norm{\vartheta_0(\sqrt{\cL})W_1^\alpha}_{L^p(G)\to L^p(G)}
\lesssim 1.
\end{align*}

For the high-frequency terms, we set $\lambda=2^j \rho$ as in the proof of Corollary~\ref{cor: necessary}, and write
\begin{align*}
\vartheta(2^{-j}\lambda)(1+\lambda^2)^{-\alpha/2}
= 2^{-j\alpha}\chi_j(2^{-j}\lambda),
\end{align*}
with $\chi_j(\rho)=\vartheta(\rho)(2^{-2j}+\rho^2)^{-\alpha/2}$. Then, all the functions $\chi_j$ are smooth and compactly supported in $\R_+^*$, and all their derivatives are bounded uniformly in $j$. Then, we apply Proposition~\ref{Prop2.3} with $\Lambda=2^j$ to obtain
\begin{align*}
\norm{\vartheta(2^{-j}\sqrt{\cL})W_1^\alpha}_{L^p(G)\to L^p(G)}
&=2^{-j\alpha}\left\|\ee^{\ii\sqrt{\cL}}\chi_j(2^{-j}\sqrt{\cL})\right\|_{L^p(G)\to L^p(G)}\\
&\lesssim 2^{-j\alpha}2^{js_0}
=2^{-j(\alpha-s_0)},
\end{align*}
for any $s_0\in(\alpha_p,\alpha)$. The last term is summable over $j\ge1$. Together with the low-frequency estimate, we prove the theorem.
\end{proof}

\medskip
At the critical exponent $\alpha=\alpha_p$, the argument above no longer provides a summable estimate. As shown in Theorem~\ref{thm: critical unbounded}, the operator $W_t^{3}$ is unbounded in $L^1(G)$ and $L^\infty(G)$, it remains then to prove the $L^p$-boundedness of $W_t^{\alpha_p}$ for $1<p<\infty$.

In the proof of Proposition~\ref{Prop4.1}, we isolated the lowest Landau level to obtain a lower bound. To establish the upper bound at the critical exponent, we need to understand the contribution of the wave kernel at each Landau level, and control the sum over all levels. We will establish in Proposition~\ref{prop:kernel H norm} an improved kernel estimate and use it to obtain the $H^1(G)\to L^1(G)$ bound for $W_1^{3+\ii\gamma}$.  This is the core result in this section. For $1<p<2$, the $L^p$-boundedness of $W_t^{\alpha_p}$ follows by complex interpolation between this bound and the $L^2(G)\to L^2(G)$ bound for $W_1^{\ii\gamma}$. The case $2<p<\infty$ follows by duality and complex conjugation. We state and prove the corresponding result in Theorem~\ref{thm: critical bd} at the end of this section.

We decompose each wave band according to the size of the central frequency. Let $\chi\in C_c^\infty(\R_+^*)$. For $\Lambda\ge2$, $\Lambda\lesssim H\lesssim\Lambda^2$, and $\gamma\in\R$, denote by $k_{\Lambda,H}$ the convolution kernel of
\begin{align}\label{def: operator sec: sufficient}
\chi\left(\frac{\sqrt{\cL}}{\Lambda}\right)
\chi\left(\frac{\abs{\cU}}{H}\right)
W_1^{3+\ii\gamma}.
\end{align}
Using Proposition~\ref{Prop2.1} as in the proof of Lemma~\ref{Lem3.2}, we obtain an integral representation for the kernel $k_{\Lambda,H}$. Here, the cutoff functions will not reduce the sum to the term $n=0$. We have to study the transverse integral involving the Laguerre function $\ell_n^{(0)}$ for all $n\in\mathbb{N}$.

\begin{lemma}\label{lem: kernel higher}
Let $\gamma\in\R$ and $m=2n+1\in\mathbb{N}^*$. The kernel $k_{\Lambda,H}$ satisfies the expression:
\begin{align*}
k_{\Lambda,H}(x,u)
&=(2\pi)^{-5}\sum_{n\ge0}
\int_{\mathbb S^2}\int_0^\infty\int_{\mathbb R}
\rho^3 e^{-\frac{\rho\abs{x_{\perp\omega}}^2}{4}}
\ee^{\ii(\sqrt{m\rho+\nu^2}+\nu x\cdot\omega+\rho\, u\cdot\omega)} L_n\left(\frac{\rho\abs{x_{\perp\omega}}^2}{2}\right)\\
&\qquad\qquad\qquad\times\chi\!\left(\frac{\sqrt{m\rho+\nu^2}}{\Lambda}\right)
\chi\!\left(\frac{\rho}{H}\right)
\,(1+m\rho+\nu^2)^{-\frac{3+\ii\gamma}{2}}
\dd\nu \dd\rho \dd \omega,
\end{align*}
where $x_{\perp\omega}=x-(x\cdot\omega)\,\omega$.
\end{lemma}

\begin{proof}
By Proposition~\ref{Prop2.1}, the kernel $k_{\Lambda,H}$ is given by
\begin{align}\label{fml:kernel H fourier}
k_{\Lambda,H}(x,u)
&=(2\pi)^{-6}\sum_{n\ge0}\int_{\R^3}\int_{\R^3}
\ee^{\ii(\sqrt{m\rho+\nu^2}+\xi\cdot x+\eta\cdot u)}
\ell_n^{(0)}\left(\frac{\abs{\zeta}^2}{\rho}\right)\notag\\
&\qquad\qquad\qquad\times\chi\left(\frac{\sqrt{m\rho+\nu^2}}{\Lambda}\right)
\chi\left(\frac{\rho}{H}\right)
(1+m\rho+\nu^2)^{-\frac{3+\ii\gamma}{2}}\dd\xi\,\dd\eta,
\end{align}
where $m=2n+1$, $\eta=\rho\omega$, $\nu=\xi\cdot\omega$, and $\zeta=\xi_{\perp\eta}$. As the proof of Lemma~\ref{Lem3.2}, decomposing $\xi=\nu\omega+\zeta$, we obtain
\begin{align*}
k_{\Lambda,H}(x,u)
&=(2\pi)^{-6}\sum_{n\ge0}\int_{\R^3}\int_{\R}
\ee^{\ii(\sqrt{m\rho+\nu^2}+\nu x\cdot\omega+\eta\cdot u)}
\left(\int_{\omega^\perp}
\ell_n^{(0)}\left(\frac{\abs\zeta^2}{\rho}\right)
\ee^{\ii\zeta\cdot x_{\perp\omega}}\dd\zeta\right)\\
&\qquad\qquad\qquad\qquad\times\chi\left(\frac{\sqrt{m\rho+\nu^2}}{\Lambda}\right)
\chi\left(\frac{\rho}{H}\right)
(1+m\rho+\nu^2)^{-\frac{3+\ii\gamma}{2}}
\dd\nu\dd\eta.
\end{align*}
Note that, for fixed $\Lambda$ and $H$, the above integrals are restricted to $\abs{\nu}\lesssim\Lambda$ and $\rho=\abs{\eta}\asymp H$, and are therefore finite. Moreover, since $(2n+1)\rho\le m\rho+\nu^2\lesssim\Lambda^2$, only finitely many terms contribute to the sum.

It remains to compute the tranverse integral over $\omega^\perp$. According to the definitions \eqref{def:Ln} and \eqref{def:elln}, we have, for $|s|<1$, 
\begin{align*}
\sum_{n\ge0}s^n\ell_n^{(0)}\left(\frac{\abs\zeta^2}{\rho}\right)
&=\frac{2}{1+s}
\exp\left(-\frac{1-s}{1+s}\frac{\abs\zeta^2}{\rho}\right).
\end{align*}
Taking the Fourier transform for both sides in $\zeta$ over the plane $\omega^\perp$, we obtain
\begin{align*}
\sum_{n\ge0}s^n
\int_{\omega^\perp}
\ell_n^{(0)}\left(\frac{\abs\zeta^2}{\rho}\right)
\ee^{\ii\zeta\cdot x_{\perp\omega}}\dd\zeta
&=\frac{2}{1+s}\int_{\omega^\perp}
\exp\left(-\frac{1-s}{1+s}\frac{\abs\zeta^2}{\rho}\right)
\ee^{\ii\zeta\cdot x_{\perp\omega}}\dd\zeta\\
&=\frac{2\pi\rho}{1-s}
\exp\left(-\frac{\rho\abs{x_{\perp\omega}}^2}{4}\frac{1+s}{1-s}\right)\\
&=2\pi\rho\,\ee^{-\frac{\rho\abs{x_{\perp\omega}}^2}{4}}
\sum_{n\ge0}s^n L_n\left(\frac{\rho\abs{x_{\perp\omega}}^2}{2}\right).
\end{align*}
Therefore, comparing the coefficients gives
\begin{align}\label{eq: tranverse Fourier}
\int_{\omega^\perp}
\ell_n^{(0)}\left(\frac{\abs\zeta^2}{\rho}\right)
\ee^{\ii\zeta\cdot  x_{\perp\omega}}\dd\zeta
&=2\pi\rho\,\ee^{-\frac{\rho\abs{x_{\perp\omega}}^2}{4}}
L_n\left(\frac{\rho\abs{x_{\perp\omega}}^2}{2}\right).
\end{align}
For $n=0$, this is actually the transverse Gaussian integral used in the proof of Lemma~\ref{Lem3.2}. Substituting this identity into the kernel formula above, we obtain
\begin{align}\label{fml:kernel H}
k_{\Lambda,H}(x,u)
&=(2\pi)^{-5}\sum_{n\ge0}\int_{\R^3}\int_{\R}
\rho\,\ee^{-\frac{\rho\abs{x_{\perp\omega}}^2}{4}}
L_n\left(\frac{\rho\abs{x_{\perp\omega}}^2}{2}\right)
\ee^{\ii(\sqrt{m\rho+\nu^2}+\nu x\cdot\omega+\eta\cdot u)}\notag\\
&\qquad\qquad\qquad\times\chi\left(\frac{\sqrt{m\rho+\nu^2}}{\Lambda}\right)
\chi\left(\frac{\rho}{H}\right)
(1+m\rho+\nu^2)^{-\frac{3+\ii\gamma}{2}}
\dd\nu\dd\eta.
\end{align}
The proof is therefore completed by passing to polar coordinates.
\end{proof}

\subsection{Weighted kernel estimates}\label{sec: weighted}
In the following, we prove two propositions on the estimates of the kernel $k_{\Lambda,H}$ based on the above formula. One is a weighted $L^2$ estimate that controls the kernel where $\abs x+(H/\Lambda)\abs u$ is large. The other is an $L^1$ estimate that is summable over the dyadic central frequency scales $H$ for each fixed $\Lambda$.

\begin{proposition}\label{lem:kernel L2}
Let $\Lambda\ge2$ and $\Lambda\lesssim H\lesssim\Lambda^2$. Then, we have 
\begin{align}\label{est: kernel L2}
\norm{\left(1+\abs x+\frac H\Lambda\abs u\right)^j k_{\Lambda,H}}_{L^2(G)}
&\lesssim_j \left(\frac H\Lambda\right)^{3/2},
\end{align}
for every nonnegative integer $j$.
\end{proposition}

\begin{proof}
Note first that, in the spectral support of the cutoff functions in the kernel formula \eqref{fml:kernel H}, we have $\rho\asymp H$ and $m\rho+\nu^2\asymp\Lambda^2$. In particular, $\abs\nu\lesssim\Lambda$ and $m\lesssim\Lambda^2/H$. Let $1\le N\lesssim\Lambda^2/H$ be a positive integer, and denote by $k_{\Lambda,H,N}$ the kernel obtained by restricting the sum in 
\eqref{fml:kernel H} to $m=2n+1\le N$. Let $C_\chi$ be that positive constant such that $m\le C_\chi\Lambda^2/H$, and set $N=\lceil C_\chi\Lambda^2/H\rceil$.  With this choice of $N$, the kernels $k_{\Lambda,H,N}$ and $k_{\Lambda,H}$ coincide. It therefore suffices to prove the truncated kernel estimate
\begin{align}\label{est: kernel N L2}
\norm{\left(1+\abs x+\sqrt{\frac HN}\abs u\right)^j k_{\Lambda,H,N}}_{L^2(G)}
&\lesssim_j \Lambda^{-5/2}H^2\sqrt N.
\end{align}
Lemmas~\ref{lem: horizontal weight} and~\ref{lem:weight central} below give \eqref{est: kernel N L2} for every integer $1\le N\lesssim\Lambda^2/H$. Taking $N=\lceil C_\chi\Lambda^2/H\rceil$ then gives \eqref{est: kernel L2}.
\end{proof}

\begin{lemma}\label{lem: horizontal weight}
For every nonnegative integer $j$, we have
\begin{align}\label{est: horizontal weight}
\norm{|x|^j k_{\Lambda,H,N}}_{L^2(G)}
\lesssim_{j}\Lambda^{-5/2}H^2\sqrt N.
\end{align}
\end{lemma}

\begin{proof}
Accoriding to \eqref{fml:kernel H}, we rewrite the truncated kernel as
\begin{align}\label{eq: kernel N fourier}
k_{\Lambda,H,N}(x,u)
=(2\pi)^{-5}\int_{\mathbb R^3}\ee^{\ii\eta\cdot u}
\int_{\mathbb R}\ee^{\ii\nu x\cdot\omega}
\sum_{2n+1\le N} A_n(\eta,\nu)\,
\widetilde{L}_{n,\rho}(x_{\perp\omega})
\dd\nu\dd\eta
\end{align}
with 
\begin{align}\label{def: A_n eta nu}
A_n(\eta,\nu)
=
\rho\,\ee^{\ii\sqrt{m\rho+\nu^2}}
\chi\!\left(\frac{\sqrt{m\rho+\nu^2}}{\Lambda}\right)
\chi\!\left(\frac{\rho}{H}\right)
(1+m\rho+\nu^2)^{-\frac{3+\ii\gamma}{2}},
\end{align}
and 
\begin{align*}
\widetilde{L}_{n,\rho}(x_{\perp\omega})
=\ee^{-\frac{\rho\abs{x_{\perp\omega}}^2}{4}}
\!L_n\left(\frac{\rho|x_{\perp\omega}|^2}{2}\right).
\end{align*}
Using successively Plancherel's theorem in the central variable $u$, the decomposition of the $x$-integral according to $x=(x\cdot\omega)\omega+x_{\perp\omega}$, and a second time of Plancherel's theorem in the longitudinal coordinate $x\cdot\omega$, we obtain
\begin{align}\label{eq:kernel L2 Plancherel}
\|k_{\Lambda,H,N}\|_{L^2(G)}^2
=(2\pi)^{-6}
\int_{\mathbb R^3}\int_{\mathbb R}\int_{\omega^\perp}
\left|
\sum_{2n+1\le N}A_n(\eta,\nu)\widetilde{L}_{n,\rho}(x_{\perp\omega})
\right|^2
\dd x_{\perp\omega}\dd\nu \dd\eta.
\end{align}

Note that, for all $n,n'\in\mathbb{N}$,
\begin{align*}
\int_{\omega^\perp}
\widetilde{L}_{n,\rho}(x_{\perp\omega})\widetilde{L}_{n',\rho}(x_{\perp\omega}) \dd x_{\perp\omega}
&=
\int_{\omega^\perp}e^{-\frac{\rho|x_{\perp\omega}|^2}{2}}
L_n\!\left(\frac{\rho|x_{\perp\omega}|^2}{2}\right)
L_{n'}\!\left(\frac{\rho|x_{\perp\omega}|^2}{2}\right)\dd x_{\perp\omega}\\
&=\frac{2\pi}{\rho}\int_0^\infty e^{-t}L_n(t)L_{n'}(t)\dd t,
\end{align*}
which equals $2\pi\delta_{n,n'}/\rho$ by the orthogonality of the Laguerre polynomials, see \cite[Table~18.3.1 and Eq.~18.2.5]{DLMF}. In other words, all terms with $n\neq n'$ in the product of the two sums in \eqref{eq:kernel L2 Plancherel} vanish after integration over $\omega^\perp$. More generally, this orthogonality gives the following $L^2$-norm identity for arbitrary coefficients $c_n$. We state it here for later use.
\begin{align}\label{fml: orthogonality}
\left\|\sum_{2n+1\le N}c_n\widetilde L_{n,\rho}\right\|_{L^2(\omega^\perp)}^2
=\frac{2\pi}{\rho}\sum_{2n+1\le N}|c_n|^2.
\end{align}

Using this identity with $c_n=A_n(\eta,\nu)$, formula \eqref{eq:kernel L2 Plancherel} then becomes
\begin{align*}
\|k_{\Lambda,H,N}\|_{L^2(G)}^2
=(2\pi)^{-5}
\sum_{2n+1\le N}
\int_{\mathbb R^3}\int_{\mathbb R}
\frac{|A_n(\eta,\nu)|^2}{\rho}\dd\nu \dd\eta.
\end{align*}
In the spectral support, we have $\rho\asymp H$ and $m\rho+\nu^2\asymp\Lambda^2$. We conclude that
\begin{align}\label{est: kernnel j0}
\|k_{\Lambda,H,N}\|_{L^2(G)}^2
\lesssim
N\,(H\Lambda^{-6})\,\Lambda H^3
= N\,\Lambda^{-5}H^4,
\end{align}
which proves \eqref{est: horizontal weight} for $j=0$.

\medskip
For $j\ge1$, the inequality $\abs{x}^j\lesssim_j\abs{x\cdot\omega}^j+\abs{x_{\perp\omega}}^j$ allows us to estimate the longitudinal and transverse parts separately. To handle the longitudinal weight $(x\cdot\omega)^j$, we integrate by parts $j$-times with respect to $\nu$ in the formula
\begin{align*}
\widehat{k}_{\Lambda,H,N}(x,\eta) :=
(\mathcal{F}_{u} k_{\Lambda,H,N})(x,\eta)
&=(2\pi)^{-2}\int_{\R}\ee^{\ii\nu(x\cdot\omega)}
\sum_{2n+1\le N}A_n(\eta,\nu)\widetilde L_{n,\rho}(x_{\perp\omega})\,\dd\nu,
\end{align*}
which follows from \eqref{eq: kernel N fourier}. This multiplies the left-hand side by $(x\cdot\omega)^j$ and replaces $A_n$ by $\ii^j\partial_\nu^j A_n$ on the right-hand side.
Since $m\rho+\nu^2\asymp\Lambda^2$ and $|\partial_\nu\sqrt{m\rho+\nu^2}|\lesssim1$ in the spetral support, we have
\begin{align*}
\abs{\partial_\nu^j A_n(\eta,\nu)}
&\lesssim_{j}H\Lambda^{-3}.
\end{align*}
Hence, as in the case $j=0$, we apply Plancherel's theorem and use the orthogonality idendtity \eqref{fml: orthogonality} with $c_n=\partial_\nu^j A_n$ to obtain the following estimate:
\begin{align}\label{est: horizontal longitudinal}
\norm{(x\cdot\omega)^j\,\widehat k_{\Lambda,H,N}}_{L^2_{x,\eta}(\R^3\times\R^3)}
&\lesssim_{j}\Lambda^{-5/2}H^2\sqrt N,
\end{align}
for every $j\ge1$.

\medskip
For the transverse part, we use the properties of the Laguerre functions to establish the estimate
\begin{align}\label{est:j weight}
\left\||x_{\perp\omega}|^j
\sum_{2n+1\le N}c_n\,\widetilde L_{n,\rho}\right\|_{L^2(\omega^\perp)}^2
\lesssim_j
\left(\frac{N}{\rho}\right)^{j}\,
\sum_{2n+1\le N} \frac{|c_n|^2}{\rho},
\end{align}
where $c_n$ are arbitrary coefficients. We first handle the cases $j=1$ and $j=2$, then deduce the general case by induction. Note that the modified Laguerre function $\widetilde L_{n,\rho}$ satisfies the differential equation 
\begin{align*}
\left(-\Delta_{\omega^\perp}+\frac{\rho^2}{4}|x_{\perp\omega}|^2\right)\widetilde L_{n,\rho}(x_{\perp\omega})
&=m\rho\,\widetilde L_{n,\rho}(x_{\perp\omega}),
\end{align*}
see \cite[Table~18.8.1]{DLMF}. This equation gives, in quadratic form,
\begin{align*}
&\left\|\sum_{2n+1\le N} \sqrt{m\rho}\,
c_n\,\widetilde L_{n,\rho}\right\|_{L^2(\omega^\perp)}^2\\
&\qquad=\left\|\nabla_{\omega^\perp}\sum_{2n+1\le N}c_n\,\widetilde L_{n,\rho}\right\|_{L^2(\omega^\perp)}^2
+\frac{\rho^2}{4}
\left\||x_{\perp\omega}|\sum_{2n+1\le N}c_n\,\widetilde L_{n,\rho}\right\|_{L^2(\omega^\perp)}^2,
\end{align*}
which implies \eqref{est:j weight} for $j=1$.

For $j=2$, we need the following recurrence relation for the Laguerre functions:
\begin{align*}
tL_n(t)
&=(2n+1)L_n(t)-(n+1)L_{n+1}(t)-nL_{n-1}(t),
\end{align*}
with convention $L_{-1}=0$. See \cite[Table~18.9.2]{DLMF}. Taking $t=\rho\abs{x_{\perp\omega}}^2/2$ and multiplying by $2\ee^{-t/2}/\rho$, we obtain
\begin{align*}
\left|x_{\perp\omega}\right|^2\widetilde L_{n,\rho}
&=\frac{2}{\rho}\left((2n+1)\widetilde L_{n,\rho}-(n+1)\widetilde L_{n+1,\rho}-n\widetilde L_{n-1,\rho}\right).
\end{align*}
It follows that
\begin{align*}
\left|x_{\perp\omega}\right|^2\sum_{2n+1\le N}c_n\,\widetilde L_{n,\rho}
&=\frac{2}{\rho}\sum_{2n+1\le N+2}\widetilde{c}_n\,\widetilde L_{n,\rho},
\end{align*}
where $\widetilde{c}_n=(2n+1)c_n-nc_{n-1}-(n+1)c_{n+1}$ satisfying $\sum_n\abs{\widetilde{c}_n}^2\lesssim N^2\sum_n\abs{c_n}^2$.
Again, using the orthogonality identity \eqref{fml: orthogonality}, we deduce that
\begin{align*}
\left\|\abs{x_{\perp\omega}}^2\sum_{2n+1\le N}c_n\widetilde L_{n,\rho}\right\|_{L^2(\omega^\perp)}^2
=\frac{4}{\rho^2}\frac{2\pi}{\rho}\sum_{2n+1\le N+2}|\widetilde{c}_n|^2
\lesssim \left(\frac{N}{\rho}\right)^2
\sum_{2n+1\le N}\frac{|c_n|^2}{\rho}.
\end{align*}

Now, assume that \eqref{est:j weight} holds at $j$-th order. Togther with the above estimate for $j=2$, we obtain
\begin{align*}
\left\||x_{\perp\omega}|^{j+2}\sum_{2n+1\le N}c_n\widetilde L_{n,\rho}\right\|_{L^2(\omega^\perp)}^2
&\lesssim_j \left(\frac{N}{\rho}\right)^{j}
\left\||x_{\perp\omega}|^2\sum_{2n+1\le N}c_n\widetilde L_{n,\rho}\right\|_{L^2(\omega^\perp)}^2\\
&\lesssim_j \left(\frac{N}{\rho}\right)^{j}\left(\frac{N}{\rho}\right)^2
\sum_{2n+1\le N}\frac{|c_n|^2}{\rho}.
\end{align*}
Starting from $j=1$ and $j=2$, this proves \eqref{est:j weight} for all odd and even orders.

Estimate \eqref{est:j weight} allows us to reduce the analysis of higher-oder transverse weights to the previously known case $j=0$. Taking $c_n=A_n(\eta,\nu)$, we conclude that 
\begin{align*}
\left\||x_{\perp\omega}|^{j}\,\widehat k_{\Lambda,H,N}\right\|_{L^2_{x,\eta}(\R^3\times\R^3)}
&\lesssim \left\|\left(\frac{N}{\rho}\right)^{j/2}\,\widehat k_{\Lambda,H,N}\right\|_{L^2_{x,\eta}(\R^3\times\R^3)}\\
&\lesssim \left(\frac{N}{H}\right)^{j/2}\,\left\|\widehat k_{\Lambda,H,N}\right\|_{L^2_{x,\eta}(\R^3\times\R^3)},
\end{align*}
since $\rho\asymp H$ in the spectral support. By definition of $N$ and assumption on $H$, we have $N/H\lesssim\Lambda^2/H^2\lesssim1$. Therefore,
\begin{align}\label{est: horizontal tranverse}
\norm{|x_{\perp\omega}|^{j}\,\widehat k_{\Lambda,H,N}}_{L^2_{x,\eta}(\R^3\times\R^3)}
&\lesssim_{j}\Lambda^{-5/2}H^2\sqrt N.
\end{align}
We then prove \eqref{est: horizontal weight} by combining the estimates \eqref{est: horizontal longitudinal} and \eqref{est: horizontal tranverse}.
\end{proof}

We have established the estimate for the horizontal weight, we now turn to the central weight.

\begin{lemma}\label{lem:weight central}
For every nonnegative integer $j$, we have
\begin{align}\label{est: central weight}
\norm{|u|^j k_{\Lambda,H,N}}_{L^2(G)}
\lesssim_{j}\left(\frac NH\right)^{j/2}\Lambda^{-5/2}H^2\sqrt N.
\end{align}
\end{lemma}

\begin{proof}
The case $j=0$ is \eqref{est: kernnel j0}, we suppose then $j\ge1$. With $A_n$ as in \eqref{eq: kernel N fourier}, we know from \eqref{fml:kernel H fourier} that
\begin{align*}
\mathcal F_{x,u}k_{\Lambda,H,N}(\xi,\eta)
&=\sum_{2n+1\le N}\frac{A_n(\eta,\nu)}{\rho}
\ell_n^{(0)}\left(\frac{\abs{\zeta}^2}{\rho}\right).
\end{align*}
By Plancherel's theorem, it suffices to estimate, for each $i=1,2,3$,
\begin{align*}
\norm{u_i^j k_{\Lambda,H,N}}_{L^2(G)}
&=(2\pi)^{-3}\norm{\partial_{\eta_i}^j\mathcal F_{x,u}k_{\Lambda,H,N}}_{L^2_{\xi,\eta}(\R^3\times\R^3)}.
\end{align*}
Recall that $\rho=\abs\eta$ and $\omega=\eta/\rho$, then $\partial_{\eta_i}$ also differentiates $\nu=\xi\cdot\omega$ and $\zeta=\xi_{\perp\eta}$. Denote by $\lbrace{e_1,e_2,e_3}\rbrace$ the standard basis of $\R^3$, and write $\omega_i=\omega\cdot e_i$ and $\zeta_i=\zeta\cdot e_i$. Then, by computations, we have
\begin{align*}
\partial_{\eta_i}\rho=\omega_i
\qquad\textnormal{and}\qquad
\partial_{\eta_i}\omega=\frac{e_i-\omega_i\omega}{\rho},
\end{align*}
as well as 
\begin{align*}
\partial_{\eta_i}\nu
=\xi\cdot\partial_{\eta_i}\omega
=\frac{\xi\cdot e_i-\nu\omega_i}{\rho}
=\frac{\zeta_i}{\rho}
\qquad\textnormal{and}\qquad
\partial_{\eta_i}\zeta
=-\frac{\zeta_i\omega+\nu(e_i-\omega_i\omega)}{\rho}.
\end{align*}

First, we consider the derivatives of the coefficients
\begin{align*}
\frac{A_n(\eta,\nu)}{\rho}
=
\chi\left(\frac{\rho}{H}\right)
\underbrace{\ee^{\ii\sqrt{m\rho+\nu^2}}
\chi\left(\frac{\sqrt{m\rho+\nu^2}}{\Lambda}\right)
(1+m\rho+\nu^2)^{-\frac{3+\ii\gamma}{2}}}_{:= a_\Lambda(m\rho+\nu^2)},
\end{align*}
where $m=2n+1$. In the spectral support where $E\asymp\Lambda^2$, the $k$-th derivative of the exponential factor is $\mathrm{O}(\Lambda^{-k})$. The $k$-th derivative of the product of the last two factors is $\mathrm{O}(\Lambda^{-3-2k})$, with a constant depending on a polynomial of $1+\abs\gamma$.
Hence $|a_\Lambda^{(k)}(m\rho+\nu^2)|\lesssim\Lambda^{-3-k}$. According to the chain rule, we then have, for nonnegative integers $p$ and $q$,
\begin{align*}
\left|\partial_\rho^p\partial_\nu^q a_\Lambda(m\rho+\nu^2)\right|
&=
\left|m^p\sum_{\ell=0}^{\lfloor q/2\rfloor}
C_{q,\ell}\,\nu^{q-2\ell}a_\Lambda^{(p+q-\ell)}(E)\right| \\
&
\lesssim m^p\sum_{\ell=0}^{\lfloor q/2\rfloor}\Lambda^{q-2\ell}\Lambda^{-3-p-q+\ell} \\
& \lesssim \Lambda^{-3}(m/\Lambda)^p.
\end{align*}
Moreover, each $\rho$-derivative hitting $\chi(\rho/H)$ contributes a factor $H^{-1}$, we obtain
\begin{align}\label{est: An pq deriv} 
\left|\partial_\rho^p\partial_\nu^q
\left(\frac{A_n(\eta,\nu)}{\rho}\right)\right|
&\lesssim_{p,q}\Lambda^{-3}
\left(\frac1H+\frac N\Lambda\right)^p,
\end{align}
since $m\le N$ by assumption.

\medskip
Second, we handle the derivatives of the sum of Laguerre functions:
\begin{align*}
S(z):=\sum_{2n+1\le N}c_n\ell_n^{(0)}(\abs z^2),
\end{align*}
where $z\in\R^2$ and $c_n$ are  arbitrary coefficients. We claim, for multi-indices $\widetilde{p}$ and $\widetilde{q}$, that
\begin{align}\label{est: Laguerre deriv}
\norm{z^{\widetilde{p}} \partial_z^{\widetilde{q}}
S(z)}_{L^2(\R^2)}
\lesssim_{\widetilde{p},\widetilde{q}}N^{\frac{|\widetilde{p}|+|\widetilde{q}|}{2}}
\left(\sum_{2n+1\le N}\abs{c_n}^2\right)^{1/2}.
\end{align}
For $\widetilde{q}=0$, this follows from the estimate \eqref{est:j weight} with $\rho=4$, since $\ell_n^{(0)}(\abs z^2)=2(-1)^n\widetilde L_{n,4}(z)$. For $\widetilde{p}=0$, using \eqref{eq: tranverse Fourier} with $\rho=1$, we have
\begin{align*}
\int_{\R^2}\ee^{\ii z\cdot y} S(z) \dd z
=2\pi\sum_{2n+1\le N}c_n\widetilde L_{n,1}(y).
\end{align*}
Using Plancherel's theorem and estimate \eqref{est:j weight} again, we obtain
\begin{align*}
\norm{\partial_z^{\widetilde{q}} S(z)}_{L^2(\R^2)}
=\left\|y^{\widetilde{q}}\sum_{2n+1\le N}c_n\widetilde L_{n,1}(y)\right\|_{L^2(\R^2)} 
\lesssim_{\widetilde{q}} N^{\frac{|\widetilde{q}|}{2}}
\left(\sum_{2n+1\le N}\abs{
c_n}^2\right)^{1/2}.
\end{align*}

For general $\widetilde{p},\widetilde{q}$, since $\ell_n^{(0)}(|z^2|)$ is a Schwartz function, we deduce, by integrating by parts and using the Cauchy-Schwarz inequality, that
\begin{align*}
\norm{z^{\widetilde{p}} \partial_z^{\widetilde{q}} S(z)}_{L^2(\R^2)}^2
&=
\!(-1)^{|\widetilde{q}|}\int_{\R^2}\overline S(z)\,
\partial_z^{\widetilde{q}}\left(z^{2\widetilde{p}}\partial_z^{\widetilde{q}} S(z)\right)\dd z\\
&\lesssim_{\widetilde{p},\widetilde{q}}
\sum_{k}
\norm{z^{2\widetilde{p}-k}S(z)}_{L^2(\R^2)}\,
\norm{\partial_z^{2\widetilde{q}-k}S(z)}_{L^2(\R^2)}.
\end{align*}
Hence, estimate \eqref{est: Laguerre deriv} follows from estimates for $\widetilde{p}=0$ and $\widetilde{q}=0$.

\medskip
To apply \eqref{est: Laguerre deriv}, we write $\zeta/\sqrt\rho$ in orthonormal coordinates on $\omega^\perp$. Note that we can omit the directions $\omega=\pm e_i$ in the integration over $\eta$, since they form a set of measure zero. For $\omega\neq\pm e_i$, choose the first coordinate direction along the projection of $e_i$ onto $\omega^\perp$ and the second along $\eta\times e_i$. The coordinates of $z$ are then
\begin{align*}
z_1=\frac{\zeta_i}{\sqrt\rho\sqrt{1-\omega_i^2}}
\qquad\textnormal{and}\qquad
z_2=\frac{\xi\cdot(\eta\times e_i)}
{\sqrt\rho\,\abs{\eta\times e_i}}.
\end{align*}
In particular, $\abs z^2=\abs\zeta^2/\rho$. The above choice simplifies differentiation with respect to $\eta_i$. Indeed, the first direction is parallel to $\partial_{\eta_i}\omega$, so only $z_1$ enters $\partial_{\eta_i}\nu$. The second direction remains fixed as $\eta_i$ varies, since $\partial_{\eta_i}(\eta\times e_i)=0$. More precisely, using the formulas given at the beginning of the proof, as well as 
\begin{align*}
\partial_{\eta_i}\sqrt{1-\omega_i^2}
=-\frac{\omega_i\sqrt{1-\omega_i^2}}{\rho}
\qquad\textnormal{and}\qquad
\partial_{\eta_i}\zeta_i
=-\frac{\omega_i\zeta_i+\nu(1-\omega_i^2)}{\rho}.
\end{align*}
we obtain, for fixed $\xi$,
\begin{align*}
\partial_{\eta_i}\nu
=\frac{\zeta_i}{\rho}
=\frac{\sqrt{1-\omega_i^2}}{\sqrt\rho}\,z_1,\quad
\partial_{\eta_i}z_1
=-\frac{\nu\sqrt{1-\omega_i^2}}{\rho^{3/2}}
  -\frac{\omega_i}{2\rho}z_1,\quad\textnormal{and}\quad
\partial_{\eta_i}z_2
=-\frac{\omega_i}{2\rho}z_2.
\end{align*}
Hence, for each $i=1,2,3$, differentiation $\partial_{\eta_i}$ on a function of $(\rho,\nu,z)$ is 
\begin{align}\label{fml:deriv equiv}
\omega_i\partial_\rho
+\frac{\sqrt{1-\omega_i^2}}{\sqrt\rho}\,z_1\partial_\nu
-\frac{\sqrt{1-\omega_i^2}}{\rho^{3/2}}\,\nu\partial_{z_1}
-\frac{\omega_i}{2\rho}\,z\cdot\nabla_z,
\end{align}
where the angular coefficients $ \omega_i$ and $ \sqrt{1-\omega_i^2}$ are uniformly bounded. Using \eqref{est: An pq deriv} and \eqref{est: Laguerre deriv}, we can now estimate the contribution of $\partial_{\eta_i}$, or equivalently, the differentiation \eqref{fml:deriv equiv}. One the one hand, we know from \eqref{est: An pq deriv} that, for coefficients $A_n(\eta,\nu)/\rho$ or its $\rho,\nu$ derivatives, each additional $\rho$ derivative contributes a factor $H^{-1}+N/\Lambda$, while a $\nu$ derivative leaves the powers of $\Lambda,H,N$ unchanged. On the other hand, increasing the degree of $z^{\widetilde{p}}$ or the order of $\partial_z^{\widetilde{q}}$ in \eqref{est: Laguerre deriv} will multiply the upper bound by $\sqrt N$. Since $\rho\asymp H$ and $|\nu|\lesssim\Lambda$ in the spectral support, the four terms of \eqref{fml:deriv equiv} then respectively contribute at most 
\begin{align*}
\frac1H+\frac N\Lambda,\qquad
\frac{\sqrt N}{\sqrt H},\qquad
\frac{\Lambda\sqrt N}{H^{3/2}},\qquad
\frac NH.
\end{align*}
Recall that we assumed $2\lesssim\Lambda\lesssim H\lesssim\Lambda^2$ and chose $N$ so that $1\le N\lesssim\Lambda^2/H$. Hence, $NH\lesssim\Lambda^2$ gives $N/\Lambda\lesssim\sqrt{N/H}$, and $\Lambda\lesssim H$ gives $\Lambda/H\lesssim1$ and $N/H\lesssim\Lambda^2/H^2\lesssim1$. Therefore, each of four terms of \eqref{fml:deriv equiv} contributes $O(\sqrt{N/H})$ to the upper bound.

\medskip
Third, we also need to handle the case in which repeated derivatives fall on factors produced by earlier differentiations. We claim that $\partial_{\eta_i}^j\mathcal F_{x,u}k_{\Lambda,H,N}$ is a finite sum of terms of the form
\begin{align}\label{fml: repeated deriv}
C\bigl(\omega_i,\sqrt{1-\omega_i^2}\bigr)\rho^{-h}\nu^l z^{\widetilde p}
\sum_{2n+1\le N}
\partial_\rho^p\partial_\nu^q
\left(\frac{A_n(\rho\omega,\nu)}{\rho}\right)
\partial_z^{\widetilde q}\left[\ell_n^{(0)}(\abs z^2)\right],
\end{align}
where $C$ is a polynomial in $\omega_i$ and $\sqrt{1-\omega_i^2}$, $\ell, 2h$ are nonnegative integers, and $j$ satisfies
\begin{align}\label{eq: j induction}
j = h+p+\frac{|\widetilde p|-|\widetilde q|}{2}.
\end{align}

The case $j=0$ hols with $C=1$ and all indices equal to zero. Suppose that the claim holds until $j$-th derivative. Next, we differentiate each term with respect to $\eta_i$. Using above computations
\begin{align*}
\partial_{\eta_i}\omega_i=\frac{1-\omega_i^2}{\rho}
\qquad\textnormal{and}\qquad
\partial_{\eta_i}\sqrt{1-\omega_i^2}=-\frac{\omega_i\sqrt{1-\omega_i^2}}{\rho},
\end{align*}
we note that differentiating $C$ gives another polynomial in $\omega_i$ and $\sqrt{1-\omega_i^2}$, and contributes a $\rho^{-1}$ factor, or in other words it increases $h$ by one.

For the remaining factors, we use the equivalent expression \eqref{fml:deriv equiv}. The derivative $\partial_{\rho}$ hits $\rho^{-h}$ or $\partial_\rho^p\partial_\nu^q(A_n/\rho)$ and increases $h$ or $p$ by one, respectively. The factor $\rho^{-1/2}z_1$ in the second term increases $h$ by $1/2$ and $|\widetilde p|$ by one. Its derivative $\partial_{\nu}$, falling on $\nu^{\ell}\partial_\rho^p\partial_\nu^q(A_n/\rho)$,  either lowers $l$ by one or increases $q$ by one. Similarly, the factor in the third term increases $h$ by $3/2$ and $l$ by one, and its derivative $\partial_{z_1}$ lowers $|\widetilde p|$ by one if it hits $z^{\widetilde p}$, or increases $|\widetilde q|$ by one if it hits $\ell_{n}^{0}(|z|^2)$. For the last term, its factor $\rho^{-1}$ increases $h$ by one. If $z\cdot\nabla_z$ hits $z^{\widetilde p}$, it gives $|\widetilde p|z^{\widetilde p}$. Otherwise, hitting the Laguerre function increases both $|\widetilde p|$ and $|\widetilde q|$ by one. We conclude that, in each case, the derivative $\partial_{\eta_i}$ makes $h+p+(|\widetilde p|-|\widetilde q|)/2$ increasing by one. This proves \eqref{fml: repeated deriv} by induction.

Actually, the changes of indices described above introduce a factor of at most $\mathrm{O}(\sqrt{N/H})$ in the upper bound. Since this bound is $O(\Lambda^{-3}\sqrt N)$ for $j=0$, induction gives
\begin{align*}
\norm{\partial_{\eta_i}^j\mathcal F_{x,u}k_{\Lambda,H,N}}_{L^2_z(\R^2)}
&\lesssim_j \Lambda^{-3}\sqrt N\left(\frac NH\right)^{j/2},
\end{align*}

Finally, integrating in $\xi$ and $\eta$ on the corresponding spectral supports, then using the orthogonal decomposition, we obtain
\begin{align*}
\norm{\partial_{\eta_i}^j\mathcal F_{x,u}k_{\Lambda,H,N}}_{L^2_{\xi,\eta}(\R^3\times\R^3)}^2
&\lesssim_j \left(\frac NH\right)^j\Lambda^{-6}N
\int_{\abs\eta\asymp H}\int_{\abs\nu\lesssim\Lambda}\rho\,\dd\nu\,\dd\eta \\
&\lesssim_j \left(\frac NH\right)^j\Lambda^{-5}H^4N,
\end{align*}
which implies \eqref{est: central weight} in the statement.
\end{proof}

\begin{remark}
By Proposition~\ref{lem:kernel L2} and Cauchy--Schwarz, we have, for $j>3$,
\begin{align*}
\|k_{\Lambda,H,N}\|_{L^1(G)}
&\le
\left\|\left(1+|x|+\sqrt{H/N}\,|u|\right)^j k_{\Lambda,H,N}\right\|_{L^2(G)}\\
&\quad\times
\left(\int_{\mathbb R^3}\int_{\mathbb R^3}
\left(1+|x|+\sqrt{H/N}\,|u|\right)^{-2j} \dd u \dd x\right)^{1/2}.
\end{align*}
Changing variables $u=\sqrt{N/H}\,v$ in the last integral gives
\begin{align}\label{est: L1 cst}
\|k_{\Lambda,H,N}\|_{L^1(G)}
\lesssim 
\Lambda^{-\frac52}H^2\sqrt{N} 
\left(\frac{N}{H} \right)^{3/4}
=
\left(\frac{NH}{\Lambda^2} \right)^{5/4}.
\end{align}
Taking $N\asymp\Lambda^2/H$ gives $\norm{k_{\Lambda,H}}_{L^1(G)}\lesssim1$. Hence, for each frequency band $(\Lambda,H)$, the convolution kernel $k_{\Lambda,H}$ satisfies an $L^1$ bound independent of $\Lambda$ and $H$. However, summing this bound over the dyadic values of $H$ is insufficient to obtain an estimate uniform in $\Lambda$. We therefore need the following refined estimate for $k_{\Lambda,H}$.
\end{remark}

\subsection{Decay estimate of the kernel}\label{sec: decay}
We show in the following proposition that the $L^1$ norm of the $k_{\Lambda,H}$ enjoys additional decay when both $H/\Lambda$ and $\Lambda^2/H$ are enough large.

\begin{proposition}\label{prop:kernel H norm}
Let $2\le\Lambda\lesssim H\lesssim\Lambda^2$. There exists $\beta>0$ such that
\begin{align}\label{est: L1 decay}
\norm{k_{\Lambda,H}}_{L^1(G)}
&\lesssim \min\left\{\frac H\Lambda,\frac{\Lambda^2}{H}\right\}^{-\beta}.
\end{align}
\end{proposition}

The proof of Proposition \ref{prop:kernel H norm} is divided into two parts. In the first part, we use the above kernel estimates to restrict the range of the Landau levels and the region of integration. In the second part, we use stationary phase to determine the oscillatory factor in each remaining level. Summing over these levels yields the desired decay after integration in the spatial variables. 

Let $0<\beta<1/2$ be chosen in the proof of Proposition~\ref{prop:kernel H norm}. For simplicity, we shall denote by
\begin{align*}
\mu
=\left(\max\left\{\frac{\Lambda}{H},\frac{H}{\Lambda^2}\right\}\right)^{2\beta}.
\end{align*}
When $\mu$ is bounded below by a positive constant, \eqref{est: L1 cst} implies $\norm{k_{\Lambda,H}}_{L^1(G)}\lesssim\mu^{1/2}$, i.e, \eqref{est: L1 decay} is proved. We may therefore assume that $\mu$ is sufficiently small. Moreove, since $\beta<1/2$, $\mu<1$, and $H/\Lambda^2\le\mu^{1/(2\beta)}$, we have
\begin{align*}
\mu\frac{\Lambda^2}{H}
\ge\mu^{1-\frac{1}{2\beta}}\ge1.
\end{align*}
Then, taking $N\asymp\mu\Lambda^2/H$ in \eqref{est: L1 cst} gives
\begin{align}\label{est: low level}
\norm{k_{\Lambda,H,N}}_{L^1(G)}
\lesssim\left(\frac{NH}{\Lambda^2}\right)^{5/4}
\lesssim\mu^{5/4}.
\end{align}
Therefore, we may  further restrict the sum to the levels $\mu\Lambda^2/H\lesssim m\lesssim\Lambda^2/H$.

To state the following lemma, we write
\begin{align*}
x=R\theta,\qquad
\frac H\Lambda u=Y\theta+Z,\qquad
\theta\in\Sph^2,\quad Y\in\R,\quad Z\in\theta^\perp.
\end{align*}
The following lemma deals with the contributions that are easier to estimate, allowing us to restrict the phase analysis in the proof of Proposition~\ref{prop:kernel H norm} to a smaller region.

\begin{lemma}\label{lem: kernel localization}
Suppose that $2\le\Lambda\lesssim H\lesssim\Lambda^2$ and $\mu$ is sufficiently small. 
Let $\mathcal E_{\Lambda,H}$ be the set of $(x,u)\in G$ satisfying
\begin{align*}
R+\frac H\Lambda\abs u \le \mu^{-1}
\qquad\textnormal{and}\qquad
\min\lbrace R, \abs{1-R}, \abs Y, \abs Z\rbrace \ge \mu.
\end{align*}
On $\mathcal E_{\Lambda,H}$, let $k_{\Lambda,H}^{\mathrm{loc}}$ be obtained from $k_{\Lambda,H}$ by smoothly restricting the sum to the levels $\mu\Lambda^2/H\lesssim m\lesssim\Lambda^2/H$ and the angular integral to $\abs{x_{\perp\omega}}\lesssim(\Lambda/H)\mu^{-4}$. Set $k_{\Lambda,H}^{\mathrm{loc}}=0$ outside $\mathcal E_{\Lambda,H}$. Then
\begin{align}
\norm{k_{\Lambda,H}-k_{\Lambda,H}^{\mathrm{loc}}}_{L^1(G)}\lesssim\mu^{1/2}.
\end{align}
\end{lemma}

\begin{proof}
Using successively the Cauchy--Schwarz inequality, the estimate \eqref{est: kernel L2}, and the change of variables $v=(H/\Lambda)u$, we obtain, for $j>3$ and $T\ge1$,
\begin{align}
\int_{\abs x+(H/\Lambda)\abs u>T}
\abs{k_{\Lambda,H}(x,u)}\dd x\dd u
&\lesssim_j
\left(\int_{\abs x+\abs v>T}
(1+\abs x+\abs v)^{-2j}\dd x\dd v\right)^{1/2} \label{est: kernel region}\\
&\lesssim_j T^{3-j}. \notag
\end{align}
Taking $T=\mu^{-1}$ and $j=4$, we see that the region $|x|+(H/\Lambda)|u| >\mu^{-1}$ contributes $\mathrm{O}(\mu)$. 

Assume now $|x|+(H/\Lambda)|u| \le \mu^{-1}$ and $Y>0$. The second assumption involves no loss of generality, since the change of variables $(\omega,\nu)\mapsto(-\omega,-\nu)$ implies that $k_{\Lambda,H}(x,-u)=k_{\Lambda,H}(x,u)$, see Lemma~\ref{lem: kernel higher}. With these assumptions, we have 
\begin{align*}
    R+Y+\abs Z\lesssim\mu^{-1}.
\end{align*}
Moreover, as \eqref{est: kernel region}, we have
\begin{align}\label{fml: kernel change variables}
\int |k_{\Lambda,H}(x,u)| \dd x \dd u
&= \int \left|\left(\frac{\Lambda}{H}\right)^3 
k_{\Lambda,H}\!\left(R\theta,\frac{\Lambda}{H}(Y\theta+Z)\right)\right| 
R^2 \dd R \dd\theta \dd Y \dd Z\\
&\lesssim_j
\left(\int
(1+R+Y+|Z|)^{-2j}\,R^2 \dd R \dd\theta \dd Y \dd Z
\right)^{1/2}. \notag
\end{align}
By computations, the last integral contributes, respectively, $\mathrm{O}(\mu^{3})$ in the region $R\le\mu$, $\mathrm{O}(\mu^2)$ if $|Z|\le\mu$, and $\mathrm{O}(\mu)$ if $|1-R|\le\mu$ or $0<Y\le\mu$. In other words, we obtain
\begin{align*}
\|k_{\Lambda,H}\|_{L^1(G\setminus\mathcal E_{\Lambda,H})}
\lesssim\mu^{1/2}.
\end{align*}

\medskip
Assume now $(R\theta,(\Lambda/H)(Y\theta+Z))\!\in\mathcal{E}_{\Lambda,H}$. Note that both conditions used to define $k_{\Lambda,H}^{\mathrm{loc}}$ are natural. On the one hand, estimate \eqref{est: low level} shows that the low levels contribute at most $\mathrm{O}(\mu^{5/4})$ to the $L^1$ norm. On the other hand, if $|x_{\perp\omega}|\lesssim(\Lambda/H)\mu^{-4}$, we have
\begin{align*}
\sqrt{1-(\theta\cdot\omega)^2}
=\frac{\abs{x_{\perp\omega}}}{R}
\lesssim \frac{\Lambda}{H}\mu^{-5}
\le \mu^{\frac{1}{2\beta}-5},
\end{align*}
sicne $R\gtrsim\mu$ and $\Lambda/H\le\mu^{1/(2\beta)}$. For $\beta<1/10$ and $\mu$ sufficiently small, this estimate shows that $\omega$ nears to neighborhoods of the two poles $\pm\theta$.

\medskip
If $|x_{\perp\omega}|\gtrsim(\Lambda/H)\mu^{-4}$, we know from $\rho\asymp H$ that
\begin{align*}
\frac{\rho\abs{x_{\perp\omega}}^2}{2}
\gtrsim \frac{\Lambda^2}{H}\mu^{-8}.
\end{align*}
As in \eqref{eq:kernel L2 Plancherel}, after applying Plancherel's theorem first in $u$ and then in $x\cdot\omega$, we deduce that the squared $L^2(G)$ norm of the contribution in this region, at fixed level $m$, is bounded by a constant times
\begin{align}\label{est: away from poles}
\int_{\abs{\eta}\asymp H}\int_{\abs{\nu}\lesssim\Lambda}
\abs{A_n(\eta,\nu)}^2
\int_{ |x_{\perp\omega}|\gtrsim(\Lambda/H)\mu^{-4}}
\abs{\ee^{-\frac{\rho\abs{x_{\perp\omega}}^2}{4}}L_n\left(\frac{\rho\abs{x_{\perp\omega}}^2}{2}\right)}^2
\,\dd x_{\perp\omega}\,\dd\nu\,\dd\eta.
\end{align}
According to \cite[Eq.~18.18.12 and Eq.~18.14.8]{DLMF}, we have, for all $t\ge0$,
\begin{align*}
\left|e^{-\frac{t}{2}}L_n(t)\right|
=
\left|e^{-\frac{t}{2}}\sum_{k=0}^n\binom nk
\left(\frac32\right)^k\left(-\frac12\right)^{n-k}
L_k\left(\frac{2t}{3}\right)\right|
\lesssim
2^n e^{-\frac{t}{6}}.
\end{align*}
We deduce from this estimate and polar coordinates in $\omega^\perp$ that the inner integral in \eqref{est: away from poles} is bounded by
\begin{align*}
\frac{C 4^n}{\rho}\int_{c(\Lambda^2/H)\mu^{-8}}^\infty \ee^{-\frac{t}{3}} \dd t
\lesssim \frac{1}{H}\exp\left(-c'\frac{\Lambda^2}{H}\mu^{-8}\right),
\end{align*}
for some positive constants $C,c,c'>0$ independently of $n$, since $n\lesssim\Lambda^2/H$. Therefore, \eqref{est: away from poles} is bounded by
\begin{align*}
C(H\Lambda^{-3})^2\,\Lambda H^3\,\frac{1}{H}
\exp\left(-c'\frac{\Lambda^2}{H}\mu^{-8}\right)
=C\Lambda^{-5}H^4\,\exp\left(-c'\frac{\Lambda^2}{H}\mu^{-8}\right),
\end{align*}
since $|A_n|\lesssim H\Lambda^{-3}$ in the spectral support. Taking the squared root and summing over $m\lesssim\Lambda^2/H$, we bound the $L^2(G)$ norm of the contribution from $\abs{x_{\perp\omega}}\gtrsim(\Lambda/H)\mu^{-4}$ by
\begin{align*}
C\frac{\Lambda^2}{H}\,\Lambda^{-5/2}H^2\exp\left(-c\frac{\Lambda^2}{H}\mu^{-8}\right).
\end{align*}

Since the spatial region $\abs{x}+(H/\Lambda)\abs{u}\le\mu^{-1}$ has volume $\mathrm{O}((\Lambda/H)^3\mu^{-6})$, using the Cauchy--Schwarz inequality as above gives the following $L^1$ bound at the levels $\mu\Lambda^2/H\lesssim m\lesssim\Lambda^2/H$:
\begin{align*}
C \mu^{-3}\left(\frac{\Lambda^2}{H}\right)^{1/2}\exp\left(-c\frac{\Lambda^2}{H}\mu^{-8}\right)
\lesssim \left(\frac{H}{\Lambda^2}\right)^2
\le \mu^{\frac{1}{\beta}}.
\end{align*}
Adding the contribution from low levels, we obtain
\begin{align*}
\norm{k_{\Lambda,H}-k_{\Lambda,H}^{\mathrm{loc}}}_{L^1(\mathcal E_{\Lambda,H})}
\lesssim \mu^{5/4}+\mu^{1/\beta}.
\end{align*}
We then conclude that, as $k_{\Lambda,H}^{\mathrm{loc}}=0$ ouside $\mathcal E_{\Lambda,H}$,
\begin{align*}
\|k_{\Lambda,H}-k_{\Lambda,H}^{\mathrm{loc}}\|_{L^1(G)}
= \|k_{\Lambda,H}\|_{L^1(G\setminus\mathcal E_{\Lambda,H})}
+ \|k_{\Lambda,H}-k_{\Lambda,H}^{\mathrm{loc}}\|_{L^1(\mathcal E_{\Lambda,H})},
\lesssim \mu^{1/2},
\end{align*}
provided that $\mu$ is sufficiently small.
\end{proof}

Now, we turn to the proof of Proposition~\ref{prop:kernel H norm}.
\begin{proof}[Proof of Proposition~\ref{prop:kernel H norm}]
By Lemma~\ref{lem: kernel localization}, it suffices to prove
\begin{align}\label{est: kernel local}
\norm{k_{\Lambda,H}^{\mathrm{loc}}}_{L^1(\mathcal E_{\Lambda,H})}\lesssim\mu^{1/2},
\end{align}
for sufficiently small $\mu$. The phase analysis closely follows the argument in the proof of Proposition~\ref{Prop3.3}, which treats only the lowest Landau level $n=0$, i.e., $m=1$ by the current notation, while here we have to handle the Laguerre function and obtain estimates uniform in $m$.

According to Lemma~\ref{lem: kernel higher}, recall that the contribution at each fixed level $m$ is 
\begin{align*}
k_{\Lambda,H,m}(x,u)
&:=(2\pi)^{-5}
\int_{\mathbb S^2}\int_0^\infty\int_{\mathbb R}
\rho^3 e^{-\frac{\rho\abs{x_{\perp\omega}}^2}{4}}
\ee^{\ii(\sqrt{m\rho+\nu^2}+\nu x\cdot\omega+\rho\, u\cdot\omega)} L_n\left(\frac{\rho\abs{x_{\perp\omega}}^2}{2}\right)\\
&\qquad\qquad\qquad\times\chi\!\left(\frac{\sqrt{m\rho+\nu^2}}{\Lambda}\right)
\chi\!\left(\frac{\rho}{H}\right)
\,(1+m\rho+\nu^2)^{-\frac{3+\ii\gamma}{2}}
\dd\nu \dd\rho \dd \omega.
\end{align*}
Changing varibles $\rho=(mH^2/\Lambda^2)r$ and $\nu=(mH/\Lambda)\sigma$, we may write the phase as 
\begin{align*}
\sqrt{m\rho+\nu^2}+\nu x\cdot\omega+\rho u\cdot\omega
=\frac{mH}{\Lambda}\left[\tau+(R\sigma+Yr)\theta\cdot\omega+rZ\cdot\omega\right],
\end{align*}
where we denote by $\tau=\sqrt{r+\sigma^2}$. In the spectral support, we have $(mH/\Lambda^2)\tau\asymp1$ and $(mH/\Lambda^2)r\asymp1$. Since $\mu\Lambda^2/H\lesssim m\lesssim\Lambda^2/H$, it follows that $1\lesssim r,\tau\lesssim\mu^{-1}$.

As in the proof of Proposition~\ref{Prop3.3}, we use the orthogonal projection of $\omega$ onto $\theta^\perp$ as a local coordinate near each pole $\varepsilon\theta$, where $\varepsilon=\pm1$. At the present scale, we write this projection as $(\Lambda/H)\widetilde{y}$, so that
\begin{align*}
\omega&=\varepsilon\theta\sqrt{1-\left(\frac{\Lambda}{H}\right)^2\abs{\widetilde{y}}^2}+\frac{\Lambda}{H}\widetilde{y}
\quad\textnormal{and}\quad
\dd\omega=\left(\frac{\Lambda}{H}\right)^2\frac{\dd \widetilde{y}}{\sqrt{1-(\Lambda/H)^2\abs{\widetilde{y}}^2}}.
\end{align*}
In these coordinates, we have $\abs{x_{\perp\omega}}=R(\Lambda/H)|\widetilde{y}|$. Therefore, $\abs{x_{\perp\omega}}\lesssim(\Lambda/H)\mu^{-4}$ and $R\gtrsim\mu$ implies $R|\widetilde{y}|\lesssim\mu^{-4}$ and hence $|\widetilde{y}|\lesssim\mu^{-5}$. In particular, the argument of the Laguerre function in $k_{\Lambda,H,m}$ becomes
\begin{align*}
\frac{\rho}{2}R^2\left(\frac{\Lambda}{H}\right)^2|\widetilde{y}|^2
=\frac{mrR^2|\widetilde{y}|^2}{2}.
\end{align*}

Including the Jacobian $(\Lambda/H)^3$ from \eqref{fml: kernel change variables} and extracting $\Lambda^{-3}$ from the smoothing factor, we obtain the following overall factor after the changes of variables in $\rho$, $\nu$, and $\omega$:
\begin{align*}
\left(\frac{\Lambda}{H}\right)^3 \left(\frac{mH^2}{\Lambda^2}\right)^4 \frac{mH}{\Lambda} \left(\frac{\Lambda}{H}\right)^2 \Lambda^{-3}
&=\frac{\Lambda^3}{H}\left(\frac{mH}{\Lambda^2}\right)^5.
\end{align*}
Therefore, the contribution from the two polar neighborhoods to $(\Lambda/H)^3 k_{\Lambda,H,m}$ is 
\begin{align}\label{eq: kernel m loc}
\frac{1}{(2\pi)^5}\frac{\Lambda^3}{H}
\sum_{\varepsilon=\pm1}
\int_{\theta^\perp}\int_0^\infty\int_{\mathbb R}
&\ee^{\ii\frac{mH}{\Lambda}\left(\tau+\varepsilon(R\sigma+Yr)\sqrt{1-\left(\frac{\Lambda}{H}\right)^2 |\widetilde{y}|^2}
+\frac{\Lambda}{H}rZ\cdot \widetilde{y}\right)}\notag\\
&\times \ee^{-\frac{mrR^2|\widetilde{y}|^2}{4}}
L_n\left(\frac{mrR^2|\widetilde{y}|^2}{2}\right)
a_m(r,\sigma,\widetilde{y}) \dd\sigma \dd r \dd \widetilde{y},
\end{align}
where $a_m$, restricted in the region $R|\widetilde y|\lesssim\mu^{-4}$, is given by
\begin{align}\label{eq: amplitude loc}
\left(\frac{mH}{\Lambda^2}\right)^5
\frac{r^3}{\sqrt{1-(\Lambda/H)^2 |\widetilde{y}|^2}}\,
\chi\left(\frac{mH}{\Lambda^2}\tau\right)
\chi\left(\frac{mH}{\Lambda^2}r\right)
\Lambda^3\left(1+\left(\frac{mH}{\Lambda}\right)^2\tau^2\right)^{-\frac{3+\ii\gamma}{2}}.
\end{align}
In the support of $a_m$, we have $(mH/\Lambda^2)\tau\asymp1$ and $(\Lambda/H)\abs{\widetilde y}\le1/2$. Since $mH/\Lambda^2\lesssim1$, $1\lesssim r,\tau\lesssim\mu^{-1}$, and $\abs{\widetilde y}\lesssim\mu^{-5}$, the amplitude $a_m$ and its derivatives of each fixed order in $r,\sigma,\widetilde y$ are bounded by a power of $\mu^{-1}$, uniformly in $m$, $H$, and $\Lambda$. On the other hand, since \eqref{eq: amplitude loc} is well defined for every real $m>0$, we consider $m$ as a real variable when differentiating with respect to $m$. Each $m$ derivative therefore gives a factor $H/\Lambda^2$ up to a power of $\mu^{-1}$.
Hence, for every multi-index $\alpha$ and $j=0,1,2$,
\begin{align}\label{est: am mixed deriv}
\left|\partial_{r,\sigma,\widetilde y}^{\alpha}\partial_m^j a_m(r,\sigma,\widetilde y)\right|\lesssim_{\alpha,j}\mu^{-C_{\alpha,j}}\left(\frac{H}{\Lambda^2}\right)^j.
\end{align}

\medskip
In the following, we include in $a_m$ the smooth cutoffs in $m$ and $\widetilde y$ from Lemma~\ref{lem: kernel localization}. For $(R\theta,(\Lambda/H)(Y\theta+Z))\in\mathcal E_{\Lambda,H}$, denote by $k_{\Lambda,H,m}^{\mathrm{loc}}$ the contribution of the level $m$ to the localized kernel $k_{\Lambda,H}^{\mathrm{loc}}$. Then $(\Lambda/H)^3 k_{\Lambda,H,m}^{\mathrm{loc}}$ is given by the expression \eqref{eq: kernel m loc}. 

By Fourier inversion and the Laplace transform of $L_n$ in \cite[Eq.~18.17.34]{DLMF}, we write, for $t>0$,
\begin{align*}
\ee^{-\frac{t}{2}}L_n(t)
=\frac{\ii}{2\pi}\int_{\R}\ee^{-\frac{\ii ts}{2}}\frac{(s-\ii)^n}{(s+\ii)^{n+1}}\,\dd s.
\end{align*}
With $t=mrR^2|\widetilde{y}|^2/2$, this integral converges for almost every $\widetilde y$ in the angular integral in \eqref{eq: kernel m loc}.
Set $\lambda:=mH/\Lambda$ and recall from \eqref{eq3.2} that $\Phi_\varepsilon(r,\sigma)=\tau+\varepsilon(R\sigma+Yr)$. Substituting the formula above, we may write the phase as 
\begin{align*}
&\lambda\left(\tau+\varepsilon(R\sigma+Yr)\sqrt{1-\left(\frac{\Lambda}{H}\right)^2 |\widetilde{y}|^2}
+\frac{\Lambda}{H}rZ\cdot \widetilde{y}\right)-\frac{mrR^2s}{4}\abs{\widetilde y}^2\\
&\quad=\lambda\Phi_\varepsilon(r,\sigma)+mrZ\cdot\widetilde y-\frac{mrR^2s}{4}\abs{\widetilde y}^2
+\lambda\varepsilon(R\sigma+Yr)\left(\sqrt{1-\left(\frac{\Lambda}{H}\right)^2 |\widetilde{y}|^2}-1\right)\\
&\quad=\lambda\Phi_\varepsilon(r,\sigma)+m\left(rZ\cdot\widetilde y-\frac{rR^2s}{4}\abs{\widetilde y}^2+\frac{\Lambda}{H}E_\varepsilon(\widetilde y)\right),
\end{align*}
where
\begin{align}\label{eq: phase E epsilon}
E_\varepsilon(\widetilde y)
=-\varepsilon(R\sigma+Yr)\frac{\abs{\widetilde y}^2}{1+\sqrt{1-(\Lambda/H)^2\abs{\widetilde y}^2}}.
\end{align}

We divide the following analysis into two cases depending whether $|s|$ is small or large. Let $\chi_0\in C_c^\infty(\R)$ be a cutoff function supported in $[-2,2]$ and equal to one on $[-1,1]$. Denote by $\chi_\infty=1-\chi_0$. We insert $\chi_0(s/\mu^{12})$ in the integral \eqref{eq: kernel m loc} defining $(\Lambda/H)^3 k_{\Lambda,H,m}^{\mathrm{loc}}$. This new truncated kernel, denoting by $(\Lambda/H)^3 k_{\Lambda,H,m}^{\mathrm{loc},-}$, is given by
\begin{align*}
\frac{i}{(2\pi)^6}\frac{\Lambda^3}{H}
\sum_{\varepsilon=\pm1}&\int_0^\infty\int_{\R}
\ee^{\ii\lambda\Phi_\varepsilon(r,\sigma)}\int_{\R}\chi_0\!\left(\frac{s}{\mu^{12}}\right)\frac{(s-\ii)^n}{(s+\ii)^{n+1}}\,
I_s(r,\sigma)\dd s \dd\sigma \dd r,
\end{align*}
with
\begin{align}\label{eq: angular integral}
I_s(r,\sigma)
=
\int_{\theta^\perp}\ee^{\ii m\left(rZ\cdot\widetilde y-\frac{rR^2s}{4}\abs{\widetilde y}^2+\frac{\Lambda}{H}E_\varepsilon(\widetilde y)\right)}a_m(r,\sigma,\widetilde y)\,\dd\widetilde y
\end{align}
We define $(\Lambda/H)^3 k_{\Lambda,H,m}^{\mathrm{loc},+}$ the truncated kernel corresponding to $\chi_\infty(s/\mu^{12})$ in the same way.
Moreover, we denote by $k_{\Lambda,H}^{\mathrm{loc},-}$ and $k_{\Lambda,H}^{\mathrm{loc},+}$ the kernels obtained by summing $k_{\Lambda,H,m}^{\mathrm{loc},-}$ and $k_{\Lambda,H,m}^{\mathrm{loc},+}$ over the different levels, respectively.

\medskip
Since $\Lambda/H\le\mu^{1/(2\beta)}$ and $H/\Lambda^2\le\mu^{1/(2\beta)}$, we deduce from Lemma~\ref{lem: kernel local -} and Lemma~\ref{lem: kernel local +} below that
\begin{align*}
    \norm{k_{\Lambda,H}^{\mathrm{loc}}}_{L^1(\mathcal E_{\Lambda,H})}
    \lesssim \mu^{-C_1+\frac{1}{2\beta}} 
    + \mu^{1/2} + \mu^{-C_2+\frac{1}{2\beta}}.
\end{align*}
Taking $\beta>0$ sufficiently small such that $1/(2\beta)-\max\{C_1,C_2\}\ge1/2$, we then obtain \eqref{est: kernel local}, therefore prove Proposition~\ref{prop:kernel H norm}.
\end{proof}

In the following, we focus on estimating the localized kernels $k_{\Lambda,H}^{\mathrm{loc},-}$ and $k_{\Lambda,H}^{\mathrm{loc},+}$. The proofs of the two lemmata follow the same strategy. We first treat the angular integral and then estimate the radial oscillatory integral. The proof for $k_{\Lambda,H}^{\mathrm{loc},-}$ is simpler because the angular phase has no critical point in the support of the amplitude. To study $k_{\Lambda,H}^{\mathrm{loc},+}$, we have to apply stationary phase to determine the precise contribution from the angular integral.
\begin{lemma}\label{lem: kernel local -}
There exists $C_{1}>0$ such that
\begin{align*}
\norm{k_{\Lambda,H}^{\mathrm{loc},-}}_{L^1(\mathcal E_{\Lambda,H})}\lesssim\mu^{-C_1}\frac H{\Lambda^2}.
\end{align*}
\end{lemma}

\begin{proof}
Fix $r,\sigma,s$ and $\varepsilon$, we differentiate the phase along the direction $Z/|Z|$ in the inner angular integral $I(r,\sigma)$:
\begin{align*}
\frac{Z}{\abs Z}\cdot\nabla_{\widetilde y}\left(rZ\cdot\widetilde y-\frac{rR^2s}{4}\abs{\widetilde y}^2+\frac{\Lambda}{H}E_\varepsilon(\widetilde y)\right)
=r\abs Z-\frac{rR^2s}{2}\frac{Z\cdot\widetilde y}{\abs Z}
+\frac{\Lambda}{H}\frac{Z}{\abs Z}\cdot\nabla_{\widetilde y}E_\varepsilon(\widetilde y).
\end{align*}
Since $|s|\le2\mu^{12}$, $R\lesssim\mu^{-1}$, and $\abs{\widetilde y}\lesssim\mu^{-5}$, the second term on the left-hand side is $O(r\mu^5)$. For the last term, we have
\begin{align*}
\nabla_{\widetilde y}E_\varepsilon(\widetilde y)
=
-\varepsilon(R\sigma+Yr)\frac{\widetilde y}{\sqrt{1-(\Lambda/H)^2\abs{\widetilde y}^2}}.
\end{align*}
In the support of $a_m$, we have $R, \sigma, Y, r$ all bounded by $\mu^{-1}$, $(\Lambda/H)\abs{\widetilde y}\le1/2$, and $\abs{\widetilde y}\lesssim\mu^{-5}$. It follows that  $\abs{R\sigma+Yr}\lesssim\mu^{-2}$, and the last term is therefore $\mathrm{O}((\Lambda/H)\mu^{-7})$. Note that 
\begin{align*}
\frac{r\mu^5}{r|Z|}+\frac{(\Lambda/H)\mu^{-7}}{r|Z|}
\lesssim
\mu^{4}+\frac{\Lambda}{H}\mu^{-8}
\lesssim \mu^4+\mu^{\frac{1}{2\beta}-8},
\end{align*}
since $r\gtrsim1$, $|Z|\ge\mu$, and $\Lambda/H\le\mu^{1/(2\beta)}$. Taking $\beta$ sufficiently small and then $\mu$ sufficiently small ensures that the last two terms in the derivative of the phase contribute at most $r\abs Z/2$. In other words, for $|s|\le 2\mu^{12}$, the derivative of the phase in the direction $Z/\abs Z$ is positive throughout the support of $a_m$, there is no critical point in $\widetilde y$. 

We now integrate $I(r,\sigma)$ by parts in the direction $Z/\abs Z$ . Recall that $a_m$ and its derivatives are bounded by a power of $\mu^{-1}$, uniformly in $m$. Moreover, the chain rule gives $\partial_{\widetilde y}^{k}E_\varepsilon(\widetilde y) = \mathrm{O}(\mu^{-2})$ for $k\ge2$. Then, each integration by parts gains a an $m^{-1}$ factor at the cost of a power of $\mu^{-1}$. As we shall see below, when summing over $m$, a gain of $m^{-3}$ suffices. Integrating by parts three times therefore bounds $I(r,\sigma)$ by $O(\mu^{-C}m^{-3})$. 

\medskip
In particular, to estimate the remaining integral in $r$ and $\sigma$, we shall also need the same bound after applying $\partial_r^p\partial_\sigma^q$ to the angular integral. Each derivative hitting the exponential factor introduces an $m$. Hence, in this case, integrating by parts $p+q+3$ times gives the desired bound $\mathrm{O}(\mu^{-C}m^{-3})$.

Writing $r=\tau^2-\sigma^2$ and $\dd r=2\tau\,\dd\tau$, we have
\begin{align*}
\Phi_\varepsilon(\tau,\sigma)=\tau+\varepsilon R\sigma+\varepsilon Y(\tau^2-\sigma^2),
\end{align*}
which is the same phase as \eqref{eq: phase} in the proof of Proposition~\ref{Prop3.3}. But the analysis here is simpler, since we only need an upper bound. For any $b\in C_c^\infty(\R^2)$, the standard Fourier transform gives
\begin{align*}
\left|\int_{\R^2}\ee^{\ii\lambda\Phi_\varepsilon}b(\tau,\sigma) \dd\tau \dd\sigma\right|
\lesssim\frac{1}{\lambda Y}\norm{\widehat b}_{L^1(\R^2)}
\lesssim\frac{1}{\lambda Y}\sum_{p+q\le4}\norm{\partial_\tau^p\partial_\sigma^q b}_{L^1(\R^2)}.
\end{align*}
Since $Y\ge\mu$ and $\abs{\tau}+\abs{\sigma}\lesssim\mu^{-1}$ in the support, the last term is $O(\mu^{-C}\lambda^{-1}m^{-3})$. 
Moreover, we have $|(s-\ii)^n/(s+\ii)^{n+1}|=(1+s^2)^{-1/2}$. Therefore, we obtain
\begin{align*}
\left|\left(\frac{\Lambda}{H}\right)^3
\sum_{\mu\Lambda^2/H\lesssim m\lesssim\Lambda^2/H}
k_{\Lambda,H,m}^{\mathrm{loc},-}\left(R\theta,\left(\frac{\Lambda}{H}\right)(Y\theta+Z)\right)\right|
&\lesssim\,
\mu^{12-C}
\frac{\Lambda^3}{H} \frac{\Lambda}{H}
\sum_{m\gtrsim\mu\Lambda^2/H}m^{-4} \\
&\lesssim\,
\mu^{-C'}\frac H{\Lambda^2}.
\end{align*}
Integrating the left-hand side over $\mathcal{E}_{\Lambda,H}$ with respect to $R^2\dd R \dd\theta \dd Y \dd Z$ gives 
\begin{align*}
\norm{k_{\Lambda,H}^{\mathrm{loc},-}}_{L^1(\mathcal E_{\Lambda,H})}\lesssim\mu^{-C'-6}\frac H{\Lambda^2},
\end{align*}
since $R\le\mu^{-1}$, $|Y|\le\mu^{-1}$, $|Z|\le\mu^{-1}$ in $\mathcal{E}_{\Lambda,H}$. Taking $C_1 = C'+6$ completes the proof. 
\end{proof}

In the angular integral of $k_{\Lambda,H}^{\mathrm{loc},+}$, the phase may now have a critical point in the support of $a_m$. In the following lemma, we apply phase analysis to first understand its precise contribution.
\begin{lemma}\label{lem: angular integral}
Under the assumptions of Proposition~\ref{prop:kernel H norm}. Suppose that $(x,u)\in\mathcal E_{\Lambda,H}$ and $\mu\Lambda^2/H\lesssim m\lesssim\Lambda^2/H$. For $0<\abs v\le\mu^{-12}$, denote by
\begin{align*}
P_{\varepsilon,v}(\widetilde y)
=-\frac{rR^2}{4}\abs{\widetilde y}^2+v\left(rZ\cdot\widetilde y+\frac{\Lambda}{H}E_\varepsilon(\widetilde y)\right),
\end{align*}
the phase of the angular integral $I_{1/v}(r,\sigma)$ given by \eqref{eq: angular integral}. For $\beta$ and then $\mu$ sufficiently small, $P_{\varepsilon,v}$ has a unique critical point $\widetilde y_*$ in the region $(\Lambda/H)|\widetilde y|\le 1/2$, and
\begin{align*}
I_{1/v}(r,\sigma)
=-\frac{\ii v}{m}\,\ee^{\frac{\ii m}{v}P_{\varepsilon,v}(\widetilde y_*)}c_m(r,\sigma,v),
\end{align*}
where the amplitude $c_m$ satisfies, for every multi-index $\alpha$ and $j=0,1,2$, 
\begin{align}\label{est: angular amplitude deriv}
\left|\partial_{r,\sigma,v}^{\alpha}\partial_m^j c_m(r,\sigma,v)\right|
\lesssim_{\alpha,j}\mu^{-C_{\alpha,j}}\left(\frac{H}{\Lambda^2}\right)^j,
\end{align}
in the corresponding spectral support. The constant $C_{\alpha,j}$ is independent of $\beta$, $\Lambda$, $H$, and $m$.
\end{lemma}

\begin{proof}
Recall that $\abs s\ge\mu^{12}$ in the support of $\chi_\infty(s/\mu^{12})$. By changing variables $v=1/s$, we have $0<\abs v\le\mu^{-12}$, and
\begin{align*}
\frac{(s-\ii)^n}{(s+\ii)^{n+1}}\,\dd s
&=\frac{(1-\ii v)^n}{(1+\ii v)^{n+1}}\,\frac{\dd v}{v}
=\frac{\ee^{-\ii m\arctan v}}{v\sqrt{1+v^2}} \dd v,
\end{align*}
since  $1\pm\ii v=\sqrt{1+v^2}\,\ee^{\pm\ii\arctan v}$ and $m=2n+1$.
Hence, the contribution at level $m$, i.e., $(\Lambda/H)^3 k_{\Lambda,H,m}^{\mathrm{loc},+}$, is given by 
\begin{align*}
\frac{\ii}{(2\pi)^6}\frac{\Lambda^3}{H}\sum_{\varepsilon=\pm1}
\int_0^\infty\int_{\R}\ee^{\ii\lambda\Phi_\varepsilon(r,\sigma)}
\int_{\R}\chi_\infty\left(\frac{1}{\mu^{12}v}\right)
\frac{\ee^{-\ii m\arctan v}}{v\sqrt{1+v^2}}\,I_{1/v}(r,\sigma)
\dd v \dd\sigma \dd r,
\end{align*}
where the angular integral $I_{1/v}(r,\sigma)$ is defined in \eqref{eq: angular integral}, and now becomes
\begin{align*}
I_{1/v}(r,\sigma)
&=\int_{\theta^\perp}\ee^{\frac{\ii m}{v}
\left(-\frac{rR^2}{4}\abs{\widetilde y}^2
+v\left(rZ\cdot\widetilde y+\frac{\Lambda}{H}
E_\varepsilon(\widetilde y)\right)\right)}
a_m(r,\sigma,\widetilde y)\,\dd\widetilde y
\end{align*}

Next, we apply stationary phase to extract a factor $v/m$ from $I_{1/v}(r,\sigma)$. This compensates for the singularity $1/v$ arising from the change of variables, and gains an $m^{-1}$ factor. Moreover, it also leaves the critical value in the phase for the radial integral in $(r,\sigma)$.

Since $E_{\varepsilon}$, defined as \eqref{eq: phase E epsilon}, is radial in $\widetilde y$, we have
\begin{align*}
\nabla_{\widetilde y}P_{\varepsilon,v}(\widetilde y)
=vrZ-
\left(\frac{rR^2}{2}+\varepsilon\frac{\Lambda}{H}
\frac{v(R\sigma+Yr)}{\sqrt{1-(\Lambda/H)^2\abs{\widetilde y}^2}}
\right)\widetilde y.
\end{align*}
Thus the critical point $\widetilde{y}_*$ is parallel to $Z$, say $\widetilde{y}_*=vbZ$ for some scalar $b$. Note that $b$ may depend on $r$ and $\sigma$ which are already fixed, but independent of $\widetilde{y}$. We obtain the equation
\begin{align*}
F(b):=\frac{rR^2}{2}b
+\varepsilon\frac{\Lambda}{H}v(R\sigma+Yr)
\frac{b}{\sqrt{1-(\Lambda/H)^2v^2b^2\abs Z^2}}=r.
\end{align*}
According to the estimates $|v|\le\mu^{-12}$, $|R\sigma+Yr|\lesssim\mu^{-2}$, and $(\Lambda/H)|\widetilde y|\le \mu^{1/(2\beta)-5}$ in the support of $a_m$, we know that $0\le b\le4/R^2$ for sufficiently small $\beta$ and $\mu$, and 
\begin{align*}
F'(b) = 
\frac{rR^2}{2}+\varepsilon\frac{\Lambda}{H}\frac{v(R\sigma+Yr)}{\bigl(1-(\Lambda/H)^2v^2b^2\abs Z^2\bigr)^{3/2}}=\frac{rR^2}{2}\left(1+O\left(\frac{\Lambda}{H}\mu^{-16}\right)\right).
\end{align*}
Therefore, for sufficiently small $\beta$ and $\mu$, $F(b)$ is strictly increasing in the interval $0\le b\le4/R^2$, and the equation $F(b)=r$ has a unique solution in this interval. In other words, the angular phase $P_{\varepsilon,v}$ has a unique critical point $\widetilde y_*=vbZ$. This gives
\begin{align}\label{eq: phase asymp}
\frac{P_{\varepsilon,v}(\widetilde y_*)}{v}
=vr|Z|^2\left(b-\frac{R^2}{4}b^2\right)+\frac{\Lambda}{H}E_\varepsilon(vbZ).
\end{align}

On the one hand, we rewrite the equation $F(b)=r$ as 
\begin{align*}
b-\frac{2}{R^2}=-\varepsilon\frac{\Lambda}{H}v\,\frac{2(R\sigma+Yr)b}{rR^2\sqrt{1-(\Lambda/H)^2v^2b^2\abs Z^2}}.
\end{align*}
Using the esitmates $(\Lambda/H)\abs{vbZ}\le1/2$ and $\abs{R\sigma+Yr}\lesssim\mu^{-2}$ again, together with $b\le4/R^2\lesssim\mu^{-2}$ and $rR^2\gtrsim\mu^{2}$, we obtain $b-2/R^2=(\Lambda/H)v\mathrm{O}(\mu^{-6})$. It follows that
\begin{align*}
b-\frac{R^2}{4}b^2-\frac{1}{R^2}
=\left(b-\frac{2}{R^2}\right)\left(\frac12-\frac{R^2b}{4}\right)
=\frac{\Lambda}{H}v\,\mathrm{O}(\mu^{-6}).
\end{align*}
On the other hand, we know from  \eqref{eq: phase E epsilon} that
\begin{align*}
E_\varepsilon(vbZ)=-\varepsilon v^2\frac{(R\sigma+Yr)b^2\abs Z^2}{1+\sqrt{1-(\Lambda/H)^2v^2b^2\abs Z^2}}
=v^2\,\mathrm{O}(\mu^{-8}),
\end{align*}
since $\abs{R\sigma+Yr}\lesssim\mu^{-2}$, $b^2\lesssim\mu^{-4}$, and $\abs Z^2\lesssim\mu^{-2}$. We conclude that 
\begin{align}\label{fml: phase asymp}
\frac{P_{\varepsilon,v}(\widetilde y_*)}{v}
=
\frac{vr\abs Z^2}{R^2}+\frac{\Lambda}{H}v^2O(\mu^{-9}).
\end{align}

Let $e\in\theta^\perp$ be a unit vector such that $e\perp Z$. Since $\widetilde{y}_*=vbZ$ and $(\widetilde y_*\otimes\widetilde y_*)e=(\widetilde y_*\cdot e)\widetilde y_*=0$, we have
\begin{align*}
\nabla_{\widetilde y}^2P_{\varepsilon,v}(\widetilde y_*)e
=- \left(\frac{rR^2}{2}+\varepsilon\frac{\Lambda}{H}\frac{v(R\sigma+Yr)}{\sqrt{1-(\Lambda/H)^2v^2b^2\abs Z^2}}\right)e
=-\frac{F(b)}{b}e=-\frac rb\,e.
\end{align*}
Observe that $\nabla_{\widetilde y}P_{\varepsilon,v}(vtZ)=v(r-F(t))Z$. Then, by differentiating this identity with respect to $t$, we also have, for $t=b$,
\begin{align*}
\nabla_{\widetilde y}^2P_{\varepsilon,v}(\widetilde y_*)Z
= - F'(b)Z.
\end{align*}
Since $r/b\asymp rR^2$ and $F'(b)\asymp rR^2$, the Hessian is therefore negative definite and the critical point is nondegenerate. 

Denote by $\chi_*$ a smooth cutoff function supported in a sufficiently small neighborhood of $\widetilde y_*$ and equal to one near $\widetilde y_*$. According to \cite[Proposition~6, p.~344]{Stein1993}, we obtain
\begin{align*}
\int_{\theta^\perp}\ee^{\frac{\ii m}{v}P_{\varepsilon,v}(\widetilde y)}\chi_*(\widetilde y)a_m(r,\sigma,\widetilde y) \dd\widetilde y
=
-\frac{2\pi\ii v}{m}\,\ee^{\frac{\ii m}{v}P_{\varepsilon,v}(\widetilde y_*)}\frac{a_m(r,\sigma,\widetilde y_*)}{\sqrt{(r/b)F'(b)}}
+\mathrm{O}\left(\mu^{-C}\frac{v^2}{m^2}\right),
\end{align*}
for some constants $C>0$, provided that $\mu$ is sufficiently small. The factor $\mu^{-C}$ in the remainder comes from the bounds on the angular derivatives of $a_m$, as well as the estimate $(rR^2)^{-2}\lesssim\mu^{-4}$.

It remains to estimate the angular integral within the support of $1-\chi_*$. We shall use twice the integration by parts based on the identity
\begin{align*}
\ee^{\frac{\ii m}{v}P_{\varepsilon,v}}
=\frac{v}{\ii m}\frac{\nabla_{\widetilde y}P_{\varepsilon,v}}{\abs{\nabla_{\widetilde y}P_{\varepsilon,v}}^2}\cdot\nabla_{\widetilde y}\ee^{\frac{\ii m}{v}P_{\varepsilon,v}},
\end{align*}
and show that the angular integral contributes in this case at most $\mathrm{O}(\mu^{-C}v^2/m^2)$.

Using the fact that $\nabla_{\widetilde y}P_{\varepsilon,v}(\widetilde y_*)=0$, we write
\begin{align*}
\nabla_{\widetilde y} P_{\varepsilon,v}(\widetilde y)
+\frac{rR^2}{2}(\widetilde y-\widetilde y_*)
=
\int_0^1
\left(\nabla_{\widetilde y}^2P_{\varepsilon,v}(\widetilde y_*+t(\widetilde y-\widetilde y_*))
+\frac{rR^2}{2}\operatorname{Id}\right)(\widetilde y-\widetilde y_*)\,\mathrm dt.
\end{align*}
Recall that 
\begin{align*}
\nabla_{\widetilde y}^2P_{\varepsilon,v}+\frac{rR^2}{2}\operatorname{Id}
=\frac{\Lambda}{H}v\,\nabla_{\widetilde y}^2E_\varepsilon.
\end{align*}
where
\begin{align*}
\bigl\|\nabla_{\widetilde y}^2
E_\varepsilon(\widetilde y_*+t(\widetilde y-\widetilde y_*))\bigr\|
\le\frac{|R\sigma+Yr|}{\bigl(1-(\Lambda/H)^2
|\widetilde y_*+t(\widetilde y-\widetilde y_*)|^2\bigr)^{3/2}}
\lesssim |R\sigma+Yr|.
\end{align*}
provided that $(\Lambda/H)|\widetilde y_*+t(\widetilde y-\widetilde y_*)|\le1/2$.
From the previously proved estimates $|v|\le\mu^{-12}$, $|R\sigma+Yr|\lesssim\mu^{-2}$, and $rR^2\gtrsim\mu^2$, we obtain
\begin{align*}
\frac{1}{rR^2}\,
\left\|\nabla_{\widetilde y}^2P_{\varepsilon,v}(\widetilde y_*+t(\widetilde y-\widetilde y_*))
+\frac{rR^2}{2}\operatorname{Id}\right\|
\lesssim \frac{\Lambda}{H}\frac{\mu^{-12}\mu^{-2}}{\mu^2}
\lesssim \mu^{\frac{1}{2\beta}-16}.
\end{align*}
Taking $\beta$ sufficiently small, then $\mu$ sufficiently small to ensure that $\mu^{1/(2\beta)-16}\le1/4$, we obtain
\begin{align*}
\abs{\nabla_{\widetilde y}P_{\varepsilon,v}(\widetilde y)}
\ge \frac{rR^2}{4}\abs{\widetilde y-\widetilde y_*},
\end{align*}
where $\abs{\widetilde y-\widetilde y_*}\gtrsim 1$ in the support of $(1-\chi_*)a_m$. It follows that $|\nabla_{\widetilde y}P_{\varepsilon,v}(\widetilde y)|\gtrsim\mu^2$ in the same support. Moreover, from the derivative estimates of $E_{\varepsilon}$, we know that $\nabla^k P_{\varepsilon,v}=\mathrm{O}(rR^2)$ for $k=2,3$. Integrating by parts twice in $\widetilde y$, we obtain
\begin{align*}
\left|\int_{\theta^\perp}\ee^{\frac{\ii m}{v}P_{\varepsilon,v}(\widetilde y)}(1-\chi_*(\widetilde y))\,a_m(r,\sigma,\widetilde y) \dd\widetilde y\right|
\lesssim \mu^{-C}\frac{v^2}{m^2},
\end{align*}
for some constant $C>0$.

Combining the contributions from the supports $\chi_*$ and $1-\chi_*$, we finally establish the expansion of the augular integral
\begin{align}\label{fml: asymp Iv}
I_{1/v}(r,\sigma)
=
-\frac{2\pi\ii v}{m}\,\ee^{\frac{\ii m}{v}P_{\varepsilon,v}(\widetilde y_*)}\frac{a_m(r,\sigma,\widetilde y_*)}{\sqrt{(r/b)F'(b)}}
+\mathrm{O}\left(\mu^{-C}\frac{v^2}{m^2}\right).
\end{align}

For $v\neq0$, define
\begin{align}\label{def: cm}
c_m(r,\sigma,v)=\frac{\ii m}{v}\,\ee^{-\frac{\ii m}{v}P_{\varepsilon,v}(\widetilde y_*)}I_{1/v}(r,\sigma).
\end{align}
To prove \eqref{est: angular amplitude deriv}, we first consider the contribution from the support of $\chi_*$. Let
\begin{align*}
c_m^*(r,\sigma,v)
:=
\frac{\ii m}{v} \int_{\theta^\perp}
\ee^{\frac{\ii m}{v}
(P_{\varepsilon,v}(\widetilde y)-P_{\varepsilon,v}(\widetilde y_*))}
\chi_*(\widetilde y)a_m(r,\sigma,\widetilde y)\dd\widetilde y
\end{align*}

According to the chain rule, we may treat $m/v$ as a separate factor depending on $m$ and $v$. We first consider the terms in which no derivative falls on this factor. For each $r,\sigma,v$, the difference $P_{\varepsilon,v}(\widetilde y)-P_{\varepsilon,v}(\widetilde y_*)$ and its angular gradient vanish at $\widetilde y=\widetilde y_*$. After translating the critical point to the origin, this difference and all its derivatives with respect to $r,\sigma,v$ vanish to at least second order at the origin. Thus, when a derivative hits the exponential factor with respect to $r,\sigma,v$, the term in which the derivative acts on translated phase difference gets $\ii m/v$ times a function that vanishes to at least second order at the origin. According to \cite[Estimate (23), p.~345]{Stein1993}, this second-order vanishing gives an additional factor $\abs v/m$ in the two-dimensional stationary phase estimate. More generally, if there are $k$ such derivatives hitting the translated phase difference in the exponential factor, they then give a product of $k$ factors vanishing to order at least two at the origin. Note also that if a derivative falls on a previously differentiated phase difference, that factor still vanishes to order at least two at the origin. By the same estimate with vanishing order $2k$, the contribution from this case to $c_m$ is bounded by
\begin{align*}
\frac{m}{\abs v}\,
\left(\frac{m}{\abs v}\right)^k\,
\mu^{-C}\left(\frac{\abs v}{m}\right)^{1+k}
\lesssim\mu^{-C}.
\end{align*}

For the contribution from the case where derivatives acting on the amplitude, we know from \eqref{est: am mixed deriv} and the previously 
obtained estimate $\abs{\partial_{r,\sigma,v}^{\alpha}\widetilde y_*}\lesssim_\alpha\mu^{-C_\alpha}$ that
\begin{align*}
\left|\partial_{r,\sigma,\widetilde y}^{\alpha}\partial_{v}^{p}\partial_m^j\bigl[a_m(r,\sigma,\widetilde y_*+\widetilde y)\bigr]\right|\lesssim_{\alpha,p,j}\mu^{-C_{\alpha,p,j}}\left(\frac{H}{\Lambda^2}\right)^j.
\end{align*}
Therefore, if a mixed derivative of the amplitude involves $j$ derivatives with respect to $m$, the corresponding contribution is bounded by
\begin{align*}
\frac{m}{\abs v}
\mu^{-C}\left(\frac{H}{\Lambda^2}\right)^j\left(\frac{\abs v}{m}\right)=\mu^{-C}\left(\frac{H}{\Lambda^2}\right)^j.
\end{align*}

Since the derivatives of $\chi_*(\widetilde y_*+\widetilde y)$ produce no additional contributions, it remains to analyze the contributions from derivatives falling on the factor $m/v$. Note first that, by \eqref{fml: asymp Iv} and \eqref{def: cm}, the factors $m/v$ and $v/m$ cancel in the leading term. The higher-order terms in the stationary phase expansion then contain positive integer powers of $v/m$. Secondly, when $k$ derivatives fall on the phase difference inside the exponential, they produce the factor $(\ii m/v)^k$. The product of the $k$ derivatives of the phase difference vanishes to order at least $2k$ at the origin. Hence, the first possible nonzero term in the stationary phase expansion has order $(v/m)^{k+1}$, by \cite[Estimate (23), p.~345]{Stein1993}. Moreover, the powers of $v/m$ that can occur in $c_m^*$ are
\begin{align*}
\left(\frac{\ii m}{v}\right)^k\,
\frac{\ii m}{v}\,
\left(\frac vm\right)^{k+1+\ell}
=\ii^{k+1}\left(\frac vm\right)^\ell,
\end{align*}
for all $\ell\in\mathbb{N}$. In other words, only nonnegative integer powers of $v/m$ remain, none of these factors introduces a singularity as $v\to0$. 

Having so far kept $m/v$ fixed, we now consider the derivatives hitting $m/v$. Note that, when $v\partial_v$ falls on $(\ii m/v)^{k+1}$ outside the exponential, it produces the factor $-(k+1)$, while hitting $m/v$ inside the exponential produces an additional factor $-\ii m/v$ times the phase difference, which vanishes to second order. A key observation is that the leading terms of these two contributions cancel. Indeed, replacing $m/v$ by $m/t$, we may recover the original expansion by integrating the expansion obtained after applying $1+t\partial_t=\partial_t(t\,\cdot)$ from $0$ to $v$ and dividing by $v$. Since
\begin{align*}
\frac1v\int_0^v\left(\frac tm\right)^\ell\dd t
=\frac1{\ell+1}\left(\frac vm\right)^\ell,
\end{align*}
we deduce from the comparison of coefficients that $v\partial_v$ acts term by term on the expansion. Iterating this argument and using the fact
\begin{align*}
\partial_v^p=v^{-p}\prod_{j=0}^{p-1}(v\partial_v-j),
\end{align*}
we see that the first $p$ terms vanish, since $\prod_{j=0}^{p-1}(\ell-j)=0$ for $\ell=0,\ldots,p-1$. The factor $v^{-p}$ in the remainder will be canceled after expanding to sufficiently high order.

For $\ell\ge1$ and $p\le\ell$, we have
\begin{align*}
\left|\partial_v^p\partial_m^q\left(\frac vm\right)^\ell\right|\lesssim_{\ell,p,q}m^{-p-q}\left|\frac vm\right|^{\ell-p}\lesssim_{\ell,p,q}m^{-q},
\end{align*}
since $m\ge1$ and $\abs v/m\lesssim\mu^{-13}H/\Lambda^2\le\mu^{1/(2\beta)-13}\le\mu^3/4$ by the choice of $\beta$ and $\mu$ in the Hessian estimate above. For $p>\ell$, the derivative of $(v/m)^\ell$ vanishes. Fix the orders of differentiation $p$ and $q$, and take the stationary phase expansion to order greater than $p$. If $\widetilde{q}$ of the $q$ derivatives with respect to $m$ fall on $(v/m)^\ell$, the corresponding contribution is bounded by
\begin{align*}
m^{-\widetilde{q}}\mu^{-C}\left(\frac{H}{\Lambda^2}\right)^{q-\widetilde{q}}
\lesssim \mu^{-C'}\left(\frac{H}{\Lambda^2}\right)^q,
\end{align*}
since $m^{-1}\lesssim\mu^{-1}H/\Lambda^2$. Moreover, the remainder after applying $\partial_v^p\partial_m^q$ satisfies the same bound by \cite[Proposition~6 p.~344 and Estimate (8) p.~334]{Stein1993}.

We see from the above estimates that the derivatives with respect to $r,\sigma,v$ cost at most a power of $\mu^{-1}$, while each derivative in $m$ contributes either $H/\Lambda^2$ or $m^{-1}\lesssim\mu^{-1}H/\Lambda^2$. Thus, for every multi-index $\alpha$ and $j=0,1,2$,
\begin{align*}
\left|\partial_{r,\sigma,v}^{\alpha}\partial_m^j c_m^*(r,\sigma,v)\right|
\lesssim_{\alpha,j}
\mu^{-C_{\alpha,j}}\left(\frac{H}{\Lambda^2}\right)^j.
\end{align*}

\medskip
We now estimate $c_m-c_m^*$. We have already seen that $\abs{\nabla_{\widetilde y}P_{\varepsilon,v}}\gtrsim\mu^2$ in the support of $(1-\chi_*)a_m$. Each integration by parts in $\widetilde y$ thus gains a factor $\abs v/m$, up to a power of $\mu^{-1}$. Suppose that there are $k$ factors of $m/v$ from the exponential. If \(p\) derivatives in \(v\) and \(q\) in \(m\) fall on these factors, we obtain an additional factor of $|v|^{-p}m^{-q}$. The remaining $j-q$ derivatives in $m$ fall on the amplitude. After $N$ integrations by parts, this term is bounded by 
\begin{align*}
\mu^{-C}\left(\frac{m}{\abs v}\right)^{1+k}
\abs v^{-p}m^{-q}
\left(\frac{H}{\Lambda^2}\right)^{j-q}
\left(\frac{\abs v}{m}\right)^N.
\end{align*}
Taking $N=1+k+p$ and using $m^{-1}\lesssim\mu^{-1}H/\Lambda^2$, we conclude that
\begin{align*}
\left|\partial_{r,\sigma,v}^{\alpha}\partial_m^j(c_m-c_m^*)(r,\sigma,v)\right|
\lesssim_{\alpha,j}
\mu^{-C_{\alpha,j}}\left(\frac{H}{\Lambda^2}\right)^j.
\end{align*}
Together with the above estimate of $c_m^*$, we prove \eqref{est: angular amplitude deriv}. The proof is finally complete.
\end{proof}

\begin{lemma}\label{lem: kernel local +}
There exists $C_{2}>0$ such that
\begin{align*}
\norm{k_{\Lambda,H}^{\mathrm{loc},+}}_{L^1(\mathcal E_{\Lambda,H})}
\lesssim
\mu^{1/2}+\mu^{-C_2}\left(\frac{\Lambda}{H}+\frac H{\Lambda^2}\right).
\end{align*}
\end{lemma}

\begin{proof}
Assume again $Y>0$. Recall that the contribution at level $m$ is given by
\begin{align*}
&\left(\frac{\Lambda}{H}\right)^3
k_{\Lambda,H,m}^{\mathrm{loc},+}\!
\left(R\theta,\frac{\Lambda}{H}(Y\theta+Z)\right)\\
&\quad=\frac{\ii}{(2\pi)^6}\frac{\Lambda^3}{H}
\sum_{\varepsilon=\pm1}
\int_0^\infty\int_{\R}\ee^{\ii\lambda\Phi_\varepsilon(r,\sigma)}
\int_{\R}\chi_\infty\!\left(\frac{1}{\mu^{12}v}\right)
\frac{\ee^{-\ii m\arctan v}}{v\sqrt{1+v^2}}\,
I_{1/v}(r,\sigma) \dd v \dd\sigma \dd r.
\end{align*}
where $\lambda=mH/\Lambda$. According to Lemma~\ref{lem: angular integral}, the angular integral satisifies 
\begin{align*}
I_{1/v}(r,\sigma)
=-\frac{\ii v}{m}\,\ee^{\frac{\ii m}{v}P_{\varepsilon,v}(\widetilde y_*)}c_m(r,\sigma,v).
\end{align*}
Then, we shall apply again the method of stationary phase to the integral
\begin{align*}
-\frac{\ii}{m}
\int_{\R}\chi_\infty\!\left(\frac{1}{\mu^{12}v}\right)
\frac{\ee^{-\ii m\arctan v}}{\sqrt{1+v^2}}
\int_0^\infty\int_{\R}
\ee^{\ii\lambda\Phi_\varepsilon(r,\sigma)
+\frac{\ii m}{v}P_{\varepsilon,v}(\widetilde y_*)}
c_m(r,\sigma,v) \dd\sigma \dd r \dd v.
\end{align*}
for $\varepsilon=\pm1$. Changing variables $\tau=\sqrt{r+\sigma^2}$ and noting $m/\lambda=\Lambda/H$, we write
\begin{align*}
\ii\lambda\Phi_\varepsilon(r,\sigma)
+\frac{\ii m}{v}P_{\varepsilon,v}(\widetilde y_*)
=
\ii\lambda \underbrace{\left(
\Phi_\varepsilon(\tau^2-\sigma^2,\sigma)
+\frac{\Lambda}{H}\frac{P_{\varepsilon,v}(\widetilde y_*)}{v} \right)
}_{:=F_{\varepsilon,\Lambda,H}(\tau,\sigma,v)}.
\end{align*}
The corresponding amplitude becomes $2\tau c_m(\tau^2-\sigma^2,\sigma,v)$.

\medskip
We first locate the possible critical points of the radial phase in $(\tau,\sigma)$. As in the proof of \eqref{fml: phase asymp}, we differentiate \eqref{eq: phase asymp} and use the formulas for $b-2/R^2$ and $E_\varepsilon(vbZ)$, together with $F'(b)\gtrsim\mu^2$, to obtain
\begin{align}\label{est: phase F}
\left|\partial_{r,\sigma,v,Y}^{\alpha}
\left(
\frac{P_{\varepsilon,v}(\widetilde y_*)}{v}
-\frac{vr\abs Z^2}{R^2}
\right)\right|
\lesssim_\alpha \frac{\Lambda}{H}\mu^{-C_\alpha}
\end{align}
for multi-index $\alpha$.

For $\varepsilon=1$, we know from the proof of Proposition~\ref{Prop3.3} that $\partial_\tau\Phi_+=1+2Y\tau\ge1$ in the spectral support. Since $\partial_\tau=2\tau\partial_r$, we also know that
\begin{align*}
\partial_\tau\left(\frac{\Lambda}{H}\frac{P_{+,v}(\widetilde y_*)}{v}\right)
=\frac{\Lambda}{H}\,2\tau
\left(\frac{v|Z|^2}{R^2}
+\mathrm{O}\left(\frac{\Lambda}{H}\mu^{-C}\right)\right)
=\mathrm{O}\left(\frac{\Lambda}{H}\mu^{-C'}\right).
\end{align*}
The last estimate follows from the fact that $\tau,|v|,|Z|,R^{-1}$ are all bounded by a power of $\mu^{-1}$. Recall that $\Lambda/H\le\mu^{1/(2\beta)}$. Hence, taking $\beta$ sufficiently small, then $\mu$ sufficiently small, we get
\begin{align*}
\partial_\tau
F_{+,\Lambda,H}(\tau,\sigma,v)
\ge\frac12.
\end{align*}
According to estimate \eqref{est: angular amplitude deriv}, using twice integration by parts in $\tau$, we obtain
\begin{align}\label{fml: F+ estimate}
2\int_0^\infty\int_{\R}
\ee^{\ii\lambda F_{+,\Lambda,H}(\tau,\sigma,v)}
\tau c_m(\tau^2-\sigma^2,\sigma,v) \dd\sigma \dd \tau
=
\mathrm{O}(\mu^{-C}\lambda^{-2}).
\end{align}

\medskip
For $\varepsilon=-1$, the phase becomes
\begin{align*}
F_{-,\Lambda,H}(\tau,\sigma,v)
=
\tau-R\sigma
-\left(Y-\frac{\Lambda}{H}\frac{v\abs Z^2}{R^2}\right)
(\tau^2-\sigma^2)
+\mathrm{O}\left(\left(\frac{\Lambda}{H}\right)^2\mu^{-C}\right).
\end{align*}
Its quadratic part is exactly the phase \eqref{eq: phase} in Proposition~\ref{Prop3.3} with $Y$ replaced by $Y-(\Lambda/H)v\abs Z^2/R^2$, which is comparable to $Y\ge\mu$ for $\beta$ and $\mu$ both sufficiently small.

To show that $F_{-,\Lambda,H}(\tau,\sigma,v)$ has a critical point, we extend the error term to the whole $(\tau,\sigma)$-plane using a smooth compactly supported cutoff function independent of $m$ and equal to one in the radial support. Outside the compact support, $F_{-,\Lambda,H}(\tau,\sigma,v)$ coincides with its quadratic part. The norm of its gradient tends to infinity as $\abs{(\tau,\sigma)}\to\infty$. Hence $\abs{\nabla_{\tau,\sigma}F_{-,\Lambda,H}}^2$ attains its minimum. Let $(\tau_*,\sigma_*)$ be a point where this minimum is attained. At this point, the chain rule gives
\begin{align*}
0
=\nabla_{\tau,\sigma}\left(\frac12\abs{\nabla_{\tau,\sigma}F_{-,\Lambda,H}}^2\right)
=\nabla_{\tau,\sigma}^2F_{-,\Lambda,H}\,\nabla_{\tau,\sigma}F_{-,\Lambda,H}.
\end{align*}
According to the estimte \eqref{est: phase F}, we have
\begin{align*}
\nabla_{\tau,\sigma}^2F_{-,\Lambda,H}
=
2\left(Y-\frac{\Lambda}{H}\frac{v\abs Z^2}{R^2}\right)
\begin{pmatrix}-1&0\\0&1\end{pmatrix}
+\mathrm{O}\left(\left(\frac{\Lambda}{H}\right)^2\mu^{-C}\right).
\end{align*}
Since $\Lambda/H\le\mu^{1/(2\beta)}$ and $Y\ge\mu$, the error is $\mathrm{o}(Y)$ for $\beta$ sufficiently small. Thus $\partial_\tau^2F_{-,\Lambda,H}<0$ and $\partial_\sigma^2F_{-,\Lambda,H}>0$. It follows that
\begin{align*}
\det\nabla_{\tau,\sigma}^2F_{-,\Lambda,H}
=
\partial_\tau^2F_{-,\Lambda,H}\,\partial_\sigma^2F_{-,\Lambda,H}
-\left(\partial_\tau\partial_\sigma F_{-,\Lambda,H}\right)^2
<0,
\end{align*}
so the Hessian is invertible. Therefore, $\nabla_{\tau,\sigma}F_{-,\Lambda,H}=0$ at $(\tau_*,\sigma_*)$, i.e., $(\tau_*,\sigma_*)$ is a nondegenerate critical point of $F_{-,\Lambda,H}$. By the above Hessian estimate, integrating the Hessian along the segment from $(\tau_*,\sigma_*)$ to $(\tau,\sigma)$ gives $\abs{\nabla_{\tau,\sigma}F_{-,\Lambda,H}(\tau,\sigma,v)}\gtrsim Y\abs{(\tau-\tau_*,\sigma-\sigma_*)}$. Since $Y>0$, the gradient can vanish only at $(\tau_*,\sigma_*)$, so the critical point is unique. It satisfies
\begin{align*}
(\tau_*,\sigma_*)
=\frac{(1,R)}{2\left(Y-\frac{\Lambda}{H}\frac{v\abs Z^2}{R^2}\right)}
+\mathrm{O}\left(\left(\frac{\Lambda}{H}\right)^2\mu^{-C}\right).
\end{align*}
From where, we deduce that 
\begin{align*}
F_{-,\Lambda,H}(\tau_*,\sigma_*,v)
&=\frac{1-R^2}{4\left(Y-\frac{\Lambda}{H}\frac{v\abs Z^2}{R^2}\right)}
+\mathrm{O}\left(\left(\frac{\Lambda}{H}\right)^2\mu^{-C}\right).
\end{align*}

Moreover, the derivatives in $v$ and $Y$ of $F_{-,\Lambda,H}(\tau_*,\sigma_*,v)$ gives the error term bound $\mathrm{O}((\Lambda/H)^2\mu^{-C'})$ for some $C'>0$. As in the proof of Proposition \ref{Prop3.3}, the stationary phase theorem in dimension $2$ implies
\begin{align}\label{fml: F- expansion}
2\int_0^\infty\int_{\R}
&\ee^{\ii\lambda F_{-,\Lambda,H}(\tau,\sigma,v)}
\tau c_m(\tau^2-\sigma^2,\sigma,v) \dd\sigma \dd \tau\notag\\
&=
\frac{2\pi}{\lambda}
\ee^{\ii\lambda F_{-,\Lambda,H}(\tau_*,\sigma_*,v)}
\frac{2\tau_*c_m(\tau_*^2-\sigma_*^2,\sigma_*,v)}
{\sqrt{\abs{\det\nabla_{\tau,\sigma}^2
F_{-,\Lambda,H}(\tau_*,\sigma_*,v)}}}
+\mathrm{O}(\mu^{-C}\lambda^{-2}).
\end{align}

\medskip
Using the estimates for the angular integral in Lemma~\ref{lem: angular integral}, we have obtained the asymptotic expansion \eqref{fml: F- expansion} for the radial integral. We now use this expansion to estimate the integral in $v$ and the sum over the levels $m$.

According to \eqref{fml: kernel change variables}, we deduce from \eqref{fml: F+ estimate} and \eqref{fml: F- expansion} that the remainder in the asymptotic expansion of the raidal integral, is bounded, in the $L^1(\mathcal E_{\Lambda,H})$ norm, by
\begin{align*}
\sum_{m\gtrsim\mu\Lambda^2/H}
\underbrace{\vphantom{\left(\frac{\Lambda}{H}\right)^3}
\frac{\Lambda^3}{H}\frac{1}{m}}_{\textnormal{prefactor}}\,\,\,
\underbrace{\vphantom{\left(\frac{\Lambda}{H}\right)^3}
\mu^{-C}\lambda^{-2}}_{\textnormal{remainder}}\,\,
\underbrace{\vphantom{\left(\frac{\Lambda}{H}\right)^3}
\mu^{-12}}_{v-\textnormal{integral}}\,\,\,
\underbrace{\vphantom{\left(\frac{\Lambda}{H}\right)^3}
\mu^{-6}}_{\mathcal E_{\Lambda,H}-\textnormal{volume}}.
\end{align*}
Since $\lambda=mH/\Lambda$, the contribution from the remainder is therefore
\begin{align}\label{est: remainder final}
\mu^{-C-18}\frac{\Lambda^5}{H^3}
\sum_{m\gtrsim\mu\Lambda^2/H}m^{-3}
&\lesssim \mu^{-C-18}\frac{\Lambda^5}{H^3}
\left(\mu\frac{\Lambda^2}{H}\right)^{-2}
=\mu^{-C-20}\frac{\Lambda}{H}.
\end{align}    

\medskip
It remains to understand the contribution from the leading term in \eqref{fml: F- expansion}. For a fixed level $m$, we study the oscillatory integral 
\begin{align}\label{fml: v integral}
\frac{\Lambda^3}{H}\frac{1}{m}\frac{1}{\lambda}
\int_{\R}
\ee^{\ii m S_{-,\Lambda,H}(v)}
\frac{\chi_\infty\!\left(\frac{1}{\mu^{12}v}\right)}{\sqrt{1+v^2}}\,
\frac{2\tau_*c_m(\tau_*^2-\sigma_*^2,\sigma_*,v)}
{\sqrt{\abs{\det\nabla_{\tau,\sigma}^2F_{-,\Lambda,H}(\tau_*,\sigma_*,v)}}}
\,\dd v,
\end{align}
where the phase $S_{-,\Lambda,H}(v)$ satisfies
\begin{align}\label{fml: S- expansion}
S_{-,\Lambda,H}(v)
&:=\frac{H}{\Lambda}F_{-,\Lambda,H}(\tau_*,\sigma_*,v)-\arctan v\\
&=\frac{H}{\Lambda}\frac{1-R^2}{4Y}
+\frac{(1-R^2)\abs Z^2}{4R^2Y^2}\,v-\arctan v
+\mathrm{O}\left(\frac{\Lambda}{H}\mu^{-C}\right).
\end{align}
Recall that, for each $p\ge0$, the $p$-th derivative of the remainder with respect to $v$ is $\mathrm{O}((\Lambda/H)\mu^{-C_p})$. 

\medskip
We shall divide the analysis into two parts. If the oscillation in $v$ is strong, we first estimate the $v$-integral at each level and then sum over $m$. Otherwise, we first sum over $m$ and then estimate the $v$-integral.

Let $N$ be a positive integer to be chosen below. We insert the following cutoff functions in the integral \eqref{fml: v integral}:
\begin{align*}
\chi_\infty\left(\frac{v}{\mu^N}\right)
\chi_\infty\left(
\frac{(\partial_v S_{-,\Lambda,H})(v)}{\mu^N}\right).
\end{align*}
In their supports, we have $\abs v\gtrsim\mu^N$ and $\abs{\partial_v S_{-,\Lambda,H}(v)}\gtrsim\mu^N$. Using twice integrations by parts for \eqref{fml: v integral}, we gain a factor $m^{-2}$. On the one hand, the derivatives hitting the phase satisfy $\partial_v^p S_{-,\Lambda,H}=\mathrm{O}(\mu^{-C_p})$ for $1\le p\le3$. On the other hand, the derivatives falling on the amplitude, the cutoffs, or the phase derivative implies at most a power of $\mu^{-1}$ depending on $N$. Since $\abs v\le\mu^{-12}$, the integral \eqref{fml: v integral} with these two cutoff functions is bounded by $\mu^{-C_N} m^{-2}$ at level $m$. The corresponding contribution in $L^1(\mathcal E_{\Lambda,H})$ is therefore bounded by
\begin{align*}
\frac{\Lambda^3}{H}\frac{\Lambda}{H}
\sum_{m\gtrsim\mu\Lambda^2/H} \mu^{-C_N} m^{-4} 
\lesssim \mu^{-C_N} \frac{\Lambda^4}{H^2}\left(\mu\frac{\Lambda^2}{H}\right)^{-3}
\lesssim \mu^{-C_N'} \frac{H}{\Lambda^2}.
\end{align*}
 
\medskip
In the support of the complementary parts, either $|v|\le2\mu^N$ or $|\partial_v S_{-,\Lambda,H}(v)|\le2\mu^N$. We now sum over $m$ levels before integrating in $v$. Including the smooth cutoff functions in $c_m$, then $c_m$ extends by zero to the whole real $m$-axis. The factors in \eqref{fml: v integral} that depend on $m$ are 
\begin{align*}
\ee^{\ii m S_{-,\Lambda,H}(v)}
\left(\frac{\Lambda^2}{mH}\right)^2
c_m(\tau_*^2-\sigma_*^2,\sigma_*,v).
\end{align*}

For $s\in\R$, we deduce from the Poisson summation formula that
\begin{align*}
&\sum_{\substack{m\ge1\\m\ {\rm odd}}}
\ee^{\ii m s}
\left(\frac{\Lambda^2}{mH}\right)^2
c_m(\tau_*^2-\sigma_*^2,\sigma_*,v)\\
&\qquad=
\frac12\sum_{\ell\in\mathbb Z}(-1)^\ell
\int_0^\infty
\ee^{\ii m(s-\pi\ell)}
\left(\frac{\Lambda^2}{mH}\right)^2
c_m(\tau_*^2-\sigma_*^2,\sigma_*,v) \dd m.
\end{align*}
Denote by $\widetilde{I}(s,\ell,v)$ the last integral in the sum over $\ell\in\mathbb Z$. Since $(\tau_*,\sigma_*)$ is independent of $m$ and $m^{-1}\lesssim\mu^{-1}H/\Lambda^2$ in the support, \eqref{est: angular amplitude deriv} gives, for $j=0,1,2$,
\begin{align*}
\left|\partial_m^j\left[\left(\frac{\Lambda^2}{mH}\right)^2 c_m(\tau_*^2-\sigma_*^2,\sigma_*,v)\right]\right|
\lesssim \mu^{-C}\left(\frac H{\Lambda^2}\right)^j.
\end{align*}
Recall that $\mu\Lambda^2/H\lesssim m\lesssim\Lambda^2/H$. Then for each $\ell\in\mathbb Z$, the integral $\widetilde{I}(s,\ell,v)$ is bounded by $\mu^{-C}\Lambda^2/H$. This assumption on $m$ also implies, when $s=\pi\ell$, that the left-hand side of the above Poisson summation formula is bounded by $\mu^{-C}\Lambda^2/H$.

Now, assume that $s\ne\pi\ell$. Then, using twice integration by parts, we know that the integral $\widetilde{I}(s,\ell,v)$ is bounded by
\begin{align*}
\frac{\mu^{-C}}{\abs{s-\pi\ell}^2}
\left(\frac H{\Lambda^2}\right)^2
\frac{\Lambda^2}{H}
=
\frac{\mu^{-C}}{\abs{s-\pi\ell}^2}
\frac{H}{\Lambda^2}.
\end{align*}
We deduce that, for all $s\in\R$ and $\ell\in\mathbb Z$,
\begin{align*}
\abs{\widetilde{I}(s,\ell,v)}
\lesssim
 \mu^{-C}\frac{\Lambda^2/H}{\left(1+(\Lambda^2/H)\abs{s-\pi\ell}\right)^2}.
\end{align*}
Taking $s=S_{-,\Lambda,H}(v)$ and summing up over $\ell\in\mathbb Z$, we therefore obtain
\begin{align*}
\left|\sum_{\substack{m\ge1\\m\ {\rm odd}}}
\ee^{\ii m S_{-,\Lambda,H}(v)}
\left(\frac{\Lambda^2}{mH}\right)^2
c_m(\tau_*^2-\sigma_*^2,\sigma_*,v)\right|
\lesssim 
\sum_{\ell\in\mathbb Z}
\frac{\mu^{-C} \Lambda^2/H}{\left(1+(\Lambda^2/H)\abs{S_{-,\Lambda,H}(v)-\pi\ell}\right)^2}.
\end{align*}
The remaining factors in \eqref{fml: v integral} are independent of $m$, and are bounded by a power of $\mu^{-1}$. 

According to \eqref{fml: kernel change variables}, we shall estimate the above sum over $\ell\in\mathbb Z$ in the $Y$-integral, by keeping $R,\theta,Z,v$ fixed. We know from \eqref{fml: S- expansion} that 
\begin{align*}
\partial_Y S_{-,\Lambda,H}(v)
&=-\frac H\Lambda\frac{1-R^2}{4Y^2}+\mathrm{O}(\mu^{-C}),\\
\partial_Y\partial_v S_{-,\Lambda,H}(v)
&=-\frac{(1-R^2)\abs Z^2}{2R^2Y^3}+\mathrm{O}\left(\frac{\Lambda}{H}\mu^{-C}\right).
\end{align*}
Recall that, in the set $\mathcal E_{\Lambda,H}$, we have $|1-R^2|\ge\mu$, $|Z|\ge\mu$, and $\mu\le R,Y\le\mu^{-1}$. Then,
\begin{align*}
\left|-\frac H\Lambda\frac{1-R^2}{4Y^2}\right|
\gtrsim \frac H\Lambda \mu^3
\qquad\textnormal{and}\qquad
\left|-\frac{(1-R^2)\abs Z^2}{2R^2Y^3}\right|
\gtrsim \mu^8.
\end{align*}
Therefore, each leading term dominates its remainder for $\beta$ and $\mu$ sufficiently small, and the derivatives $\partial_Y S_{-,\Lambda,H}(v)$ and $\partial_Y\partial_v S_{-,\Lambda,H}(v)$ have the same sign as their respective leading terms.

\medskip
For fixed $R,\theta,Z$, let $J$ be any subinterval of the interval of all $Y>0$ for which the corresponding point belongs to $\mathcal E_{\Lambda,H}$. Not that the value of the phase varies with $Y$. Changing variables from $Y$ to $s=S_{-,\Lambda,H}(v)$ then gives $|\dd Y/\dd s|=|\partial_Y S_{-,\Lambda,H}(v)|^{-1}$, which is bounded by $(\Lambda/H)\mu^{-3}$, and
\begin{align*}
&\int_J\sum_{\ell\in\mathbb Z}
\frac{\Lambda^2/H}{\left(1+(\Lambda^2/H)\abs{S_{-,\Lambda,H}(v)-\pi\ell}\right)^2}\,\dd Y\\
&\qquad\qquad\lesssim \frac{\Lambda}{H}\mu^{-3}
\int_{\{S_{-,\Lambda,H}(v):\,Y\in J\}}
\sum_{\ell\in\mathbb Z}
\frac{\Lambda^2/H}{\left(1+(\Lambda^2/H)\abs{s-\pi\ell}\right)^2}\,\dd s.
\end{align*}
On the one hand, note that the last sum is $\pi$-periodic in $s$. Interchanging the sum and the integral below, then translating $s-\pi\ell$ to $s$, we get
\begin{align*}
\int_0^\pi\sum_{\ell\in\mathbb Z}
\frac{\Lambda^2/H}{\left(1+(\Lambda^2/H)\abs{s-\pi\ell}\right)^2}\,\dd s
=\int_{\R}\frac{\Lambda^2/H}{\left(1+(\Lambda^2/H)\abs s\right)^2}\,\dd s
=2.
\end{align*}
On the other hand, we know from the upper bound of $\abs{\partial_Y S_{-,\Lambda,H}(v)}$ that
\begin{align*}
|\{S_{-,\Lambda,H}(v):\,Y\in J\}|
=\int_J\bigl|\partial_Y S_{-,\Lambda,H}(v)\bigr|\,\mathrm dY
\lesssim \frac H\Lambda\mu^{-C}|J|.
\end{align*}
Hence $|\{S_{-,\Lambda,H}(v):\,Y\in J\}|$ meets at most $\mathrm{O}(1+(H/\Lambda)\mu^{-C}\abs J)$ $\pi$-periods. We obtain
\begin{align*}
\int_{J} \left|
\sum_{\substack{m\ge1\\m\ {\rm odd}}}
\ee^{\ii m S_{-,\Lambda,H}(v)}
\left(\frac{\Lambda^2}{mH}\right)^2
c_m(\tau_*^2-\sigma_*^2,\sigma_*,v) \right|\dd Y
&\lesssim
\mu^{-C}\frac{\Lambda}{H}\mu^{-3}
\left(1+\frac H\Lambda\mu^{-C}\abs J\right)\\
&\lesssim
\mu^{-C'}\left(\frac{\Lambda}{H}+|J|\right).
\end{align*}

\medskip
For $|v|\le2\mu^N$, we choose, with $R,\theta,Z$ fixed, $J$ to be the whole interval of all $Y>0$ for which the corresponding point belongs to $\mathcal E_{\Lambda,H}$. Then the length of $J$ satisfies $|J|\lesssim\mu^{-1}$. When $|\partial_v S_{-,\Lambda,H}(v)|\le2\mu^N$, for any two points $Y_1 < Y_2$ satisfying this inequality, the mean value theorem gives
\begin{align*}
4\mu^N
&\ge
\left|
\left.\partial_v S_{-,\Lambda,H}(v)\right|_{Y=Y_2}
-
\left.\partial_v S_{-,\Lambda,H}(v)\right|_{Y=Y_1}
\right|\\
&\ge
(Y_2-Y_1)
\inf_{Y\in[Y_1,Y_2]}
\left|\partial_Y\partial_v S_{-,\Lambda,H}(v)\right|
\ge c\mu^8(Y_2-Y_1).
\end{align*}
Therefore, the length of $J$ satisfies $|J|\lesssim\mu^{N-8}$ in this case.

Including the integration in $R,\theta,Z$ from \eqref{fml: kernel change variables}, the contribution from the complementary support is bounded by
\begin{align*}
\mu^{-C}\left[
\mu^N\left(\mu^{-1}+\frac{\Lambda}{H}\right)
+\mu^{-12}\left(\mu^{N-8}+\frac{\Lambda}{H}\right)
\right]
\lesssim \mu^{-C'}\left(\mu^N+\frac{\Lambda}{H}\right),
\end{align*}
where $C'$ is independent of $N$. Choose $N$ sufficiently large so that $N-C'\ge1/2$.

Collecting the three contributions above, we finally obtain
\begin{align*}
\norm{k_{\Lambda,H}^{\mathrm{loc},+}}_{L^1(\mathcal E_{\Lambda,H})}
&\lesssim
\underbrace{\vphantom{\left(\mu^{1/2}+\mu^{-C'}\frac{\Lambda}{H}\right)}
    \mu^{-C}\frac{\Lambda}{H}}_{\text{remainder for }\varepsilon=\pm1}
+\underbrace{\vphantom{\left(\mu^{1/2}+\mu^{-C'}\frac{\Lambda}{H}\right)}
    \mu^{-C_N}\frac{H}{\Lambda^2}}_{\text{strong oscillatory part}}
+\underbrace{\left(\mu^{1/2}+\mu^{-C'}\frac{\Lambda}{H}\right)}_{\text{remaining part}}\\
&\lesssim \mu^{1/2}+\mu^{-C_2}\left(\frac{\Lambda}{H}+\frac{H}{\Lambda^2}\right),
\end{align*}
by taking $C_2=\max\{C,C_N,C'\}$. The proof is complete.
\end{proof}

\subsection{The critical case}
We recall some basic properties of the Hardy space $H^1(G)$ and its atomic decomposition, following \cite{FollandStein1982}. Let $B(g,r)$ denote the ball of radius $r$ centered at $g$ for the Carnot--Carath\'eodory distance associated with $X_1,X_2,X_3$. By left-invariance and the dilations $\delta_r(x,u)=(rx,r^2u)$, we have $B(g,r)=g\delta_r B(e,1)$. In particular,
\begin{align*}
|B(g,r)|=|B(e,1)|r^9
\qquad\textnormal{and}\qquad
B(e,r)\subset\{(x,u)\in G:\abs x\lesssim r,\ \abs u\lesssim r^2\}.
\end{align*}

Let $a$ be an atom supported in a ball $B(g,r)$ and satisfying
\begin{align*}
\int_G a=0
\qquad\textnormal{and}\qquad
\norm a_{L^2(G)}\le\abs{B(g,r)}^{-1/2}.
\end{align*}
Thus $\norm a_{L^2(G)}\lesssim r^{-9/2}$ and $\norm a_{L^1(G)}\le1$. According to the atomic decomposition theorem \cite[Theorem~3.30]{FollandStein1982}, every $f\in H^1(G)$ admits a representation $f=\sum_j c_j a_j$, where $\sum_j\abs{c_j}<\infty$ and $a_j$ are atoms defined above. Moreover, we have
\begin{align*}
\norm f_{H^1(G)}\asymp\inf\left\{\sum_j\abs{c_j}:f=\sum_j c_j a_j\right\}.
\end{align*}
By \cite[Theorem~4.1 and Proposition~4.2]{MedaSjogrenVallarino2008}, to prove that an $L^2$-bounded linear operator $T$ extends to a bounded operator from $H^1(G)$ to $L^1(G)$, it suffices to show that $\norm{Ta}_{L^1(G)}\le C$ uniformly for all atoms $a$. If $T$ is left-invariant, we may assume that $a$ is supported in $B(e,r)$, with $C$ independent of $r$.

\begin{theorem}\label{thm: critical bd}
For every $1<p<\infty$, let $\alpha_p=6|1/p-1/2|$. Then the propagators $W_t^{\alpha_p}$ are uniformly bounded on $L^p(G)$ for $t\in\R^*$.
\end{theorem}

\begin{proof}
Using \eqref{eq2.1} and complex conjugation again, we may consider $t=1$. We first prove that, for some $C>0$,
\begin{align*}
\norm{W_1^{3+\ii\gamma}a}_{L^1(G)}\lesssim(1+\abs\gamma)^C,
\end{align*}
for every $H^1(G)$ atom $a$ supported in $B(e,r)$. Recall that the implicit constants in the kernel estimates established in this section grow at most polynomially in $1+\abs\gamma$. 

\medskip
We use the same partition of unity as in the proof of Theorem~\ref{thm: supercritical bd} and write
\begin{align*}
W_1^{3+\ii\gamma}a
=\vartheta_0(\sqrt{\cL})W_1^{3+\ii\gamma}a
+\sum_{j=1}^\infty\vartheta(2^{-j}\sqrt{\cL})\,W_1^{3+\ii\gamma}a.
\end{align*}
The low-frequency multiplier 
$\lambda\mapsto\vartheta_0(\lambda)(1+\lambda^2)^{-(3+\ii\gamma)/2}\ee^{\ii\lambda}$ has fixed compact support in $\R_+$ and its derivatives grow at most polynomially in $1+\abs\gamma$. As in the proof of Theorem~\ref{thm: supercritical bd}, we deduce from \cite[Proposition~2.1(ii)]{MartiniMullerFIO} and Young's inequality that
\begin{align}\label{est: sum low ferq}
\norm{\vartheta_0(\sqrt{\cL})W_1^{3+\ii\gamma}a}_{L^1(G)}
\lesssim (1+\abs\gamma)^C\norm a_{L^1(G)}
\lesssim (1+\abs\gamma)^C.
\end{align}

\medskip
For $\Lambda\ge2$, denote by $k_\Lambda$ the convolution kernel of $\vartheta(\sqrt{\cL}/\Lambda)W_1^{3+\ii\gamma}$. It remains to prove that
\begin{align*}
\sum_{\Lambda\ge2}\norm{a*k_\Lambda}_{L^1(G)}
\lesssim 
(1+\abs\gamma)^C,
\end{align*}
uniformly in the radius $r$ of the atom. We first use a localization argument based on the finite propagation speed property of the wave equation, see \cite[Proposition~8.8]{MullerSeeger2015} and \cite[Proposition~3.1]{MartiniMullerFIO}. This allows us to restrict the $L^1$ estimate for $a*k_\Lambda$ to a fintie area, up to a remainder that decays rapidly in $\Lambda$.

As in the proof of Theorem~\ref{thm: supercritical bd}, we write
\begin{align*}
\vartheta\!\left(\frac{\sqrt{\cL}}{\Lambda}\right)W_1^{3+\ii\gamma}
=
\Lambda^{-3-\ii\gamma}\ee^{\ii\sqrt{\cL}}
\chi_j\!\left(\frac{\sqrt{\cL}}{\Lambda}\right),
\end{align*}
where $\Lambda=2^j$ and $\chi_j(\rho)=\vartheta(\rho)(\Lambda^{-2}+\rho^2)^{-(3+\ii\gamma)/2}$. Again, the functions $\chi_j$ are supported in a fixed compact subset of $\R_+^*$ and their derivatives are bounded uniformly in $j$, up to a power of $1+\abs\gamma$. The same holds for $\rho\mapsto\chi_j(\rho)/\rho$. We extend both functions to even functions on $\R$ by replacing $\rho$ with $\abs\rho$ and setting their values at the origin equal to zero. It follows from \cite[Proposition~3.1]{MartiniMullerFIO} that
\begin{align}\label{est: wave kernel outside}
\int_{G\setminus B(e,3)} |k_\Lambda(g)| \dd g
\lesssim_M\Lambda^{-M}.
\end{align}

Since $\supp a\subset B(e,r)$, we write
\begin{align*}
\int_{G\setminus B(e,r+3)}
|a*k_\Lambda(g)|\,\mathrm dg
\leq\int_{B(e,r)}|a(h)|
\int_{G\setminus B(e,r+3)}
|k_\Lambda(h^{-1}g)|\,\mathrm dg\,\mathrm dh.
\end{align*}
For all $h\in B(e,r)$ and  $g\notin B(e,r+3)$, we have $h^{-1}g\notin B(e,3)$. Changing variables $g'=h^{-1}g$ in the inner integral and using the left invariance of the Haar measure, we obtain
\begin{align*}
\int_{G\setminus B(e,r+3)}
|k_\Lambda(h^{-1}g)|\,\mathrm dg
&=\int_{h^{-1}(G\setminus B(e,r+3))}
|k_\Lambda(g')|\,\mathrm dg'\\
&\leq\int_{G\setminus B(e,3)}
|k_\Lambda(g')|\,\mathrm dg'.
\end{align*}
We deduce from \eqref{est: wave kernel outside} and $\norm a_{L^1(G)}\le1$ that
\begin{align}\label{est: atom outside}
\int_{G\setminus B(e,r+3)}\abs{a*k_\Lambda(g)}\dd g
\le\norm a_{L^1(G)}
\int_{G\setminus B(e,3)}\abs{k_\Lambda(g)}\dd g
\lesssim_M\Lambda^{-M}.
\end{align}

\medskip
We now decompose each wave frequency band according to the size of the central frequency. Using the same partition of unity in the spectral variable of $\abs{\cU}/\Lambda$, we write
\begin{align*}
\underbrace{\vartheta\left(\frac{\sqrt{\mathcal L}}{\Lambda}\right)
W_1^{3+\mathrm i\gamma}}_{\text{with kernel }k_\Lambda}
=\underbrace{
\vartheta\left(\frac{\sqrt{\mathcal L}}{\Lambda}\right)
\vartheta_0\left(\frac{|\mathcal U|}{\Lambda}\right)
W_1^{3+\mathrm i\gamma}
}_{\text{with kernel }k_{\Lambda,\leq\Lambda}}
\quad+\sum_{2\Lambda\leq H\lesssim\Lambda^2}
\underbrace{
\vartheta\left(\frac{\sqrt{\mathcal L}}{\Lambda}\right)
\vartheta\left(\frac{|\mathcal U|}{H}\right)
W_1^{3+\mathrm i\gamma}
}_{\text{with kernel }k_{\Lambda,H}}.
\end{align*}
Here, $H=2^j\Lambda$ with $j\geq1$ and its upper restriction follows from the fact that $H\asymp\rho\le m\rho+\nu^2\lesssim\Lambda^2$ in the joint spectral support. Note that the kernel $k_{\Lambda,H}$ is the same kernel of \eqref{def: operator sec: sufficient} with $\chi=\vartheta$.

On the one hand, the Plancherel formula \eqref{eq:kernel L2 Plancherel} and the orthogonality relation \eqref{fml: orthogonality} apply with the central cutoff function $\vartheta_0(\rho/\Lambda)$. Indeed, In the spectral support, we have $\rho\lesssim\Lambda$, $|\nu|\lesssim\Lambda$, and $m\lesssim\Lambda^2/\rho$. The coefficients $A_n(\eta,\nu)$ defined in \eqref{def: A_n eta nu}, with the corresponding cutoff functions, satisfy $\abs{A_n(\eta,\nu)}\lesssim\rho\Lambda^{-3}$. We deduce from the same argument as in the proof of Lemma~\ref{lem: horizontal weight} that 
\begin{align*}
\norm{k_{\Lambda,\le\Lambda}}_{L^2(G)}^2
\lesssim\int_{\abs\eta\lesssim\Lambda}\int_{\abs\nu\lesssim\Lambda}
\sum_{m\lesssim\Lambda^2/\rho}
\frac{\abs{A_n(\eta,\nu)}^2}{\rho}\dd\nu\dd\eta
\lesssim
\frac{\rho}{\Lambda^6}\,
\frac{\Lambda^2}{\rho}\,\Lambda\,\Lambda^3
= 1.
\end{align*}

On the other hand, we know from Proposition~\ref{prop:kernel H norm} that there exists $\beta>0$ such that
\begin{align*}
\sum_{2\Lambda\le H\lesssim\Lambda^2}\norm{k_{\Lambda,H}}_{L^1(G)}
&\lesssim\sum_{2\Lambda\le H\lesssim\Lambda^2}
\min\left\{\frac H\Lambda,\frac{\Lambda^2}{H}\right\}^{-\beta}\\
&\lesssim\sum_{2\Lambda\le H\le\Lambda^{3/2}}
\left(\frac{\Lambda}{H}\right)^\beta
+\sum_{\Lambda^{3/2}<H\lesssim\Lambda^2}
\left(\frac H{\Lambda^2}\right)^\beta,
\end{align*}
which is finite.

Combining these estimates with \eqref{est: wave kernel outside} and using the Cauchy--Schwarz inequality on $B(e,3)$, we obtain
\begin{align*}
\norm{k_\Lambda}_{L^1(G)}
&\le \int_{G\setminus B(e,3)}\abs{k_\Lambda(g)}\dd g
+\int_{B(e,3)}\abs{k_\Lambda(g)}\dd g\\
&\lesssim \Lambda^{-M}
+\abs{B(e,3)}^{1/2}\norm{k_{\Lambda,\le\Lambda}}_{L^2(G)}
+\sum_{2\Lambda\le H\lesssim\Lambda^2}\norm{k_{\Lambda,H}}_{L^1(G)}
\lesssim1.
\end{align*}
This estimate alone is not sufficient to complete the proof, we can combine it with atom's cancellation property to obtain the desired estimate for $\Lambda r\leq1$.

Now, suppose that $\Lambda r\le1$. Let $\widetilde\vartheta\in C_c^\infty(\R_+^*)$ be an auxilary cutoff function equal to one on $\supp\vartheta$. Denote by $p_\Lambda$ the convolution kernel of $\widetilde\vartheta(\sqrt{\cL}/\Lambda)$. We know from the homogeneity and \cite[Proposition~2.1(i)]{MartiniMullerFIO} that
\begin{align*}
p_\Lambda(g)
=
\Lambda^Qp_1(\delta_\Lambda g),
\qquad p_1\in\mathcal S(G).
\end{align*}
Since $\widetilde\vartheta\vartheta=\vartheta$, we have $a*k_\Lambda=(a*p_\Lambda)*k_\Lambda$. We deduce from Young's inequality and the $L^1(G)$ estimate above for $k_\Lambda$ that
\begin{align*}
\norm{a*k_\Lambda}_{L^1(G)}
\le
\norm{a*p_\Lambda}_{L^1(G)}\norm{k_\Lambda}_{L^1(G)}
\lesssim
\norm{a*p_\Lambda}_{L^1(G)}.
\end{align*}

To estimate the last term, we write
\begin{align*}
a*p_\Lambda(g)
=
\int_{B(e,r)}a(h)\left[p_\Lambda(h^{-1}g)-p_\Lambda(g)\right]\dd h,
\end{align*}
since $\int_G a=0$. For $h\in B(e,r)$, using the homogeneity of $p_\Lambda$ and the fact that $\delta_\Lambda$ is a group automorphism, we obtain
\begin{align*}
\int_G\abs{p_\Lambda(h^{-1}g)-p_\Lambda(g)}\dd g
&=\Lambda^Q\int_G\abs{p_1(\delta_\Lambda(h^{-1}g))-p_1(\delta_\Lambda g)}\dd g\\
&=\Lambda^Q\int_G\abs{p_1((\delta_\Lambda h)^{-1}\delta_\Lambda g)-p_1(\delta_\Lambda g)}\dd g\\
&=\int_G\abs{p_1((\delta_\Lambda h)^{-1}g)-p_1(g)}\dd g,
\end{align*}
where in the last equality we used the change of variables $g'=\delta_\Lambda g$, then $\dd g'=\Lambda^Q\dd g$.

Since $h\in B(e,r)$, the homogeneity gives $d(e,\delta_\Lambda h)=\Lambda d(e,h)\leq\Lambda r$. We may choose a horizontal curve $c_t$, $t\in[0,1]$, joining $e$ to $\delta_\Lambda h$ and of length at most $2\Lambda r$. Recall that $X_1$, $X_2$, $X_3$ form an orthonormal basis of the horizontal space at each point, we therefore write
\begin{align*}
\frac{\dd c_t}{\dd t}
=
\sum_{1\le j\le3} b_j(t)X_j(c_t) 
\qquad\textnormal{with}\quad
\int_0^1\left(\sum_{1\le j\le3}\abs{b_j(t)}^2\right)^{1/2}\dd t
\leq 2\Lambda r.
\end{align*}
Denote by $X_j^R$ the right-invariant vector field such that $X_j^R(e)=X_j(e)$, then
\begin{align*}
\frac{\dd}{\dd t}p_1(c_t^{-1}g)
=
-\sum_{1\le j\le3} b_j(t)(X_j^Rp_1)(c_t^{-1}g).
\end{align*}
Since $c_0=e$ and $c_1=\delta_\Lambda h$, we have
\begin{align*}
p_1((\delta_\Lambda h)^{-1}g)-p_1(g)
=-\sum_{1\le j\le3}\int_0^1 b_j(t)(X_j^Rp_1)(c_t^{-1}g)\dd t.
\end{align*}
It follows from the left invariance of the Haar measure and $p_1\in\mathcal S(G)$ that
\begin{align*}
\int_G\abs{p_1((\delta_\Lambda h)^{-1}g)-p_1(g)}\dd g
&\leq\sum_{1\le j\le3}\int_0^1\abs{b_j(t)}
\int_G\abs{(X_j^Rp_1)(c_t^{-1}g)}\dd g\dd t\\
&=\sum_{1\le j\le3}\norm{X_j^Rp_1}_{L^1(G)}\int_0^1\abs{b_j(t)}\dd t\\
&\lesssim\Lambda r.
\end{align*}
Consequently, we deduce that
\begin{align*}
\norm{a*p_\Lambda}_{L^1(G)}
\leq
\int_{B(e,r)}\abs{a(h)}
\int_G\abs{p_\Lambda(h^{-1}g)-p_\Lambda(g)}\dd g\dd h 
\lesssim
\Lambda r \norm a_{L^1(G)} 
\lesssim \Lambda r.
\end{align*}
Therefore, we obtain
\begin{align}\label{est: sum small}
\sum_{\substack{\Lambda\ge2\\\Lambda r\le1}}
\norm{a*k_\Lambda}_{L^1(G)}
\lesssim\sum_{\Lambda r\le1}\Lambda r
\lesssim1.
\end{align}

\medskip
We next consider the case where $\Lambda r>1$. Suppose first that $r\ge1$. Using succesively the Cauchy--Schwarz inequality, the $L^2$ estimate of the atom, and estimate \eqref{est: atom outside}, we obtain
\begin{align*}
\norm{a*k_\Lambda}_{L^1(G)}
&\lesssim
\abs{B(e,r+3)}^{1/2}\norm{a*k_\Lambda}_{L^2(G)}
+\Lambda^{-M}\\
&\lesssim
(r+3)^{9/2}\Lambda^{-3}r^{-9/2}+\Lambda^{-M}
\lesssim 
\Lambda^{-3},
\end{align*}
provided that $M\ge3$. Hence
\begin{align}\label{est: sum large large}
\sum_{\Lambda\ge2}\norm{a*k_\Lambda}_{L^1(G)}
\lesssim
\sum_{\Lambda\ge2}\Lambda^{-3}
\lesssim
1.
\end{align}

Now, asssum that $\Lambda r>1$ with $0\le r\le1$. Note that $r^{-9/2}$ in the argument above is too large when $r$ is small. We improve this estimate by using the localization in the central variable, then conclude by applying Proposition \ref{prop:kernel H norm}.

Recall that $\supp a\subset B(e,r)$ implies $\abs u\lesssim r^2$ in the support of $a$. By the Cauchy--Schwarz inequality in the central variable, we have
\begin{align*}
\|a\|_{L_{x}^2 L_{u}^1(\R^3 \times \R^3)}
\lesssim
r^3\norm a_{L^2(G)}
\lesssim 
r^{-3/2}.
\end{align*}
As in the proof of Lemma~\ref{Lem3.1}, let $\Theta(\eta):=\vartheta(\abs\eta)$. Then $\check\Theta\in\mathcal S(\R^3)$ and $\vartheta(\abs{\cU}/H)$ acts by convolution in the central variable with kernel $u\mapsto H^3\check\Theta(Hu)$. Together with Young's inequality, this implies
\begin{align*}
\left\|\vartheta\!\left(\frac{\abs{\cU}}H\right)a\right\|_{L^2(G)}
\lesssim 
H^{3/2}
\|a\|_{L_{x}^2 L_{u}^1(\R^3 \times \R^3)}
\lesssim 
H^{3/2}r^{-3/2}.
\end{align*}
Therefore,
\begin{align}\label{est: atom L2}
\norm{a*k_{\Lambda,H}}_{L^2(G)}
&\lesssim\Lambda^{-3}
\left\|\vartheta\!\left(\frac{\abs{\cU}}H\right)a\right\|_{L^2(G)}
\lesssim\Lambda^{-3}H^{3/2}r^{-3/2}.
\end{align}
Note that same estimate holds for $k_{\Lambda,\le H}$ with $H\le\Lambda$. 

\medskip
The estimate for the low central frequency term then follows directly:
\begin{align}
\int_{B(e,r+3)}\left|a*k_{\Lambda,\le\Lambda}(g)\right|\dd g
&\le
\abs{B(e,4)}^{1/2}\norm{a*k_{\Lambda,\le\Lambda}}_{L^2(G)}\notag\\
&\lesssim
\Lambda^{-3}\Lambda^{3/2}r^{-3/2}
=
(\Lambda r)^{-3/2},
\label{est: atom low freq}
\end{align}
since $r<1$.

For $2\Lambda\le H\lesssim\Lambda^2$, note first that, for $T\ge1$, we have
\begin{align*}
\norm a_{L^1(G)}
\int_{\abs x+(H/\Lambda)\abs u>T}
\abs{k_{\Lambda,H}(x,u)}\dd x\dd u
\lesssim T^{-3},
\end{align*}
according to \eqref{est: kernel region} with $j=6$. Suppose that $(y,w)\in B(e,r)$ and 
\begin{align*}
\abs{x-y}+\frac H\Lambda\left|u-w-\frac12y\times x\right| 
\leq T.
\end{align*}
Since $\abs y\lesssim r$, $\abs w\lesssim r^2$, and $r<1\leq T$, we have
\begin{align*}
\abs x&\leq\abs{x-y}+\abs y\lesssim T+r\lesssim T,
\end{align*}
and
\begin{align*}
\abs u
\leq\left|u-w-\frac12y\times x\right|+\abs w+\frac12\abs y\abs x
\lesssim \frac{\Lambda}{H}T+r^2+rT
\lesssim T\left(r+\frac{\Lambda}{H}\right).
\end{align*}
Therefore, the $L^1$-norm of $a*k_{\Lambda,H}$ inside this region is bounded by
\begin{align*}
T^3\left(r+\frac{\Lambda}{H}\right)^{3/2}
\norm{a*k_{\Lambda,H}}_{L^2(G)}
\lesssim
\begin{cases}
    T^3\left(\Lambda/H\right)^{3/2}
    \Lambda^{-3}H^{3/2}r^{-3/2} 
    &\quad\text{if } r\le\Lambda/H, \\
    T^3r^{3/2}\Lambda^{-3}r^{-9/2}
    &\quad\text{if } r>\Lambda/H.
\end{cases}
\end{align*}
Here, the first estimate follows from \eqref{est: atom L2}, while the second due to the spectral theorem.

Combining the estimates inside and outside the region, we obtain, in the case where $\Lambda r>1$,
\begin{align*}
\norm{a*k_{\Lambda,H}}_{L^1(G)}
\lesssim T^3(\Lambda r)^{-3/2}+T^{-3}
\lesssim (\Lambda r)^{-3/4},
\end{align*}
provided that $T=(\Lambda r)^{1/4}$. On the other hand, Proposition~\ref{prop:kernel H norm} gives 
\begin{align*}
\norm{a*k_{\Lambda,H}}_{L^1(G)}
\le\norm a_{L^1(G)}\norm{k_{\Lambda,H}}_{L^1(G)}
\lesssim\min\left\{\frac H\Lambda,\frac{\Lambda^2}{H}\right\}^{-\beta}.
\end{align*}
Therefore
\begin{align*}
\sum_{2\Lambda\le H\lesssim\Lambda^2}
\norm{a*k_{\Lambda,H}}_{L^1(G)}
\lesssim
\sum_{2\Lambda\le H\lesssim\Lambda^2}
(\Lambda r)^{-3/8}
\min\left\{\frac H\Lambda,\frac{\Lambda^2}{H}\right\}^{-\beta/2}
\lesssim
(\Lambda r)^{-3/8}.
\end{align*}

Together with the estimate \eqref{est: atom outside} outside $B(e,r+3)$, and the estimate \eqref{est: atom low freq} for the low central frequency term, we have
\begin{align*}
\norm{a*k_\Lambda}_{L^1(G)}
\lesssim\Lambda^{-M}+(\Lambda r)^{-3/2}+(\Lambda r)^{-3/8}
\lesssim(\Lambda r)^{-3/8},
\end{align*}
since $0<r<1$ and $\Lambda r>1$. Summing over the dyadic wave frequencies, we finally obtain
\begin{align}\label{est: sum large small}
\sum_{\substack{\Lambda\ge2\\\Lambda r>1}}
\norm{a*k_\Lambda}_{L^1(G)}
\lesssim\sum_{\Lambda r>1}(\Lambda r)^{-3/8}
\lesssim1.
\end{align}

\bigskip
Combing the estimates \eqref{est: sum low ferq}, \eqref{est: sum small}, \eqref{est: sum large large}, and \eqref{est: sum large small} in each case all together, we conclude that 
\begin{align*}
\norm{W_1^{3+\ii\gamma}a}_{L^1(G)}
\lesssim(1+\abs\gamma)^C,
\end{align*}
for all atoms $a$. As a consequence, we obtain
\begin{align*}
\norm{W_1^{3+\ii\gamma}}_{H^1(G)\to L^1(G)}
\lesssim(1+\abs\gamma)^C.
\end{align*}
On the other hand, the spectral theorem gives
\begin{align*}
\norm{W_1^{\ii\gamma}}_{L^2(G)\to L^2(G)}
&=1.
\end{align*}
The theorem is then proved by interpolation. More precisely, consider the analytic family of operators $W_1^{3z}:=(\Id+\cL)^{-3z/2}\ee^{\ii\sqrt{\cL}}$, with $0\le\Re z\le1$. For $1<p<2$, use the complex interpolation between the above $H^1\to L^1$ and $L^2 \to L^2$ estimates, with $\theta=2/p-1$. We obtain
\begin{align*}
\norm{W_1^{\alpha_p}}_{L^p(G)\to L^p(G)}
=
\norm{W_1^{3\theta}}_{L^p(G)\to L^p(G)}
\lesssim 1.
\end{align*}
See, for instance, \cite[Theorem~E, p.~597]{CoifmanWeiss1977}.

The case $p=2$ follows directly from the spectral theorem. For $2<p<\infty$, we have $\alpha_p=\alpha_{p'}$ and $(W_1^{\alpha_p})^*=W_{-1}^{\alpha_p}$. By duality, the proof is complete.
\end{proof}

\section{Proofs of main results}\label{sec: conclusion}
We complete the proof of Theorem~\ref{Thm1.1} by combining the results obtained in Sections \ref{sec: necessary} and \ref{sec: sufficient}. Its corollary follows by a standard argument. 

\begin{proof}[Proof of Theorem~\ref{Thm1.1}]
Suppose that $W_t^\alpha$ is bounded on $L^p(G)$ for some $t\neq0$. By Corollary~\ref{cor: necessary}, we have $\alpha\geq\alpha_p$. If $p=1$ or $p=\infty$, then $\alpha_p=3$ and the inequality is strict by Theorem~\ref{thm: critical unbounded}. The converse statement follows from Theorem~\ref{thm: supercritical bd} and Theorem~\ref{thm: critical bd}.
\end{proof}

We now turn to Corollary~\ref{cor: main}. Let $v(t,x)$ be the solution to the Cauchy problem
\begin{align}\label{eq: wave eq}
\begin{cases}
\partial_t^2 v(t,x)+\cL v(t,x)=0,\\
v(0,x)=v_0(x),\quad \partial_t v(0,x)=v_1(x),
\end{cases}
\end{align}
with $v_0,v_1\in\mathcal S(G)$. We prove in the following the fixed-time estimate
\begin{align}\label{est: fixed time wave}
\norm{v(t,\cdot)}_{L^p(G)}
\leq C\left(\norm{(\Id+t^2\cL)^{\frac\alpha2}v_0}_{L^p(G)}
+\norm{t(\Id+t^2\cL)^{\frac{\alpha-1}2}v_1}_{L^p(G)}\right).
\end{align}

\begin{proof}[Proof of Corollary~\ref{cor: main}]
We only sketch the proof here, since the equivalence between the fixed-time estimate \eqref{est: fixed time wave} and the $L^p$-boundedness of $W_t^\alpha$ follows from a standard argument, see \cite{MullerSeeger2015}. Assuming $t=1$, recall that
\begin{align*}
v(1,\cdot)=\cos(\sqrt{\cL})v_0+\frac{\sin\sqrt{\cL}}{\sqrt{\cL}}v_1.
\end{align*}

Let $\vartheta_0$ be the low-frequency cutoff used in the proof of Theorem~\ref{thm: supercritical bd}. Then, the multipliers
\begin{align*}
m_\pm(\lambda)=(1-\vartheta_0(\lambda))\left(\frac{\sqrt{1+\lambda^2}}{\lambda}\right)^{\pm1}
\end{align*}
define bounded operators $m_\pm(\sqrt{\cL})$ on $L^p(G)$ for every $1\leq p\leq\infty$.

\medskip
Suppose that $\alpha$ satisfies the conditions in Theorem~\ref{Thm1.1}. Since
\begin{align*}
\cos(\sqrt{\cL})v_0
=\frac12(W_1^\alpha+W_{-1}^\alpha)(\Id+\cL)^{\frac\alpha2}v_0,
\end{align*}
and
\begin{align*}
(1-\vartheta_0(\sqrt{\cL}))\frac{\sin\sqrt{\cL}}{\sqrt{\cL}}v_1
=\frac{m_+(\sqrt{\cL})}{2\ii}(W_1^\alpha-W_{-1}^\alpha)(\Id+\cL)^{\frac{\alpha-1}2}v_1,
\end{align*}
it follows from Theorem~\ref{Thm1.1} that both operators are bounded on $L^p(G)$, up to the Sobolev weights. The remaining low-frequency multiplier extends to a smooth even compactly supported function on $\R$. The corresponding operator is $L^p$-bounded as well, according to \cite[Proposition~2.1(i)]{MartiniMullerFIO}.

\medskip
Conversely, suppose that \eqref{est: fixed time wave} holds. For $f\in\mathcal S(G)$ and $\Lambda\ge1$, take
\begin{align*}
v_0
=(\Id+\cL)^{-\frac\alpha2}(1-\vartheta_0(\sqrt{\cL}))\vartheta_0\!\left(\frac{\sqrt{\cL}}{\Lambda}\right)f
\qquad\textnormal{and}\qquad
v_1=\ii\sqrt{\cL}\,v_0,
\end{align*}
which are both in $\mathcal S(G)$. Since $v(1,\cdot)=\ee^{\ii\sqrt{\cL}}v_0$ and
\begin{align*}
(\Id+\cL)^{\frac{\alpha-1}2}v_1
=
\ii m_-(\sqrt{\cL})\vartheta_0\!\left(\frac{\sqrt{\cL}}{\Lambda}\right)f,
\end{align*}
we have
\begin{align*}
\left\|W_1^\alpha(1-\vartheta_0(\sqrt{\cL}))\vartheta_0\!\left(\frac{\sqrt{\cL}}{\Lambda}\right)\!f\right\|_{L^p(G)}
\lesssim \norm f_{L^p(G)},
\end{align*}
uniformly in $\Lambda$. According to \cite[Proposition~2.1(ii)]{MartiniMullerFIO} again, the low-frequency part $\vartheta_0(\sqrt{\cL})W_1^\alpha$ is $L^p$-bounded as well. The conclusion follows by letting $\Lambda\to\infty$ and using duality when $p=\infty$.
\end{proof}

\bigskip
\section*{Acknowledgments}
Y. Wang was supported by the China Postdoctoral Science Foundation (No. 2026M804234). Z. Yang was supported by the National Natural Science Foundation of China (12301145, 12561020, 12261107) and the Yunnan Fundamental Research Projects (202401AU070123, 202601AT070048).


\bigskip
\begin{thebibliography}{99}

\bibitem{Brezis2011}
H. Brezis, \emph{Functional Analysis, Sobolev Spaces and Partial Differential Equations}, Universitext, Springer, New York, 2011.

\bibitem{Christ1991}
M.~Christ,
\emph{$L^p$ bounds for spectral multipliers on nilpotent groups},
Trans. Amer. Math. Soc. \textbf{328} (1991), no.~1, 73--81.

\bibitem{CoifmanWeiss1977}
R.~R. Coifman and G.~Weiss,
\emph{Extensions of Hardy spaces and their use in analysis},
Bull. Amer. Math. Soc. \textbf{83} (1977), no.~4, 569--645.

\bibitem{DLMF}
\emph{NIST Digital Library of Mathematical Functions},
National Institute of Standards and Technology,
\url{https://dlmf.nist.gov/}.

\bibitem{FischerRicci2009}
V.~Fischer and F.~Ricci,
\emph{Gelfand transforms of $\mathrm{SO}(3)$-invariant Schwartz functions on the free group $N_{3,2}$},
Ann. Inst. Fourier (Grenoble) \textbf{59} (2009), no.~6, 2143--2168.

\bibitem{FischerRuzhansky2016}
V.~Fischer and M.~Ruzhansky,
\emph{Quantization on nilpotent Lie groups},
Progress in Mathematics, vol.~314, Birkh\"auser/Springer, Cham, 2016.

\bibitem{FollandStein1982}
G.~B. Folland and E.~M. Stein,
\emph{Hardy Spaces on Homogeneous Groups},
Mathematical Notes, vol.~28, Princeton University Press, Princeton, NJ, 1982.

\bibitem{Hebisch1993}
W.~Hebisch,
\emph{Multiplier theorem on generalized Heisenberg groups},
Colloq. Math. \textbf{65} (1993), no.~2, 231--239.

\bibitem{Hormander1960}
L.~H\"ormander,
\emph{Estimates for translation invariant operators in $L^p$ spaces},
Acta Math. \textbf{104} (1960), 93--140.

\bibitem{Hormander1983}
L.~H\"ormander,
\emph{The analysis of linear partial differential operators I: Distribution theory and Fourier analysis},
Grundlehren der mathematischen Wissenschaften, vol.~256, Springer-Verlag, Berlin, 1983.

\bibitem{KatoMiyachiTomita2024}
T.~Kato, A.~Miyachi and N.~Tomita, \emph{Estimates for some bilinear wave operators}, Rev. Mat. Iberoam. \textbf{40} (2024), no.~4, 1571--1608.


\bibitem{Martini2011}
A.~Martini,
\emph{Spectral theory for commutative algebras of differential operators on Lie groups},
J. Funct. Anal. \textbf{260} (2011), no.~9, 2767--2814.

\bibitem{MartiniMuller2013}
A.~Martini and D.~M\"uller,
\emph{$L^p$ spectral multipliers on the free group $N_{3,2}$},
Studia Math. \textbf{217} (2013), no.~1, 41--55.

\bibitem{MartiniMuller2014}
A.~Martini and D.~M\"uller,
\emph{Spectral multiplier theorems of Euclidean type on new classes of $2$-step stratified groups},
Proc. Lond. Math. Soc. (3) \textbf{109} (2014), no.~5, 1229--1263.

\bibitem{MartiniMuller2016}
A.~Martini and D.~M\"uller,
\emph{Spectral multipliers on $2$-step groups: topological versus homogeneous dimension},
Geom. Funct. Anal. \textbf{26} (2016), no.~2, 680--702.

\bibitem{MartiniMullerFIO}
A.~Martini and D.~M\"uller,
\emph{An FIO-based approach to $L^p$-bounds for the wave equation on $2$-step Carnot groups: the case of M\'etivier groups},
Anal. PDE, to appear.

\bibitem{MartiniMullerNicolussi2023}
A.~Martini, D.~M\"uller, and S.~Nicolussi Golo,
\emph{Spectral multipliers and wave equation for sub-Laplacians: lower regularity bounds of Euclidean type},
J. Eur. Math. Soc. \textbf{25} (2023), no.~3, 785--843.

\bibitem{MauceriMeda1990}
G.~Mauceri and S.~Meda,
\emph{Vector-valued multipliers on stratified groups},
Rev. Mat. Iberoam. \textbf{6} (1990), no.~3--4, 141--154.

\bibitem{MedaSjogrenVallarino2008}
S.~Meda, P.~Sj\"ogren, and M.~Vallarino,
\emph{On the $H^1$--$L^1$ boundedness of operators},
Proc. Amer. Math. Soc. \textbf{136} (2008), no.~8, 2921--2931.

\bibitem{Metivier1980}
G.~M\'etivier,
\emph{Hypoellipticit\'e analytique sur des groupes nilpotents de rang $2$},
Duke Math. J. \textbf{47} (1980), no.~1, 195--221.

\bibitem{Miyachi1980}
A.~Miyachi,
\emph{On some estimates for the wave equation in $L^p$ and $H^p$},
J. Fac. Sci. Univ. Tokyo Sect. IA Math. \textbf{27} (1980), no.~2, 331--354.

\bibitem{MooreWolf1973}
C.~C.~Moore and J.~A.~Wolf,
\emph{Square integrable representations of nilpotent groups},
Trans. Amer. Math. Soc. \textbf{185} (1973), 445--462.

\bibitem{Muller1998}
D.~M\"uller,
\emph{Functional calculus on Lie groups and wave propagation},
Proceedings of the International Congress of Mathematicians, Vol. II (Berlin, 1998), Doc. Math. 1998, Extra Vol. II, 679--689.

\bibitem{MullerSeeger2015}
D.~M\"uller and A.~Seeger,
\emph{Sharp $L^p$ bounds for the wave equation on groups of Heisenberg type},
Anal. PDE \textbf{8} (2015), no.~5, 1051--1100.

\bibitem{MullerStein1994}
D.~M\"uller and E.~M.~Stein,
\emph{On spectral multipliers for Heisenberg and related groups},
J. Math. Pures Appl. (9) \textbf{73} (1994), no.~4, 413--440.

\bibitem{MullerStein1999}
D.~M\"uller and E.~M.~Stein,
\emph{$L^p$ estimates for the wave equation on the Heisenberg group},
Rev. Mat. Iberoam. \textbf{15} (1999), no.~2, 297--334.

\bibitem{Nachman1982}
A.~I.~Nachman,
\emph{The wave equation on the Heisenberg group},
Comm. Partial Differential Equations \textbf{7} (1982), no.~6, 675--714.


\bibitem{Peral1980}
J.~C.~Peral,
\emph{$L^p$ estimates for the wave equation},
J. Funct. Anal. \textbf{36} (1980), no.~1, 114--145.

\bibitem{SeegerSoggeStein1991}
A.~Seeger, C.~D.~Sogge, and E.~M.~Stein,
\emph{Regularity properties of Fourier integral operators},
Ann. of Math. (2) \textbf{134} (1991), no.~2, 231--251.

\bibitem{Stein1993}
E.~M.~Stein,
\emph{Harmonic analysis: real-variable methods, orthogonality, and oscillatory integrals},
Princeton Mathematical Series, vol.~43, Princeton University Press, Princeton, NJ, 1993.


\bibitem{Wendel1952}
J.~G. Wendel, \emph{Left centralizers and isomorphisms of group algebras}, Pacific J. Math. \textbf{2} (1952), no.~2, 251--261.

\end{thebibliography}
\end{document}